\documentclass{llncs}

\usepackage{amssymb,amsmath}
\usepackage[all,2cell,ps]{xy}
\usepackage{amsfonts}
\usepackage{stmaryrd}
\usepackage{mathabx}
\usepackage{txfonts}
\usepackage{scalerel}

\renewcommand{\iff}{\Leftrightarrow}

\newcommand{\kat}[1]{{\cal #1}}

\newcommand{\trans}[1]{{#1}^{\smallsmile}}
\newcommand{\nega}[1]{\overline{#1}}
\newcommand{\lres}[2]{#1\backslash #2}
\newcommand{\rres}[2]{#1/#2}
\newcommand{\syq}[2]{{\rm syQ}(#1,#2)}

\newcommand{\id}{{\mathbb I}}

\newcommand{\epsi}{\varepsilon}

\newcommand{\ma}[2]{{\rm ubd}_{#1}(#2)}
\newcommand{\mi}[2]{{\rm lbd}_{#1}(#2)}
\newcommand{\lub}[2]{{\rm lub}_{#1}(#2)}
\newcommand{\glb}[2]{{\rm glb}_{#1}(#2)}
\newcommand{\join}{{\cal J}}
\newcommand{\meet}{{\cal M}}

\newcommand{\vect}[1]{{\rm vec}(#1)}
\newcommand{\point}[1]{{\rm pt}(#1)}
\newcommand{\rel}[1]{{\rm vrel}(#1)}
\newcommand{\prel}[1]{{\rm prel}(#1)}
\newcommand{\swap}{{\rm swap}}
\newcommand{\comp}{{\rm comp}}
\newcommand{\assoc}{{\rm assoc}}

\newcommand{\CI}{{\rm Id}}
\newcommand{\Comp}{{\rm Comp}}
\newcommand{\Rpc}{{\rm Rpc}}
\newcommand{\Swap}{{\rm Swap}}
\newcommand{\Rres}{{\rm Rres}}
\newcommand{\Lres}{{\rm Lres}}

\newcommand{\nocomments}{\span\omit\span\omit}

\allowdisplaybreaks

\begin{document}

\title{Fixed Point Operators in Heyting Categories}
\author{Michael Winter\\
	Department of Computer Science,\\
	Brock University,\\
	St.\ Catharines, ON, Canada\\
	{\tt mwinter@brocku.ca}}

\maketitle

\begin{abstract}
The purpose of this paper is to investigate the existence of least fixed points of functions on relations and
their properties in the purely equational theory of Heyting categories with relational products and powers. 
In particular, neither completeness of the lattice of relations will be assumed nor any external concept such 
as fixed point (or Scott) induction or external natural numbers is used. First, we will present an internal version 
of Tarski's fixed point theorem and the fixed point calculus. These concepts will then be applied in order
to obtain the reflexive, transitive closure of a relation and show the Dedekind recursion theorem for an internal 
object of natural numbers.
\end{abstract}

\section{Introduction}

If $R\subseteq A\times A$ is a relation on a set $A$, then we denote by $R^\ast$ its reflexive, transitive closure,
i.e., the smallest relation that contains $R$ and is reflexive and transitive. It is well known that the $R^\ast$ is the
least fixed point of the operation $\tau(X)=\id_A\sqcup X;R$ where $\id_A$ denotes the identity relation, $\sqcup$ 
union of relations, and $;$ composition of relations. This fact is often used to show additional properties of $R^\ast$
by induction. For example, since $\tau$ is continuous, i.e., distributes over arbitrary unions, we have
$$ R^\ast=\bigsqcup_{i\geq 0}\tau^i(\Bot_{AA})=\bigsqcup_{i\geq 0}R^i $$
where $\Bot_{AA}$ is the empty relation, $\tau^0(X)=X$, $\tau^{i+1}(X)=\tau(\tau^i(X))$, and $R^0=\id_A$ and $R^{n+1}=R^n;R$. 
These formulas can be used to show that $R^\ast$ satisfies a certain property $P$. Often this is done by first showing $P$ 
for each $R^i$ by induction on $i$. Then it is verified that the property $P$ is preserved by a union of a chain, i.e., implying 
that $P$ is also true for $R^\ast$. The so-called fixed (or Scott) point induction is based on the same idea. This induction 
principle is valid for continuous functions $\tau$ and admissible properties, i.e., properties that are true for the empty set 
and are preserved by union of chains. In order to show that the least fixed point of $\tau$ satisfies the admissible property $P$,
it is now sufficient to show that if $R$ satisfies $P$, then so does $\tau(R)$.

Researchers are quite often interested in working with an abstract theory for relations such as relation algebras, allegories,
or any extensions thereof. One advantage is that the results obtained are applicable to all models of the abstract theory,
which usually includes more than the model of binary relations between sets. For example, multi-valued or fuzzy relations
are among the models of the abstract theory so that all results transfer immediately to this case. It is worth mentioning
that most of the theories considered are algebraic in nature, i.e., they are defined by using equations only. This has its 
origins in algebraic logic, i.e., the attempt to base logical reasoning on purely equational reasoning similar to regular algebra.
However, if we are working with an abstract theory for relations, the existence of the least fixed point of a function on relations
cannot be guaranteed. To overcome this problem we find two main approaches throughout the literature. In the first 
approach one requires completeness of the lattice of relations in question. This allows us to develop the theory as outlined
above in its full detail. The principle of Scott induction or induction on natural numbers are then applied as an external
concept in order to prove properties of least fixed points. The main disadvantage of this approach is that it requires 
the addition of a second order axiom (completeness) to the theory of relations, i.e., we do not work in an algebraic theory of 
relations purely based on equational reasoning. In addition, it requires proving that the operation in question is continuous and
the property in question is admissible. Both are second order properties that cannot be shown in a purely equational manner.
The second approach only focuses on a finite set (usually one) of operations. In this approach we require the existence of the 
least fixed point of the operations in question by presenting appropriate axioms. A typical example for this approach is the 
theory of Kleene algebras that axiomatizes the reflexive, transitive closure operation. This approach usually does not require 
any second-order axiom but is still not equational. For example, two of the axioms of a Kleene algebra are implications
that cannot be expressed by equations only. Furthermore, such an approach of axiomatizing some least fixed points is 
restricted to a fixed (usually finite) set of operations.

In this paper we want to show the existence of fixed points of operations on relations within the purely equational theory of Heyting
categories with relational products and powers, where the relational power is an internal version of a power set. 
First, we show that relations and operations on relations can be internalized, i.e., we establish a one-to-one 
correspondence between relations and "elements", i.e., points of a suitable relational power, and between operations on relations and
relations representing them. Second, we show an internal version of Tarski's fixed point theorem. Since every relational power permits
an (internally) complete order, this fixed point theorem can be applied to any internalized operation on relations, i.e., we obtain the existence of
fixed point of operations on relations. Then we establish the rules known from the fixed point calculus as a convenient tool for showing properties
of fixed points. Finally, we will use these results in order to show that every relation in this setting has a reflexive, transitive closure,
and we will show the Dedekind recursion theorem \cite{Dedekind88} for an internal version of the natural numbers.

\section{Mathematical Preliminaries}

In this chapter we want to introduce the mathematical notions used in this paper. We start with the theory of relations that we will be using.

\subsection*{Heyting Categories}

In this section we want to recall some basic notions from categories and allegories \cite{Freyd,Book,Fuzzy5}.
Furthermore, we will introduce Heyting categories as our basic structure.

We will write $R:A\to B$ to indicate that a morphism $R$ of a category $\kat{C}$ has source $A$ and target $B$.
Composition and the identity morphism are denoted by $;$ and $\id_A$, respectively. Please note that composition has
to be read from left to right, i.e., $Q;R$ means first $Q$ and then $R$ or in a diagram
$$ \xymatrix{A\ar@/^1pc/[rr]^{Q;R}\ar[r]_Q & B\ar[r]_R & C} $$

First, we are going to introduce Heyting categories as an extension of division allegories defined in \cite{Freyd}, i.e., a Heyting category
is a division allegory where the lattice of relations between two objects is a Heyting algebra instead of just a distributive lattice. Heyting categories
are also a version of Dedekind categories introduced in \cite{oli80,oli95} without the requirement of completeness of lattice of relations
between two objects.

\begin{definition}
A Heyting category $\kat{R}$ is a category satisfying the following:
\begin{enumerate}
\item For all objects $A$ and $B$ the collection $\kat{R}[A,B]$ is a Heyting algebra.
      Meet, join, relative pseudo-complement, the induced ordering, the least and the greatest element are denoted by
      $\sqcap,\sqcup,\to,\sqsubseteq,\Bot_{AB},\Top_{AB}$, respectively.
\item $Q;\Bot_{BC}=\Bot_{AC}$ for all relations $Q:A\to B$.
\item There is a monotone operation $\trans{\rule{0pt}{6pt}}$ (called converse)
      mapping a relation $Q:A\to B$ to $\trans{Q}:B\to A$
      such that for all relations $Q:A\to B$ and $R:B\to C$ the following
      holds: $\trans{(Q;R)}=\trans{R};\trans{Q}$ and $\trans{(\trans{Q})}=Q$.
\item For all relations $Q:A\to B, R:B\to C$ and $S:A\to C$ the modular inclusion
      $(Q;R)\sqcap S\sqsubseteq Q;(R\sqcap(\trans{Q};S))$ holds.
\item For all relations $R:B\to C$ and $S:A\to C$ there is a relation $S/R:A\to B$
      (called the right residual of $S$ and $R$) such that for all $X:A\to B$ the
      following holds: $X;R\sqsubseteq S\iff X\sqsubseteq \rres{S}{R}.$
\end{enumerate}
\end{definition}

Please note that we do not require that the Heyting algebra $\kat{R}[A,B]$ is complete. Therefore,
we cannot apply the (external) fixed point theorem to an (external) monotone function $\tau:\kat{R}[A,B]\to\kat{R}[A,B]$.
In particular, we cannot deduce that the reflexive, transitive closure $R^\ast$ of a relation $R:A\to A$ exists
by using that the monotone function $\tau(X):=\id_A\sqcup R;X$ has a least fixed point since $\kat{R}[A,A]$ might
not be complete.

The following table lists the precedences of the operations of a Heyting category that we will use throughout the paper. It is assumed that an operation that is listed in an earlier row 
has higher precedence and that the operations in the same row have the same precedence:  
$$ \begin{array}{ll} ^\smallsmile & \mbox{converse}\\ ; & \mbox{composition}\\ \sqcap, \sqcup & \mbox{meet and join}\\\backslash, \to & \mbox{right residual and relative pseudo-complement}\end{array} $$

Please note that properties $Q;(R\sqcap S)\sqsubseteq Q;R\sqcap Q;S$, i.e., the monotonicity of $;$, and $Q;(R\sqcup S)=Q;R\sqcup Q;S$ are consequences of the
axioms above. We will use these properties throughout the paper without mentioning.

Furthermore, all axioms of a Heyting category can be expressed by equations. In the following theorem we have provided
an appropriate set of equational axioms for reference.

\begin{theorem}\label{Th:HCequal}
$\kat{R}$ is a Heyting category iff
\begin{enumerate}
    \item \begin{enumerate}
				\item $Q;(R;S)=(Q;R);S$,
				\item $\id_A;Q=Q$ and $Q;\id_B=Q$,
				\item $Q;\Bot_{BC}=\Bot_{AC}$,\\[-0.8em]
		    \end{enumerate}
    \begin{minipage}{6cm}
	\item \begin{enumerate}
				\item $Q\sqcap T=T\sqcap Q$,
				\item $Q\sqcap (T\sqcap U)=(Q\sqcap T)\sqcap U$,
				\item $Q\sqcap(Q\sqcup U)=Q$,
				\item $Q\sqcap\Top_{AB}=Q$,
             \end{enumerate}
    \end{minipage}
    \begin{minipage}{6cm}
	\item \begin{enumerate}
				\item $Q\sqcup T=T\sqcup Q$,
				\item $Q\sqcup (T\sqcup U)=(Q\sqcup T)\sqcup U$,
				\item $Q\sqcup(Q\sqcap U)=Q$,
				\item $Q\sqcup\Bot_{AB}=Q$,\\[-0.6em]
             \end{enumerate}
    \end{minipage}
    \item \begin{enumerate}
				\item $Q\to Q=\Top_{AB}$,
				\item $Q\sqcap (Q\to T)=Q\sqcap T$,
				\item $T\sqcap (Q\to T)=T$,
				\item $Q\to(T\sqcap U)=(Q\to T)\sqcap(Q\to U)$,
             \end{enumerate}
	\item \begin{enumerate}
				\item $\trans{\trans{Q}}=Q$,
				\item $\trans{(Q\sqcap U)}=\trans{Q}\sqcap\trans{U}$,
				\item $\trans{(Q;R)}=\trans{R};\trans{Q}$,
             \end{enumerate}
	\item $Q;(R\sqcap X)=Q;(R\sqcap X)\sqcap (Q;R\sqcap Q;X)$,
     \item $Q;R\sqcap V=(Q;R\sqcap V)\sqcap Q;(R\sqcap\trans{Q};V)$,
     \item \begin{enumerate}
				\item $\rres{(V\sqcap W)}{R}=(\rres{(V\sqcap W)}{R})\sqcap((\rres{V}{R})\sqcap(\rres{W}{R}))$,
				\item $Q\sqcap(\rres{(Q;R)}{R})=Q$,
				\item $V\sqcap(\rres{V}{R});R=(\rres{V}{R});R$.
             \end{enumerate}
\end{enumerate}
for all objects $A,B,C,D$ and relations $Q,T,U:A\to B$, $R,X:B\to C$, $V,W:A\to C$ and $S:C\to D$.
\end{theorem}

The first group of axioms (1) requires that composition forms a (typed) monoid. (2) and (3) are the axioms of a bounded lattice. Group (4) turns the lattice into a Heyting algebra. By (5) converse is a contravariant involution that respects meet. The axioms (6) and (7) relate composition resp.\ composition and converse with the lattice structure. And finally Group (8) turns the monoid structure into a residuated lattice.

Most of the previous theorem is just a reformulation of inclusions by the corresponding equation. The equivalence of the
definition for the residual with the equations in (8) was shown in \cite{Freyd}. The fact that the equations in (4) characterize 
the relative pseudo-complement of a Heyting algebra can be found in most text books on lattice theory.

If we define the left residual $\lres{Q}{R}:B\to C$ of two relations $Q:A\to B$ and $R:A\to C$ by $\lres{Q}{R}:=\trans{(\rres{\trans{R}}{\trans{Q}})}$
we immediately obtain $X\sqsubseteq\lres{Q}{R}$ iff $Q;X\sqsubseteq R$. Using both residual we define the symmetric
quotient as $\syq{Q}{R}=(\lres{Q}{R})\sqcap(\rres{\trans{Q}}{\trans{R}})$. This construction is characterized
by $X\sqsubseteq\syq{Q}{R}$ iff $Q;X\sqsubseteq R$ and $R;\trans{X}\sqsubseteq Q$.

Throughout the paper we will use the axioms and some basics facts such as monotonicity of the operations without mentioning.
In addition, an inclusion valid in all Heyting categories always implies a dual inclusion with respect to composition and converse. For example,
the modular inclusion $Q;R\sqcap S\sqsubseteq Q;(R\sqcap\trans{Q};S)$ implies immediately its dual $Q;R\sqcap S\sqsubseteq (Q\sqcap S;\trans{R});R$
by applying converse. In the following we will refer to an inclusion or its dual without distinguishing.

A special case of a Heyting category is given when the lattice $\kat{R}[A,B]$ is a Boolean algebra for every
pair of objects $A$ and $B$. In this case we have
$$ Q\to R=\nega{Q}\sqcup R,~~~~\nega{Q}=Q\to\Bot_{AB},\mbox{~~and }\rres{S}{R}=\nega{\nega{S};\trans{R}}, $$
where $\nega{Q}$ denotes the complement of $Q$.

\begin{lemma}\label{Lem:Basics}
Let be $Q,Q':A\to B$, $R:A\to C$, $S:B\to D$, $T:A\to D$, and $U:A\to A$. Then we have:
\begin{enumerate}
    \item $Q\sqsubseteq Q;\trans{Q};Q$.
    \item $(Q\sqcap R;\Top_{CB});S=Q;S\sqcap R;\Top_{CD}$.
    \item $(Q;S\sqcap T);\Top_{DE}=(Q\sqcap T;\trans{S});\Top_{BE}$.
    \item If $\trans{U};Q\sqsubseteq Q$, then $U;(Q\to Q')\sqsubseteq Q\to(U;Q')$.
\end{enumerate}
\end{lemma}

\begin{proof}
A proof of the properties (1)-(3) can be found in \cite{Winter,Book}.
\begin{enumerate}
\setcounter{enumi}{3}
    \item First of all, we have
        \begin{xalignat*}{2}
            U;(Q\to Q')\sqcap Q
            &\sqsubseteq U;((Q\to Q')\sqcap\trans{U};Q)\\
            &\sqsubseteq U;((Q\to Q')\sqcap Q) && \mbox{assumption}\\
            &\sqsubseteq U;Q',
        \end{xalignat*}
        which immediately implies $U;((Q\to Q')\sqsubseteq Q\to (U;Q')$.\qed
\end{enumerate}
\end{proof}

A proof of the following lemma concerning partial identities can be found in \cite{Book}.

\begin{lemma}\label{Lem:PartId}
Let $i,j:A\to A$ be partial identities, i.e., $i,j\sqsubseteq\id_A$. Then we have:
\begin{enumerate}
    \item $i;j=i\sqcap j$.
    \item $i;i=i$.
    \item $\trans{i}=i$.
\end{enumerate}
\end{lemma}

The following lemma collects some important properties of the residuals and the symmetric quotient.

\begin{lemma}\label{Lem:ResProps}
Let be $Q,Q':A\to B$, $R,R':B\to C$, $S,S':A\to C$, $T:C\to D$, $U:E\to A$, $V:A\to D$, and $W:D\to C$. Then we have:
\begin{enumerate}
    \item If $Q'\sqsubseteq Q$, $R'\sqsubseteq R$, and $S\sqsubseteq S'$, then $\lres{Q}{S}\sqsubseteq\lres{Q'}{S'}$ and $\rres{S}{R}\sqsubseteq\rres{S'}{R'}$.
    \item $Q;(\lres{Q}{S})\sqsubseteq S$ and $(\rres{S}{R});R\sqsubseteq S$ and $R\sqsubseteq\lres{Q}{Q;R}$ and $Q\sqsubseteq\rres{Q;R}{R}$.
    \item $(\lres{Q}{S});(\lres{S}{V})\sqsubseteq\lres{Q}{V}$ and ($\rres{S}{R});(\rres{R}{W})\sqsubseteq\rres{S}{W}$.
    \item $\lres{\id_A}{Q}=Q$ and $\rres{R}{\id_B}=R$.
    \item $(\lres{Q}{S});T\sqsubseteq\lres{Q}{(S;T)}$ and $U;(\rres{S}{R})\sqsubseteq\rres{(U;S)}{R}$.
    \item $\lres{T}{(\lres{S}{Q})}=\lres{(S;T)}{Q}$ and $\rres{(\rres{R}{S})}{U}=\rres{R}{(U;S)}$.
    \item $\lres{Q}{S}\sqsubseteq\rres{(\lres{Q}{Q})}{(\lres{S}{Q})}$ and $\rres{S}{R}\sqsubseteq\lres{(\rres{R}{S})}{(\rres{R}{R})}$.
    \item $\trans{\syq{Q}{S}}=\syq{S}{Q}$.
    \item $Q;\syq{Q}{S}\sqsubseteq S$ and $\syq{Q}{S};\trans{S}\sqsubseteq\trans{Q}$.
    \item $\syq{Q}{S};\syq{S}{V}\sqsubseteq\syq{Q}{V}$.
\end{enumerate}
\end{lemma}

\begin{proof}
We only show (6) since all other proofs can be found in \cite{syqs,Schmidt,RedBible,Book}.
\begin{enumerate}
\setcounter{enumi}{5}
    \item The first property is shown by
        \begin{xalignat*}{2}
            X\sqsubseteq\lres{T}{(\lres{S}{Q})}
            &\iff T;X\sqsubseteq\lres{S}{Q}\\
            &\iff S;T;X\sqsubseteq Q\\
            &\iff X\sqsubseteq\lres{(S;T)}{Q}.
        \end{xalignat*}
        The second property follows analogously.\qed
\end{enumerate}
\end{proof}

An important class of relations are given by maps (or functions).

\begin{definition}
Let $\kat{R}$ be a Heyting category. A relation $Q:A\to B$ is called
\begin{enumerate}
    \item univalent (or partial function) iff $\trans{Q};Q\sqsubseteq\id_B$,
    \item total iff $\id_A\sqsubseteq Q;\trans{Q}$,
    \item injective iff $\trans{Q}$ is univalent,
    \item surjective iff $\trans{Q}$ is total,
    \item a map iff $Q$ is total and univalent.
\end{enumerate}
\end{definition}

The following lemma collects some important properties of univalent relations.

\begin{lemma}\label{Lem:Univ}
Let $f:A\to B$ be univalent, $Q,R:B\to C$, $S:A\to B$, $T:D\to A$, $U:D\to B$, $V:E\to B$, and $W:E\to C$. Then we have:
\begin{enumerate}
    \item $f;(Q\sqcap R)=f;Q\sqcap f;R$.
    \item If $S$ is total and $S\sqsubseteq f$, then $S=f$.
    \item $(T\sqcap U;\trans{f});f=T;f\sqcap U$.
    \item $f\sqcap (f\sqcap S);\Top_{BC}=f\sqcap S$.
    \item $f;(\lres{V}{W})\sqsubseteq\lres{(V;\trans{f})}{W}$.
    \item $f;(Q\to R)\sqsubseteq f;Q\to f;R$.
\end{enumerate}
\end{lemma}

\begin{proof}
We only show (6) since all other proofs can be found in \cite{syqs,Schmidt,RedBible,Winter,Book,Zierer,Zierer2}.
\begin{enumerate}
\setcounter{enumi}{5}
    \item First of all, we have
        \begin{xalignat*}{2}
            f;(Q\to R)\sqcap f;Q
            &= f;((Q\to R)\sqcap Q) && \mbox{by (1)}\\
            &\sqsubseteq f;R,
        \end{xalignat*}
        which implies $f;(Q\to R)\sqsubseteq f;Q\to f;R$.\qed
\end{enumerate}
\end{proof}

Some of the properties from the previous lemma can be strengthened if $f$ is, in addition, total.

\begin{lemma}\label{Lem:Maps}
Let $f:A\to B$ be a map, $Q,R:B\to C$, $S:D\to A$, $T:D\to B$, $U:E\to B$, and $V:E\to C$. Then we have:
\begin{enumerate}
	\item $S;f\sqsubseteq T$ iff $S\sqsubseteq T;\trans{f}$.
    	\item $f;(\lres{U}{V})=\lres{(U;\trans{f})}{V}$ and $f;(\rres{Q}{V})=\rres{(f;Q)}{V}$.
   	\item $f;(Q\to R)=f;Q\to f;R$.
   	\item If $\syq{U}{V}$ is surjective, then $U;\syq{U}{V}=V$, and, if $\syq{U}{V}$ is total, then $\syq{U}{V};\trans{V}=\trans{U}$.
	\item $f;\syq{U}{V}=\syq{U;\trans{f}}{V}$.
\end{enumerate}
\end{lemma}

\begin{proof}
As in the previous lemma we only show (3) since all other proofs can be found in \cite{syqs,Schmidt,RedBible,Winter,Book,Zierer,Zierer2}.
\begin{enumerate}
\setcounter{enumi}{2}
    \item By Lemma \ref{Lem:Univ}(6) we only need to show the inclusion $\sqsupseteq$. We compute
        \begin{xalignat*}{2}
            \trans{f};(f;Q\to f;R)\sqcap Q
            &= \trans{f};((f;Q\to f;R)\sqcap f;Q) && \mbox{Lemma \ref{Lem:Univ}(3)}\\
            &\sqsubseteq\trans{f};f;R\\
            &\sqsubseteq R && \mbox{$f$ univalent}
        \end{xalignat*}
        so that we immediately obtain $\trans{f};((f;Q)\to(f;R))\sqsubseteq Q\to R$. This implies the assertion by the dual version (1).\qed
\end{enumerate}
\end{proof}

The partial identity $\id_B\sqcap f;\trans{g}$ for two maps $f$ and $g$ filters those elements that are mapped to the same element by the two maps. 
The following lemma is mainly concerned with inclusions where the larger side is filtered by this partial identity.

\begin{lemma}\label{Lem:AddProp}
Let be $Q:A\to B$ univalent, $R:A\to C$, $h:B\to C$ a map, $i:B\to B$ a partial identity, and $f,g:B\to D$ maps.
The we have
\begin{enumerate}
	\item $Q\sqsubseteq R;\trans{h};i$ iff $Q\sqsubseteq Q;i$ and $Q;h\sqsubseteq R$,
	\item $Q;f=Q;g$ iff $Q\sqsubseteq Q;(\id_B\sqcap f;\trans{g})$,
	\item $Q\sqsubseteq R;\trans{h};(\id_B\sqcap f;\trans{g})$ iff $Q;f=Q;g$ and $Q;h\sqsubseteq R$.
\end{enumerate}
\end{lemma}

\begin{proof}
\begin{enumerate}
	\item `$\Rightarrow$': Assume $Q\sqsubseteq R;\trans{h};i$. Then we have
		\begin{xalignat*}{2}
			Q
			&= Q\sqcap R;\trans{h};i && \mbox{assumption}\\
			&\sqsubseteq (Q;\trans{i}\sqcap R;\trans{h});i\\
			&\sqsubseteq Q;\trans{i};i\\
			&= Q;i. && \mbox{Lemma \ref{Lem:PartId}(2)\&(3)}
		\end{xalignat*}
		In addition, we obtain
		\begin{xalignat*}{2}
			Q;h
			&\sqsubseteq R;\trans{h};i;h && \mbox{assumption}\\
			&\sqsubseteq R;\trans{h};h && i\sqsubseteq\id_B\\
			&\sqsubseteq R. && \mbox{$h$ univalent}
		\end{xalignat*}
		`$\Leftarrow$': Assume $Q\sqsubseteq Q;i$ and $Q;h\sqsubseteq R$. Then we compute
		\begin{xalignat*}{2}
			Q
			&\sqsubseteq Q;i && \mbox{assumption}\\
			&\sqsubseteq Q;h;\trans{h};i && h\mbox{ total}\\
			&\sqsubseteq R;\trans{h};i. && \mbox{assumption}
		\end{xalignat*}
	\item `$\Rightarrow$': Assume $Q;f=Q;g$. Then we obtain
		\begin{xalignat*}{2}
			Q
			&= Q;(\id_B\sqcap g;\trans{g}) && g\mbox{ total}\\
			&= Q\sqcap Q;g;\trans{g} && Q\mbox{ univalent}\\
			&= Q\sqcap Q;f;\trans{g} && \mbox{assumption}\\
			&= Q;(\id_B\sqcap f;\trans{g}). && Q\mbox{ univalent}
		\end{xalignat*}
		`$\Leftarrow$': Assume $Q\sqsubseteq Q;(\id_B\sqcap f;\trans{g})$. Then we get
		\begin{xalignat*}{2}
			Q;f
			&\sqsubseteq Q;(\id_B\sqcap f;\trans{g});f && \mbox{assumption}\\
			&= Q;(\id_B\sqcap g;\trans{f});f && \mbox{Lemma \ref{Lem:PartId}(3)}\\
			&= Q;(f\sqcap g) && \mbox{Lemma \ref{Lem:Univ}(3)}\\
			&\sqsubseteq Q;g.
		\end{xalignat*}
		The opposite inclusion follows analogously.
	\item This follows immediately from 1.\ and 2.\qed
\end{enumerate}
\end{proof}

In the remainder of the paper we will denote by ${\rm Map}(\kat{R}[A,B])$ the maps with source $A$ and target $B$. 

Another important class of relations is given by orderings.

\begin{definition}
A relation $R:A\to A$ is called
\begin{enumerate}
\item reflexive iff $\id_A\sqsubseteq R$,
\item transitive iff $R;R\sqsubseteq R$,
\item antisymmetric iff $R\sqcap\trans{R}\sqsubseteq\id_A$,
\item an order iff $R$ is reflexive, transitive, and antisymmetric,
\item a linear order iff $R$ is an order with $R\sqcup\trans{R}=\Top_{AA}$.
\end{enumerate}
\end{definition}

The following lemma will be needed later in this paper several times. It shows how to use the antisymmetry of an order to establish the equality of two maps.

\begin{lemma}\label{Lem:AntiSymm}
Let $f;g:A\to B$ be maps and $E:B\to B$ an order. If $f\sqsubseteq g;E$ and $g\sqsubseteq f;E$, then $f=g$.
\end{lemma}

\begin{proof}
First $g\sqsubseteq f;E$ implies $\id_A\sqsubseteq f;E;\trans{g}$, and then $f\sqsubseteq g;\trans{E}$ by applying Lemma \ref{Lem:Maps}(1) twice.
From this we conclude
\begin{xalignat*}{2}
    f
    &\sqsubseteq g;E\sqcap g;\trans{E} && \mbox{assumption and above}\\
    &= g;(E\sqcap\trans{E}) && \mbox{Lemma \ref{Lem:Maps}(1)}\\
    &\sqsubseteq g.
\end{xalignat*}
Since both sides of the inclusion above are maps we obtain $f=g$ by Lemma \ref{Lem:Univ}(2).\qed
\end{proof}

If $E$ is an order we define
\begin{xalignat*}{2}
    \ma{E}{R}  &:= \lres{\trans{R}}{E},\\
    \mi{E}{R}  &:= \lres{\trans{R}}{\trans{E}},\\
    \lub{E}{R} &:= \ma{E}{R}\sqcap\mi{E}{\ma{E}{R}},\\
    \glb{E}{R} &:= \mi{E}{R}\sqcap\ma{E}{\mi{E}{R}}.
\end{xalignat*}
For concrete relations the construction $\ma{E}{R}$ relates $b$ with the upper bounds of the set of elements
related to $b$ in $R$, i.e., the image $\{a\mid (b,a)\in R\}$ of $b$ in $R$. Similarly, $\mi{E}{R}$ computes the lower bounds. Finally, $\lub{E}{R}$ (resp.\ $\glb{E}{R}$)
maps $b$ to the least upper (greatest lower) bound of the image of $b$ in $R$.

Some basic properties of these constructions are collected in the next lemma.

\begin{lemma}\label{Lem:BoundLemma}
Let $E:A\to A$ be an order, $f:C\to B$ a map, and $R,S:B\to A$. Then we have:
\begin{enumerate}
\item $R\sqsubseteq\mi{E}{S}$ iff $S\sqsubseteq\ma{E}{R}$.
\item $R\sqsubseteq\mi{E}{\lub{E}{R}}$ and $R\sqsubseteq\ma{E}{\glb{E}{R}}$.
\item $\ma{E}{R}=\ma{E}{\mi{E}{\ma{E}{R}}}$ and $\mi{E}{R}=\mi{E}{\ma{E}{\mi{E}{R}}}$.
\item $\lub{E}{R}$ and $\glb{E}{R}$ are univalent.
\item $\lub{E}{R}=\glb{E}{\ma{E}{R}}$ and $\glb{E}{R}=\lub{E}{\mi{E}{R}}$.
\item $f;\ma{E}{R}=\ma{E}{f;R}$ and $f;\mi{E}{R}=\mi{E}{f;R}$.
\item $\ma{E}{\id_A}=E$ and $\mi{E}{\id_A}=\trans{E}$.
\item $f;\lub{E}{R}=\lub{E}{f;R}$ and $f;\glb{E}{R}=\glb{E}{f;R}$.
\item If $\lub{E}{R}$ is total, then $R\sqsubseteq\lub{E}{R};\trans{E}$ and if $\glb{E}{R}$ is total, then $R\sqsubseteq\glb{E}{R};E$.
\item $R\sqsubseteq\mi{E}{S}$ implies $\lub{E}{R}\sqsubseteq\mi{E}{S}$ and $R\sqsubseteq\ma{E}{S}$ implies $\glb{E}{R}\sqsubseteq\ma{E}{S}$.
\item If $p:1\to A$ is a map, then $R\sqsubseteq p;\trans{E}$ implies $\lub{E}{R}\sqsubseteq p;\trans{E}$ and $R\sqsubseteq p;E$ implies $\glb{E}{R}\sqsubseteq p;E$.
\end{enumerate}
\end{lemma}

\begin{proof}
\begin{enumerate}
\item We immediately obtain
    \begin{xalignat*}{2}
        R\sqsubseteq\mi{E}{S}
        &\iff R\sqsubseteq\lres{\trans{S}}{\trans{E}}\\
        &\iff \trans{S};R\sqsubseteq\trans{E}\\
        &\iff \trans{R};S\sqsubseteq E\\
        &\iff S\sqsubseteq\lres{\trans{R}}{E}\\
        &\iff S\sqsubseteq\ma{E}{R}
    \end{xalignat*}
\item We have $\lub{E}{R}\sqsubseteq\ma{E}{R}$ so that we obtain $R\sqsubseteq\mi{E}{\lub{E}{R}}$ from (1).
      The second property follows analogously.
\item First we have $\ma{E}{R}\sqsubseteq\ma{E}{R}$ which implies $R\sqsubseteq\mi{E}{\ma{E}{R}}$ by (1).
      We conclude $\trans{R};(\lres{\trans{\mi{E}{\ma{E}{R}}}}{E})\sqsubseteq\trans{\mi{E}{\ma{E}{R}}};(\lres{\trans{\mi{E}{\ma{E}{R}}}}{E})\sqsubseteq E$
      so that $\ma{E}{\mi{E}{\ma{E}{R}}}=\lres{\trans{\mi{E}{\ma{E}{R}}}}{E}\sqsubseteq\lres{\trans{R}}{E}=\ma{E}{R}$ follows.
      The converse inclusion follows immediately from (1). The second property is shown analogously.
\item First we have $\trans{\ma{E}{R}};\mi{E}{\ma{E}{R}}=\trans{\ma{E}{R}};(\lres{\trans{\ma{E}{R}}}{\trans{E}})\sqsubseteq\trans{E}$.
      We conclude
      \begin{xalignat*}{2}
        \lefteqn{\trans{\lub{E}{R}};\lub{E}{R}}\\
        &\sqsubseteq \trans{\ma{E}{R}};\mi{E}{\ma{E}{R}}\sqcap\trans{\mi{E}{\ma{E}{R}}};\ma{E}{R}\\
        &\sqsubseteq \trans{E}\sqcap E && \mbox{see above}\\
        &= \id_A.
      \end{xalignat*}
      The second property is shown analogously.
\item We immediately obtain
      \begin{xalignat*}{2}
        \glb{E}{\ma{E}{R}}
        &= \mi{E}{\ma{E}{R}}\sqcap\ma{E}{\mi{E}{\ma{E}{R}}}\\
        &= \mi{E}{\ma{E}{R}}\sqcap\ma{E}{R} && \mbox{by (3)}\\
        &= \lub{E}{R}.
      \end{xalignat*}
      The second property is shown analogously.
\item We compute
    \begin{xalignat*}{2}
        f;\ma{E}{R}
        &= f;(\lres{\trans{R}}{E})\\
        &= \lres{(\trans{R};\trans{f})}{E} && \mbox{Lemma \ref{Lem:Maps}(3)}\\
        &= \lres{\trans{(f;R)}}{E}\\
        &= \ma{E}{f;R}.
    \end{xalignat*}
    The second property is shown analogously.
\item This follows immediately from Lemma \ref{Lem:ResProps}(4).
\item We immediately get
    \begin{xalignat*}{2}
        f;\lub{E}{R}
        &= f;(\ma{E}{R}\sqcap\mi{E}{\ma{E}{R}})\\
        &= f;\ma{E}{R}\sqcap f;\mi{E}{\ma{E}{R}} && \mbox{Lemma \ref{Lem:Univ}(1)}\\
        &= \ma{E}{f;R}\sqcap\mi{E}{\ma{E}{f;R}} && \mbox{by (6)}\\
        &= \lub{E}{f;R}.
    \end{xalignat*}
    As in the previous proofs the second property follows analogously.
\item This follows immediately from (2), (4), (6), and (7).
\item We immediately compute
	\begin{xalignat*}{2}
		\lub{E}{R}
		&\sqsubseteq \mi{E}{\ma{E}{R}}\\
		&= \lres{\trans{(\lres{\trans{R}}{E})}}{\trans{E}}\\
		&\sqsubseteq \lres{\trans{(\lres{\trans{\mi{E}{S}}}{E})}}{\trans{E}} && \mbox{assumption and Lemma \ref{Lem:ResProps}(1)}\\
		&= \mi{E}{\ma{E}{\mi{E}{S}}}\\
		&= \mi{E}{S}. && \mbox{by (3)}
	\end{xalignat*}
	The second property is shown analogously.
\item This follows immediately from (6), (7), and (10).\qed
\end{enumerate}
\end{proof}

We call an order compete if it admits a least upper bound, or equivalently a greatest lower bound, for all subsets.
Relation algebraically this becomes the following definition.

\begin{definition}
An order relation $E:A\to A$ is called complete iff  $\lub{E}{R}$ is total for all objects $B$ and relations $R:B\to A$.
\end{definition}

Please note that if $E$ is complete, then $\lub{E}{R}$ is actually a map by Lemma \ref{Lem:BoundLemma}(4). Furthermore, Lemma
\ref{Lem:BoundLemma}(5) shows that for every complete order $E$ the relation $\glb{E}{R}$ is also a map.

\begin{definition}
Let $E_A:A\to A$ and $E_B:B\to B$ be orderings. A map $f:A\to B$ is called monotone with respect to $E_A$ and $E_B$ iff $E_A;f\sqsubseteq f;E_B$.
\end{definition}

We will call a map $f$ monotone if it the ordering involved are obvious from the context. Furthermore, a simple computation shows that monotone
maps are closed under composition, i.e., that if $f:A\to B$ and $g:B\to C$ are monotone, then so is $f;g$.

\subsection{Unit}

The first additional construction we are interested in is the notion of a unit \cite{Freyd}. A unit is an abstract version of a singleton set.
In the subcategory of maps the unit becomes a terminal object.

\begin{definition}
An object $1$ is called a unit iff $\Top_{11}=\id_1$ and $\Top_{A1}$ is total for every $A$.
\end{definition}

Even though one can easily prove $\Top_{AA};\Top_{AB}=\Top_{AB}=\Top_{AB};\Top_{BB}$ the general equation $\Top_{AB};\Top_{BC}=\Top_{AC}$ is not necessarily valid. However, in the case $B=1$ the equation is again true.

\begin{lemma}\label{Lem:UnitTop}
We have $\Top_{A1};\Top_{1B}=\Top_{AB}$ for all objects $A$ and $B$.
\end{lemma}

\begin{proof}
We compute
\begin{xalignat*}{2}
    \Top_{AB}
    &\sqsubseteq \Top_{A1};\trans{\Top}_{A1};\Top_{AB} && \mbox{$\Top_{A1}$ total}\\
    &= \Top_{A1};\Top_{1A};\Top_{AB}\\
    &\sqsubseteq \Top_{A1};\Top_{1B}.
\end{xalignat*}
The opposite inclusion is trivial.\qed
\end{proof}

\subsection*{Relational Products}

In this section we are interested in an abstract version of the cartesian product of two sets. We use the
definition of a relational product introduced in \cite{Schmidt}. This construction corresponds to a categorical product in the
subcategory of maps. In \cite{Freyd} this construction is called a tabulation of $\Top$, or if we assume all possible relational products, then the corresponding allegory is called pre-tabular.
Please note that the relational product can also be seen as a tensor product, i.e., together with a unit from the previous section it establishes 
a symmetric monoidal category. 

\begin{definition}
The relational product of two objects $A$ and $B$ is an object $A\times B$ together with
two relations $\pi:A\times B\to A$ and $\rho:A\times B\to B$ so that the following equations hold
$$ \trans{\pi};\pi\sqsubseteq\id_A,~~~~\trans{\rho};\rho\sqsubseteq\id_B,~~~~\trans{\pi};\rho=\Top_{AB},~~~~\pi;\trans{\pi}\sqcap\rho;\trans{\rho}=\id_{A\times B}. $$
\end{definition}

For $Q:C\to A, R:C\to B, S:A\to D, T:B\to D, U:A\to C$ and $U:B\to D$ we define the operation $Q\olessthan R:C\to A\times B$, $S\ogreaterthan T:A\times B\to B$, and $U\otimes V:A\times B\to C\times D$ by
\begin{xalignat*}{2}
    Q\olessthan R &:= Q;\trans{\pi}\sqcap R;\trans{\rho},\\
    S\ogreaterthan T &:= \pi;S\sqcap\rho;T,\\
    U\otimes V &:= \pi;U;\trans{\pi}\sqcap\rho;V;\trans{\rho}.
\end{xalignat*}

The following properties follow immediately from the definitions above. We will use them throughout the paper without mentioning.
\begin{xalignat*}{2}
	\trans{(Q\olessthan R)} &= \trans{Q}\ogreaterthan\trans{R}, &\trans{(S\ogreaterthan T)} &= \trans{S}\olessthan\trans{T},\\
	\trans{(U\otimes V)} &= \trans{U}\otimes\trans{V}, & U\otimes V &= \pi;U\olessthan\rho;V,\\
	U\otimes V &= U;\trans{\pi}\ogreaterthan V;\trans{\rho}, & \id_A\otimes\id_B &= \id_{A\times B},\\
	\pi\olessthan\rho &= \id_{A\times B}, & \trans{\pi}\ogreaterthan\trans{\rho} &= \id_{A\times B}.
\end{xalignat*}

A proof of the following lemma can be found in \cite{RedBible,Book,Zierer,Zierer2}.

\begin{lemma}\label{Lem:Product}
Let $Q:C\to A, R:C\to B$ and $U:A\times B\to C$ be relations and $S:B\to C$ and $T:A\to C$ be injective. Then we have:
\begin{enumerate}
    \item $(Q\olessthan R);\pi=Q\sqcap R;\Top_{BA}$ and $(Q\olessthan R);\rho=Q;\Top_{AB}\sqcap R$.
    \item If $R$ is total, then $(Q\olessthan R);\pi=Q$, and if $Q$ is total, then $(Q\olessthan R);\rho=R$.
    \item $\pi;\trans{\pi};(\rho;S\sqcap U)\sqcap\rho;S=\rho;S\sqcap U$ and $\rho;\trans{\rho};(\pi;T\sqcap U)\sqcap\pi;T=\pi;T\sqcap U$.
    \item If $Q$ and $R$ are univalent, then so is $Q\olessthan R$.    
    \item If $Q$ and $R$ are maps, then so is $Q\olessthan R$.
\end{enumerate}
\end{lemma}

Please note that (2) of the previous lemma immediately implies 
$$ (Q\otimes R);\pi=(\pi;Q\olessthan\rho;R);\pi=\pi;Q$$
if $R$ is total. Furthermore, since $U\otimes V=\pi;U\olessthan\rho;V$ and $\pi$ and $\rho$ are maps, (4) and (5) of the previous lemma
implies that $U\otimes V$ is univalent (resp.\ a map) if $U$ and $V$ are univalent (resp.\ a map). In the remainder of the paper we will simply refer 
to Lemma \ref{Lem:Product}(2) (resp.\ (4) or (5)) if used as indicated above.

The sharpness property of relational products is the question whether the following equation
$$ (Q\olessthan R);(S\ogreaterthan T)=Q;S\sqcap R;T $$
holds for all suitable relations. It is easy to verify this for concrete relations but the equation
does not follow from axioms alone \cite{Maddux} and is closely related to the representation problem of allegories.
Several properties implying sharpness were shown in \cite{SchmidtWinter}. In this paper we will use the fact that
if we require sufficient additional structure, i.e., the existence of all products, we are able to show sharpness.
We start with the inclusion $\sqsubseteq$ which is always valid.

\begin{lemma}\label{Lem:SharpGRE}
Let be $Q_1:C\to A$, $Q_2:C\to B$, $R_1:D\to A$, $R_2:D\to B$. Furthermore, assume that $S_1:E\to A$ and $S_2:E\to B$ are univalent. Then
we have
$$ (Q_1;\trans{S}_1\sqcap Q_2;\trans{S}_2);(S_1;\trans{R}_1\sqcap S_2;\trans{R}_2)\sqsubseteq Q_1;\trans{R}_1\sqcap Q_2;\trans{R}_2. $$
\end{lemma}

\begin{proof}
Consider the following computation
\begin{xalignat*}{2}
    (Q_1;\trans{S}_1\sqcap Q_2;\trans{S}_2);(S_1;\trans{R}_1\sqcap S_2;\trans{R}_2)
    &\sqsubseteq Q_1;\trans{S}_1;S_1;\trans{R}_1\sqcap Q_2;\trans{S}_2;S_2;\trans{R}_2\\
    &\sqsubseteq Q_1;\trans{R}_1\sqcap Q_2;\trans{R}_2\tag*{$\Box$}
\end{xalignat*}
\end{proof}

For the converse inclusion we start with the following lemma which was first shown in \cite{Desharnais97}.

\begin{lemma}\label{Lem:Desharnais}
Let be $Q_1:C\to A$, $Q_2:C\to B$, $R_1:D\to A$, $R_2:D\to B$, $S_1:E\to A$, and $S_2:E\to B$ with
$$ \trans{Q}_1;Q_2\sqcap\trans{R}_1;R_2\sqsubseteq\trans{S}_1;S_2. $$
If there is an object $F$ and two relations $T:F\to C$ and $U:F\to A$ with
\begin{xalignat*}{2}
    & Q_1;\trans{U};U\sqsubseteq Q_1,\\
    & R_1;\trans{U};U\sqsubseteq R_1,\\
    & Q_1\sqcap Q_2;\trans{R}_2;R_1\sqsubseteq\trans{T};U,\\
    & \trans{T};T;Q_2\sqsubseteq Q_2,
\end{xalignat*}
then we have
$$ Q_1;\trans{R}_1\sqcap Q_2;\trans{R}_2\sqsubseteq (Q_1;\trans{S}_1\sqcap Q_2;\trans{S}_2);(S_1;\trans{R}_1\sqcap S_2;\trans{R}_2). $$
\end{lemma}

Now we combine the previous two lemmas, require the existence of a suitable relational product and obtain the following result.

\begin{lemma}
Let be $Q_1:C\to A$, $Q_2:C\to B$, $R_1:D\to A$, $R_2:D\to B$, $S_1:E\to A$, and $S_2:E\to B$ with $S_1$ and $S_2$ univalent and
$$ \trans{Q}_1;Q_2\sqcap\trans{R}_1;R_2\sqsubseteq\trans{S}_1;S_2. $$
Furthermore, assume that the product $C\times A$ exists. Then we have
$$ Q_1;\trans{R}_1\sqcap Q_2;\trans{R}_2=(Q_1;\trans{S}_1\sqcap Q_2;\trans{S}_2);(S_1;\trans{R}_1\sqcap S_2;\trans{R}_2). $$
\end{lemma}

\begin{proof}
The inclusion $\sqsupseteq$ follows from Lemma \ref{Lem:SharpGRE}. For the converse inclusion we recognize that $\pi:C\times A\to C$ and
$\rho:C\times A\to A$ are univalent with $\trans{\pi};\rho=\Top_{CA}$ so these two relations satisfy all requirements of Lemma \ref{Lem:Desharnais}.\qed
\end{proof}

Please note that the previous lemma shows sharpness if the additional product exists since for $S_1=\pi$ and $S_2=\rho$ we have $\trans{S}_1;S_2=\trans{\pi};\rho=\Top$.

For the remainder of this paper we will assume that the Heyting category has all products so that sharpness is always valid. As an immediate consequence we obtain
that paring operation $\olessthan$ and $\otimes$ preserve composition in both parameters, i.e., we have
$$ (Q\olessthan R);(U\otimes V) = Q;U\olessthan R;V\mbox{ and } (S\otimes T);(U\otimes V) = S;U\otimes T;V$$
for appropriate relations $Q,R,S,T,U$ and $V$. 

Please note that requiring all relational products implies that the Heyting category is pre-tabular \cite{Freyd} and can, therefore, be represented in the category of relations
over a regular category. On the other hand, some additional properties of the relations involved such as univalency also imply sharpness. In almost all cases where we use the
sharpness property the existence of all products could be replaced by some weaker properties. We require the existence of all relational products for convenience even though
in most cases it is not strictly required.

We now define three relations $\swap_{AB}:A\times B\to B\times A$, $\assoc_{ABC}:(A\times B)\times C\to A\times(B\times C)$ and $\comp_{ABC}:(A\times B)\times (B\times C)\to A\times C$ that we will use later for internalization of the operations on relations. These relations are defined by
\begin{xalignat*}{2}
    \swap_{AB} &:= \rho\olessthan\pi,\\
    \assoc_{ABC} &:= \pi;\pi\olessthan(\pi;\rho\olessthan\rho),\\
    \comp_{ABC} &:= (\id_{(A\times B)\times(B\times C)}\sqcap\pi;\rho;\trans{\pi};\trans{\rho});(\pi\otimes\rho).
\end{xalignat*}

The relation $\swap_{AB}$ is the isomorphism between $A\times B$ and $B\times A$ and will be used in an internal version of converse. Similarly, $\comp_{ABC}$ will be used in an internal version of composition. The relation $\assoc_{ABC}$ is just the isomorphism between the products $(A\times B)\times C$ and $A\times(B\times C)$. The following lemma shows some basic properties of these relations. In particular, (10) shows that $\comp$ is associative.

\begin{lemma}\label{Lem:SwapETC}
\begin{enumerate}
	\item $\swap_{AB}=\trans{\rho}\ogreaterthan\trans{\pi}=\pi;\trans{\rho}\sqcap\rho;\trans{\pi}$,
	\item $\assoc_{ABC}=(\trans{\pi}\ogreaterthan\trans{\pi};\trans{\rho})\ogreaterthan\trans{\rho};\trans{\rho}=\pi;\pi;\trans{\pi}\sqcap\pi;\rho;\trans{\pi};\trans{\rho}\sqcap\rho;\trans{\rho};\trans{\rho}$,
	\item $\comp_{ABC}=(\pi\sqcap\rho;\pi;\trans{\rho});\pi;\trans{\pi}\sqcap(\rho\sqcap\pi;\rho;\trans{\pi});\rho;\trans{\rho}$,
	\item $\trans{\swap}_{AB}=\swap_{BA}$,
    \item $\swap_{AB};\swap_{BA}=\id_{A\times B}$ and $\swap_{BA};\swap_{AB}=\id_{B\times A}$,
    \item $(Q\olessthan R);\swap_{AB}=R\olessthan Q$ for all $Q:D\to A$ and $R:D\to B$,
    \item $\assoc_{ABC};\trans{\assoc}_{ABC}=\id_{(A\times B)\times C}$ and $\trans{\assoc}_{ABC};\assoc_{ABC}=\id_{A\times (B\times C)}$,
    \item $(Q\olessthan(R\olessthan S));\trans{\assoc}_{ABC}=(Q\olessthan R)\olessthan S$ and $((Q\olessthan R)\olessthan S);\assoc_{ABC}=Q\olessthan(R\olessthan S)$
              for all $Q:D\to A$, $R:D\to B$ and $S:D\to C$,
    \item $\comp_{ABC};\swap_{AC}=\swap_{(A\times B)(B\times C)};(\swap_{BC}\otimes\swap_{AB});\comp_{CBA}$,
    \item $(\comp_{ABC}\otimes\id_{C\times D});\comp_{ACD}=\assoc;(\id_{A\times B}\otimes\comp_{BCD});\comp_{ABD}$.
\end{enumerate}
\end{lemma}

\begin{proof}
\begin{enumerate}
	\item[1-2.] These properties follow immediately from the definition of the two relations, the operations $\olessthan$ and $\ogreaterthan$ and the fact that the projections are maps.
	\setcounter{enumi}{2}
	\item We use the abbreviation $i:=\id_{(A\times B)\times(B\times C)}\sqcap\pi;\rho;\trans{\pi};\trans{\rho}$ and compute
	    \begin{xalignat*}{2}
	        \comp
	        &= i;(\pi\otimes\rho)\\
	        &= i;(\pi;\pi;\trans{\pi}\sqcap\rho;\rho;\trans{\rho})\\
	        &= i;\pi;\pi;\trans{\pi}\sqcap i;\rho;\rho;\trans{\rho} && \mbox{Lemma \ref{Lem:Univ}(1)}\\
	        &= \trans{i};\pi;\pi;\trans{\pi}\sqcap i;\rho;\rho;\trans{\rho} && \mbox{Lemma \ref{Lem:PartId}(3)}\\	        
	        &= (\id\sqcap\rho;\pi;\trans{\rho};\trans{\pi});\pi;\pi;\trans{\pi}\sqcap(\id\sqcap\pi;\rho;\trans{\pi};\trans{\rho});\rho;\rho;\trans{\rho}\\
	        &= (\pi\sqcap\rho;\pi;\trans{\rho});\pi;\trans{\pi}\sqcap(\rho\sqcap\pi;\rho;\trans{\pi});\rho;\trans{\rho}. && \mbox{Lemma \ref{Lem:Univ}(3)}
	    \end{xalignat*}
	\item This is shown by
		\begin{xalignat*}{2}
			\trans{\swap}_{AB}
			&= \trans{(\rho\olessthan\pi)}\\
			&= \trans{\rho}\ogreaterthan\trans{\pi}\\
			&= \swap_{BA}. && \mbox{by (1)}
		\end{xalignat*}
	\item We immediately compute
	    \begin{xalignat*}{2}
	        \swap_{AB};\swap_{BA}
	        &= \swap_{AB};\trans{\swap}_{AB} && \mbox{by (4)}\\
	        &= (\pi\olessthan\rho);\trans{(\pi\olessthan\rho)}\\	        
	        &= (\pi\olessthan\rho);(\trans{\pi}\ogreaterthan\trans{\rho})\\
	        &= \pi;\trans{\pi}\sqcap\rho;\trans{\rho} && \mbox{sharpness}\\
	        &= \id_{A\times B}.
	    \end{xalignat*}
	    The second property follows analogously.	
	\item Consider the following
		\begin{xalignat*}{2} 
			(Q\olessthan R);\swap_{AB}
			&= (Q\olessthan R);(\trans{\rho}\ogreaterthan\trans{\pi}) && \mbox{by (1)}\\
			&= Q;\trans{\rho}\sqcap R;\trans{\pi} && \mbox{sharpness}\\
			&= R\olessthan Q.
		\end{xalignat*}
	\item We obtain
		 \begin{xalignat*}{2}
	       \lefteqn{\assoc_{ABC};\trans{\assoc}_{ABC}}\\
	        &= (\pi;\pi\olessthan(\pi;\rho\olessthan\rho));\trans{(\pi;\pi\olessthan(\pi;\rho\olessthan\rho))}\\	        
	        &= (\pi;\pi\olessthan(\pi;\rho\olessthan\rho));(\trans{\pi};\trans{\pi}\ogreaterthan(\trans{\rho};\trans{\pi}\ogreaterthan\trans{\rho}))\\	        
	        &= \pi;\pi;\trans{\pi};\trans{\pi}\sqcap(\pi;\rho\olessthan\rho);(\trans{\rho};\trans{\pi}\ogreaterthan\trans{\rho}) && \mbox{sharpness}\\	        
	        &= \pi;\pi;\trans{\pi};\trans{\pi}\sqcap\pi;\rho;\trans{\rho};\trans{\pi}\sqcap\rho;\trans{\rho} && \mbox{sharpness}\\	        
	        &= \pi;(\pi;\trans{\pi}\sqcap\rho;\trans{\rho});\trans{\pi}\sqcap\rho;\trans{\rho} && \mbox{Lemma \ref{Lem:Univ}(1)}\\	        
	        &= \pi;\trans{\pi}\sqcap\rho;\trans{\rho}\\
	        &= \id_{(A\times B)\times C}.
	    \end{xalignat*}
	    The second property follows analogously.	
	\item We immediately compute
		\begin{xalignat*}{2}
			\lefteqn{(Q\olessthan(R\olessthan S));\trans{\assoc}}\\
			&= (Q\olessthan(R\olessthan S));(\trans{\pi};\trans{\pi}\ogreaterthan(\trans{\rho};\trans{\pi}\ogreaterthan\trans{\rho}))\\
			&= Q;\trans{\pi};\trans{\pi}\sqcap(R\olessthan S);(\trans{\rho};\trans{\pi}\ogreaterthan\trans{\rho}) && \mbox{sharpness}\\
			&= Q;\trans{\pi};\trans{\pi}\sqcap R;\trans{\rho};\trans{\pi}\sqcap S;\trans{\rho} && \mbox{sharpness}\\
			&= (Q;\trans{\pi}\sqcap R;\trans{\rho});\trans{\pi}\sqcap S;\trans{\rho} && \mbox{Lemma \ref{Lem:Univ}(1)}\\
			&= (Q\olessthan R)\olessthan S.
		\end{xalignat*}
	\item In this proof we will simply write $\id$ instead of $\id_{(A\times B)\times(B\times C)}$. We have
		\begin{xalignat*}{2}
			\lefteqn{(\swap\otimes\swap);(\id\sqcap\pi;\rho;\trans{\pi};\trans{\rho})}\\
			&= (\swap\otimes\swap)\sqcap(\swap\otimes\swap);\pi;\rho;\trans{\pi};\trans{\rho} && \mbox{Lemma \ref{Lem:Univ}(1)}\\
			&= (\swap\otimes\swap)\sqcap\pi;\swap;\rho;\trans{\pi};\trans{\rho} && \mbox{Lemma \ref{Lem:Product}(2)}\\
			&= (\swap\otimes\swap)\sqcap\pi;\pi;\trans{\pi};\trans{\rho} && \mbox{Lemma \ref{Lem:Product}(2)}\\
			&= (\id\sqcap\pi;\pi;\trans{\pi};\trans{\rho};\trans{(\swap\otimes\swap)});(\swap\otimes\swap) && \mbox{Lemma \ref{Lem:Univ}(3)}\\
			&= (\id\sqcap\pi;\pi;\trans{\pi};\trans{\swap};\trans{\rho});(\swap\otimes\swap) && \mbox{Lemma \ref{Lem:Product}(2)}\\	
			&= (\id\sqcap\pi;\pi;\trans{\rho};\trans{\rho});(\swap\otimes\swap) && \mbox{Lemma \ref{Lem:Product}(2)}
		\end{xalignat*}
		and
		\begin{xalignat*}{2}
			\lefteqn{\swap;(\id\sqcap\pi;\pi;\trans{\rho};\trans{\rho})}\\
			&= \swap\sqcap\swap;\pi;\pi;\trans{\rho};\trans{\rho} && \mbox{Lemma \ref{Lem:Univ}(1)}\\
			&= \swap\sqcap\rho;\pi;\trans{\rho};\trans{\rho} && \mbox{Lemma \ref{Lem:Product}(2)}\\
			&= (\id\sqcap\rho;\pi;\trans{\rho};\trans{\rho};\trans{\swap});\swap && \mbox{Lemma \ref{Lem:Univ}(3)}\\
			&= (\id\sqcap\rho;\pi;\trans{\rho};\trans{\pi});\swap && \mbox{Lemma \ref{Lem:Product}(2)}\\
			&= (\id\sqcap\pi;\rho;\trans{\pi};\trans{\rho});\swap. && \mbox{Lemma \ref{Lem:PartId}(3)}
		\end{xalignat*}
		This immediately implies
		\begin{xalignat*}{2}
			\lefteqn{\swap;(\swap\otimes\swap);\comp}\\
			&= \swap;(\swap\otimes\swap);(\id\sqcap\pi;\rho;\trans{\pi};\trans{\rho});(\pi\otimes\rho)\\
			&= \swap;(\id\sqcap\pi;\pi;\trans{\rho};\trans{\rho});(\swap\otimes\swap);(\pi\otimes\rho) && \mbox{see above}\\
			&= (\id\sqcap\pi;\rho;\trans{\pi};\trans{\rho});\swap;(\swap\otimes\swap);(\pi\otimes\rho) && \mbox{see above}\\
			&= (\id\sqcap\pi;\rho;\trans{\pi};\trans{\rho});\swap;(\swap;\pi\otimes\swap;\rho) && \mbox{sharpness}\\
			&= (\id\sqcap\pi;\rho;\trans{\pi};\trans{\rho});\swap;(\rho\otimes\pi) && \mbox{Lemma \ref{Lem:Product}(2)}\\
			&= (\id\sqcap\pi;\rho;\trans{\pi};\trans{\rho});(\rho\olessthan\pi);(\rho;\trans{\pi}\ogreaterthan\pi;\trans{\rho})\\	
			&= (\id\sqcap\pi;\rho;\trans{\pi};\trans{\rho});(\rho;\rho;\trans{\pi}\sqcap\pi;\pi;\trans{\rho}) && \mbox{sharpness}\\
			&= (\id\sqcap\pi;\rho;\trans{\pi};\trans{\rho});(\rho;\rho;\trans{\rho};\swap\sqcap\pi;\pi;\trans{\pi};\swap) && \mbox{Lemma \ref{Lem:Product}(2)}\\
			&= (\id\sqcap\pi;\rho;\trans{\pi};\trans{\rho});(\rho;\rho;\trans{\rho}\sqcap\pi;\pi;\trans{\pi});\swap && \mbox{Lemma \ref{Lem:Univ}(1)}\\
			&= (\id\sqcap\pi;\rho;\trans{\pi};\trans{\rho});(\pi\otimes\rho);\swap\\
			&= \comp;\swap.
		\end{xalignat*}
	\item Again we will simply write $\id$ instead of $\id_{(A\times B)\times(B\times C)}$, and we will use the following abbreviations:
		\begin{xalignat*}{2}
			i &:= \id\sqcap\pi;\rho;\trans{\pi};\trans{\rho},\\
			j_1 &:= \id\sqcap\pi;\rho;\rho;\trans{\pi};\trans{\rho},\\
			j_2 &:= \id\sqcap\pi;\rho;\trans{\pi};\trans{\pi};\trans{\rho},\\
			k_1 &:= \id\sqcap\pi;\pi;\rho;\trans{\pi};\trans{\rho};\trans{\pi}\sqcap\pi;\rho;\rho;\trans{\pi};\trans{\rho},\\
			k_2 &:= \id\sqcap\rho;\pi;\rho;\trans{\pi};\trans{\rho};\trans{\rho}\sqcap\pi;\rho;\trans{\pi};\trans{\pi};\trans{\rho}.
		\end{xalignat*}
		Then we have
		\begin{xalignat*}{2}
			(i\otimes\id);j_1
			&= (\pi;i;\trans{\pi}\sqcap\rho;\trans{\rho});j_1\\
			&=  (\pi;\trans{\pi}\sqcap\pi;\pi;\rho;\trans{\pi};\trans{\rho};\trans{\pi}\sqcap\rho;\trans{\rho});j_1  && \mbox{Lemma \ref{Lem:Univ}(1)}\\
			&=  (\id\sqcap\pi;\pi;\rho;\trans{\pi};\trans{\rho};\trans{\pi});j_1\\
			&=  \id\sqcap\pi;\pi;\rho;\trans{\pi};\trans{\rho};\trans{\pi}\sqcap j_1 && \mbox{Lemma \ref{Lem:PartId}(1)}\\
			&= k_1,\\
			(\id\otimes i);j_2
			&= (\pi;\trans{\pi}\sqcap\rho;i;\trans{\rho});j_2\\
			&=  (\pi;\trans{\pi}\sqcap\rho;\trans{\rho}\sqcap\rho;\pi;\rho;\trans{\pi};\trans{\rho};\trans{\rho});j_2  && \mbox{Lemma \ref{Lem:Univ}(1)}\\
			&=  (\id\sqcap\rho;\pi;\rho;\trans{\pi};\trans{\rho};\trans{\rho});j_2\\
			&=  \id\sqcap\rho;\pi;\rho;\trans{\pi};\trans{\rho};\trans{\rho}\sqcap j_2 && \mbox{Lemma \ref{Lem:PartId}(1)}\\
			&= k_2.
		\end{xalignat*}
		Furthermore, we obtain
		\begin{xalignat*}{2}
			\lefteqn{((\pi\otimes\rho)\otimes\id);i}\\
			&= ((\pi\otimes\rho)\otimes\id)\sqcap((\pi\otimes\rho)\otimes\id);\pi;\rho;\trans{\pi};\trans{\rho} && \mbox{Lemma \ref{Lem:Univ}(1)}\\			
			&= (\id\sqcap((\pi\otimes\rho)\otimes\id);\pi;\rho;\trans{\pi};\trans{\rho};\trans{((\pi\otimes\rho)\otimes\id)});((\pi\otimes\rho)\otimes\id) && \mbox{Lemma \ref{Lem:Univ}(3)}\\			  							
			&= (\id\sqcap((\pi\otimes\rho)\otimes\id);\pi;\rho;\trans{\pi};\trans{\rho};((\trans{\pi}\otimes\trans{\rho})\otimes\id));((\pi\otimes\rho)\otimes\id)\\			
			&= (\id\sqcap\pi;(\pi\otimes\rho);\rho;\trans{\pi};\trans{\rho});((\pi\otimes\rho)\otimes\id) && \mbox{Lemma \ref{Lem:Product}(1)}\\	
	         &= j_1;((\pi\otimes\rho)\otimes\id)
		\end{xalignat*}
		and similarily
		\begin{xalignat*}{2}
			\lefteqn{(\id\otimes(\pi\otimes\rho));i}\\
			&= (\id\otimes(\pi\otimes\rho))\sqcap(\id\otimes(\pi\otimes\rho));\pi;\rho;\trans{\pi};\trans{\rho} && \mbox{Lemma \ref{Lem:Univ}(1)}\\			
			&= (\id\sqcap(\id\otimes(\pi\otimes\rho));\pi;\rho;\trans{\pi};\trans{\rho};\trans{(\id\otimes(\pi\otimes\rho))});(\id\otimes(\pi\otimes\rho)) && \mbox{Lemma \ref{Lem:Univ}(3)}\\			  							
			&= (\id\sqcap(\id\otimes(\pi\otimes\rho));\pi;\rho;\trans{\pi};\trans{\rho};(\id\otimes(\trans{\pi}\otimes\trans{\rho})));(\id\otimes(\pi\otimes\rho))\\			
			&= (\id\sqcap\pi;\rho;\trans{\pi};(\trans{\pi}\otimes\trans{\rho});\trans{\rho});(\id\otimes(\pi\otimes\rho)) && \mbox{Lemma \ref{Lem:Product}(2)}\\	
	         &= j_2;(\id\otimes(\pi\otimes\rho)).
		\end{xalignat*}
		These properties now imply
		\begin{xalignat*}{2}
			\lefteqn{(\comp_{ABC}\otimes\id_{C\times D});\comp_{ACD}}\\
			&= ((i;(\pi\otimes\rho))\otimes\id);\comp_{ACD}\\
			&= (i\otimes\id);((\pi\otimes\rho)\otimes\id);i;(\pi\otimes\rho) && \mbox{sharpness}\\			
			&= (i\otimes\id);j_1;((\pi\otimes\rho)\otimes\id);(\pi\otimes\rho) && \mbox{see above}\\			
			&= k_1;((\pi\otimes\rho)\otimes\id);(\pi\otimes\rho),  && \mbox{see above}\\
			\lefteqn{(\id_{A\times B}\otimes\comp_{BCD});\comp_{ABD}}\\
			&= (\id\otimes(i;(\pi\otimes\rho)));\comp_{ABD}\\
			&= (\id\otimes i);(\id\otimes(\pi\otimes\rho));i;(\pi\otimes\rho) && \mbox{sharpness}\\			
			&= (\id\otimes i);j_2;(\id\otimes(\pi\otimes\rho));(\pi\otimes\rho) && \mbox{see above}\\			
			&= k_2;(\id\otimes(\pi\otimes\rho));(\pi\otimes\rho). && \mbox{see above}
		\end{xalignat*}
		Furthermore, the following properties
		\begin{xalignat*}{2}
			\assoc;\pi
			&= (\pi;\pi\olessthan(\pi;\rho\olessthan\rho));\pi\\
			&= \pi;\pi, && \mbox{Lemma \ref{Lem:Product}(2)}\\
			\assoc;\rho
			&= (\pi;\pi\olessthan(\pi;\rho\olessthan\rho));\rho\\
			&= \pi;\rho\olessthan\rho, && \mbox{Lemma \ref{Lem:Product}(2)}\\
			\assoc;\rho;\pi
			&= (\pi;\rho\olessthan\rho);\pi, && \mbox{see above}\\
			&= \pi;\rho, && \mbox{Lemma \ref{Lem:Product}(2)}\\
			\assoc;\rho;\rho
			&= (\pi;\rho\olessthan\rho);\rho, && \mbox{see above}\\
			&= \rho. && \mbox{Lemma \ref{Lem:Product}(2)}
         \end{xalignat*}
         immediately imply
         \begin{xalignat*}{2}
         		\lefteqn{\assoc;(\rho;\pi;\rho;\trans{\pi};\trans{\rho};\trans{\rho}\sqcap\pi;\rho;\trans{\pi};\trans{\pi};\trans{\rho});\trans{\assoc}}\\
         		&= \assoc;\rho;\pi;\rho;\trans{\pi};\trans{\rho};\trans{\rho};\trans{\assoc}\sqcap\assoc;\pi;\rho;\trans{\pi};\trans{\pi};\trans{\rho};\trans{\assoc} &&  \mbox{Lemma \ref{Lem:Univ}(1)}\\
         		&= \pi;\rho;\rho;\trans{\pi};\trans{\rho}\sqcap\pi;\pi;\rho;\trans{\pi};\trans{\rho};\trans{\pi}, && \mbox{see above}
         \end{xalignat*}
         and, hence, we obtain 
		\begin{xalignat*}{2}
			\lefteqn{\assoc;k_2}\\
			&= \assoc\sqcap\assoc;(\rho;\pi;\rho;\trans{\pi};\trans{\rho};\trans{\rho}\sqcap\pi;\rho;\trans{\pi};\trans{\pi};\trans{\rho})) &&  \mbox{Lemma \ref{Lem:Univ}(1)}\\				
			&= (\id\sqcap\assoc;(\rho;\pi;\rho;\trans{\pi};\trans{\rho};\trans{\rho}\sqcap\pi;\rho;\trans{\pi};\trans{\pi};\trans{\rho});\trans{\assoc});\assoc &&  \mbox{Lemma \ref{Lem:Univ}(3)}\\				       
			&= (\id\sqcap\pi;\rho;\rho;\trans{\pi};\trans{\rho}\sqcap\pi;\pi;\rho;\trans{\pi};\trans{\rho};\trans{\pi});\assoc &&  \mbox{see above}\\				
			&= k_1;\assoc.
		\end{xalignat*}
		The last property that we need before showing the assertion is
		\begin{xalignat*}{2}
			\lefteqn{\assoc;(\id\otimes(\pi\otimes\rho));(\pi\otimes\rho)}\\
			&= (\pi;\pi\olessthan(\pi;\rho\olessthan\rho));(\id\otimes(\pi\otimes\rho));(\pi\otimes\rho)\\
			&= (\pi;\pi\olessthan(\pi;\rho\olessthan\rho);(\pi\otimes\rho));(\pi\otimes\rho) && \mbox{sharpness}\\
			&= (\pi;\pi\olessthan(\pi;\rho;\pi\olessthan\rho;\rho));(\pi\otimes\rho) && \mbox{sharpness}\\
			&= \pi;\pi;\pi\olessthan(\pi;\rho;\pi\olessthan\rho;\rho);\rho && \mbox{sharpness}\\
			&= \pi;\pi;\pi\olessthan\rho;\rho && \mbox{Lemma \ref{Lem:Product}(2)}\\
			&= \pi;\pi\otimes\rho\\
			&= (\pi\otimes\rho);\pi\otimes\rho && \mbox{Lemma \ref{Lem:Product}(2)}\\
			&= ((\pi\otimes\rho)\otimes\id);(\pi\otimes\rho). && \mbox{sharpness}
		\end{xalignat*}
		Last but not least, we compute
		\begin{xalignat*}{2}
			\lefteqn{\assoc;(\id_{A\times B}\otimes\comp_{BCD});\comp_{ABD}}\\
			&= \assoc;k_2;(\id\otimes(\pi\otimes\rho));(\pi\otimes\rho) && \mbox{see above}\\			
			&= k_1;\assoc;(\id\otimes(\pi\otimes\rho));(\pi\otimes\rho) && \mbox{see above}\\			
			&= k_1;((\pi\otimes\rho)\otimes\id);(\pi\otimes\rho) && \mbox{see above}\\			
			&= (\comp_{ABC}\otimes\id_{C\times D});\comp_{ACD}. && \mbox{see above}\tag*{$\Box$}
		\end{xalignat*}
\end{enumerate}
\end{proof}

Please note that the previous lemma immediately implies
\begin{xalignat*}{2}
	(Q\otimes R);\swap
	&= (\pi;Q\olessthan\rho;R);\swap\\
	&= \rho;R\olessthan\pi;Q\\
	&= Q;\trans{\rho}\ogreaterthan R;\trans{\pi}\\
	&= \swap;(R;\trans{\pi}\ogreaterthan Q;\trans{\rho})\\
	&= \swap;(R\otimes Q).
\end{xalignat*}
In the remainder of the paper we will simply refer to Lemma \ref{Lem:SwapETC}(6) if used as above.

\section{Vectorization of Relations}\label{Sec:Vect}

A relation $v:1\to A$ can be seen as a subset of $A$. If represented by a Boolean matrix, the relation $v$ is a (row) vector indicating the elements of that subset. 
Therefore, we call such a relation a vector. If $v$ is map, then the subset represented by the vector $v$ contains exactly one element. In this case we call $v$ a point.
 
Our goal in this section is to vectorize arbitrary relations, i.e., establishing an isomorphism between relations $R:A\to B$ and
vectors $v:1\to A\times B$. In addition, we will define operations on vectors that perform the usual relational operations applicable to the corresponding relations.

Given a relation $R:A\to B$ and a vector $v:1\to A\times B$ we define $\vect{R}:1\to A\times B$
and $\rel{v}:A\to B$ by
\begin{center}
\begin{minipage}{3cm}
\begin{xalignat*}{2}
    \vect{R} &:= \Top_{1A};(\id_A\olessthan R),\\
    \rel{v} &:= (\Top_{A1};v\sqcap\trans{\pi});\rho.
\end{xalignat*}
\end{minipage}~~~~
\begin{minipage}{5cm}
$$\xymatrix{
	& A\ar[rr]^R && B\\
1\ar[ur]^{\Top_{1A}}\ar[rr]_{\vect{R}} && A\times B\ar[lu]^\pi\ar[ur]_\rho
}$$
\end{minipage}
\end{center}

The first lemma establishes the isomorphism mentioned above.

\begin{lemma}\label{Lem:VectBij}
The operations ${\rm vec}:\kat{R}[A,B]\to\kat{R}[1,A\times B]$ and ${\rm rel}:\kat{R}[1,A\times B]\to\kat{R}[A,B]$ are
monotone and inverse to each other, i.e., we have $\rel{\vect{R}}=R$ and $\vect{\rel{v}}=v$ for all $R:A\to B$ and $v:1\to A\times B$.
\end{lemma}

\begin{proof}
We immediately compute
\begin{xalignat*}{2}
    \rel{\vect{R}}
    &= (\Top_{A1};\Top_{1A};(\id_A\olessthan R)\sqcap\trans{\pi});\rho\\
    &= (\Top_{AA};(\id_A\olessthan R)\sqcap\trans{\pi});\rho\\
    &= (\Top_{AA};(\trans{\pi}\sqcap R;\trans{\rho})\sqcap\trans{\pi});\rho\\
    &= (\trans{\pi}\sqcap R;\trans{\rho});\rho && \mbox{Lemma \ref{Lem:Univ}(4)}\\
    &= (\id_A\olessthan R);\rho\\
    &= R, && \mbox{Lemma \ref{Lem:Product}(2)}\\
    \vect{\rel{v}}
    &= \Top_{1A};(\id_A\olessthan (\Top_{A1};v\sqcap\trans{\pi});\rho)\\
    &= \Top_{1A};(\trans{\pi}\sqcap(\Top_{A1};v\sqcap\trans{\pi});\rho;\trans{\rho})\\
    &= \Top_{1A};(\Top_{A1};v\sqcap\trans{\pi}) && \mbox{Lemma \ref{Lem:Product}(3)}\\
    &= \Top_{11};v\sqcap\Top_{1A};\trans{\pi} && \mbox{Lemma \ref{Lem:Basics}(2)}\\
    &= v. && \mbox{$\Top_{11}=\id_1$ and $\pi$ total}
\end{xalignat*}
The monotonicity of both operations is obvious.\qed
\end{proof}

The next lemma shows how the usual operations on relations can be performed directly on the corresponding vectors. It is worth noting that
the operations of the Heyting algebra $\sqcap, \sqcup, \to$ are actually the same.

\begin{lemma}\label{Lem:VectOps}
Let be $Q,R:A\to B$, $S:B\to C$, and $T:C\to B$. Then we have:
\begin{enumerate}
\item $\vect{Q\sqcup R}=\vect{Q}\sqcup\vect{R}$,
\item $\vect{Q\sqcap R}=\vect{Q}\sqcap\vect{R}$,
\item $\vect{Q\to R}=\vect{Q}\to\vect{R}$,
\item $\vect{\trans{Q}}=\vect{Q};\swap$,
\item $\vect{R;S}=(\vect{R}\olessthan\vect{S});\comp$,
\item $\vect{\rres{R}{T}}=\rres{((\vect{T};\trans{\rho})\to(\rres{\vect{R}}{\comp}))}{\trans{\pi}}$.
\end{enumerate}
\end{lemma}

\begin{proof}
First, we get for any relation $Q:A\to B$ that
\begin{xalignat*}{2}
    \Top_{1A};(\id_A\olessthan Q)
    &= \Top_{1A};(\trans{\pi}\sqcap Q;\trans{\rho})\\
    &= \Top_{1B};(\trans{Q};\trans{\pi}\sqcap\trans{\rho}) && \mbox{Lemma \ref{Lem:Basics}(3)}\\
    &= \Top_{1B};(\trans{Q}\olessthan\id_B).
\end{xalignat*}
In the following we will refer to this property as $(\ast)$.
\begin{enumerate}
  \item This follows from
    \begin{xalignat*}{2}
       \vect{Q\sqcup R}
       &= \Top_{1A};(\id_A\olessthan (Q\sqcup R))\\
       &= \Top_{1A};(\trans{\pi}\sqcap (Q;\trans{\rho}\sqcup R;\trans{\rho}))\\
       &= \Top_{1A};((\trans{\pi}\sqcap Q;\trans{\rho})\sqcup (\trans{\pi}\sqcap R;\trans{\rho}))\\
       &= \Top_{1A};(\id_A\olessthan Q)\sqcup \Top_{1A};(\id_A\olessthan R)\\
       &= \vect{Q}\sqcup\vect{R}.
    \end{xalignat*}
  \item First, we have
    \begin{xalignat*}{2}
       \vect{Q\sqcap R}
       &= \Top_{1A};(\id_A\olessthan (Q\sqcap R))\\
       &= \Top_{1A};(\trans{\pi}\sqcap (Q\sqcap R);\trans{\rho})\\
       &= \Top_{1A};(\trans{\pi}\sqcap Q;\trans{\rho}\sqcap R;\trans{\rho}) && \mbox{Lemma \ref{Lem:Maps}(1)}\\
       &= \Top_{1A};((\trans{\pi}\sqcap Q;\trans{\rho})\sqcap (\trans{\pi}\sqcap R;\trans{\rho}))\\
       &= \Top_{1A};((\id_A\olessthan Q)\sqcap(\id_A\olessthan R)).
    \end{xalignat*}
    Obviously, we get $\Top_{1A};((\id_A\olessthan Q)\sqcap(\id_A\olessthan R))\sqsubseteq\Top_{1A};(\id_A\olessthan Q)\sqcap\Top_{1A};(\id_A\olessthan R))=\vect{Q}\sqcap\vect{R}$.
    The converse inclusion follows from
    \begin{xalignat*}{2}
       \vect{Q}\sqcap\vect{R}
       &= \Top_{1A};(\id_A\olessthan Q)\sqcap\Top_{1A};(\id_A\olessthan R)\\
       &\sqsubseteq \Top_{1A};((\id_A\olessthan Q)\sqcap\Top_{A1};\Top_{1A};(\id_A\olessthan R))\\
       &= \Top_{1A};((\id_A\olessthan Q)\sqcap\Top_{AA};(\id_A\olessthan R))\\
       &= \Top_{1A};(Q;\trans{\rho}\sqcap\trans{\pi}\sqcap\Top_{AA};(\trans{\pi}\sqcap R;\trans{\rho}))\\
       &= \Top_{1A};(Q;\trans{\rho}\sqcap\trans{\pi}\sqcap R;\trans{\rho}) && \mbox{Lemma \ref{Lem:Maps}(4)}\\
       &= \Top_{1A};((\id_A\olessthan Q)\sqcap(\id_A\olessthan R)).
    \end{xalignat*}
  \item This follows immediately from
    \begin{xalignat*}{2}
        X\sqsubseteq \vect{Q\to R}
        &\iff \rel{X}\sqsubseteq Q\to R && \mbox{Lemma \ref{Lem:VectBij}}\\
        &\iff \rel{X}\sqcap Q\sqsubseteq R\\
        &\iff \vect{\rel{X}\sqcap Q}\sqsubseteq\vect{R} && \mbox{Lemma \ref{Lem:VectBij}}\\
        &\iff X\sqcap\vect{Q}\sqsubseteq\vect{R} && \mbox{by (3) and Lemma \ref{Lem:VectBij}}\\
        &\iff X\sqsubseteq\vect{Q}\to\vect{R}.
    \end{xalignat*}
  \item We have $(\id_A\olessthan Q);\swap=(\id_A\olessthan Q);(\trans{\rho}\ogreaterthan\trans{\pi})=\trans{\rho}\sqcap Q;\trans{\pi}=Q\olessthan\id_A$ so
    that we conclude
    \begin{xalignat*}{2}
        \vect{\trans{Q}}
        &= \Top_{1B};(\id_B\olessthan\trans{Q})\\
        &= \Top_{1A};(Q\olessthan\id_A) && \mbox{by $(\ast)$}\\
        &= \Top_{1A};(\id_A\olessthan Q);\swap && \mbox{see above}\\
        &= \vect{Q};\swap.
    \end{xalignat*}
  \item We will use the following abbreviations
    \begin{xalignat*}{2}
        i &:= \id\sqcap\pi;\rho;\trans{\pi};\trans{\rho},\\
        \tilde{\pi} &:= \pi\sqcap\rho;\pi;\trans{\rho},\\
        \tilde{\rho} &:= \rho\sqcap\pi;\rho;\trans{\pi},\\
        f &= \pi;\rho\sqcap\rho;\pi.
    \end{xalignat*}
    Obviously, all four relations are univalent and we have $i;\pi=\tilde{\pi}$,
    $i;\rho=\tilde{\rho}$, $\tilde{\pi};\rho=f$ and $\tilde{\rho};\pi=f$, where the last
    four equations follow immediately from Lemma \ref{Lem:Maps}(3) and Lemma \ref{Lem:PartId}(3).
    Furthermore, we have $(\id_B\olessthan S);\trans{\tilde{\rho}}\sqsubseteq\trans{\pi};\trans{\tilde{\rho}}=\trans{f}$ and
    \begin{xalignat*}{2}
        \lefteqn{\Top_{BA};(\id_A\olessthan R);\trans{\tilde{\pi}}\sqcap\trans{f}}\\
        &= \Top_{BB};(\trans{R}\olessthan\id_B);\trans{\tilde{\pi}}\sqcap\trans{f} && \mbox{by $(\ast)$}\\
        &= \Top_{BB};(\trans{R};\trans{\pi}\sqcap\trans{\rho});\trans{\tilde{\pi}}\sqcap\trans{f}\\
        &= \Top_{BB};(\trans{R};\trans{\pi};\trans{\tilde{\pi}}\sqcap\trans{\rho};\trans{\tilde{\pi}})\sqcap\trans{f} && \mbox{Lemma \ref{Lem:Maps}(1)}\\
        &= \Top_{BB};(\trans{R};\trans{\pi};\trans{\tilde{\pi}}\sqcap\trans{f})\sqcap\trans{f}\\
        &= \trans{R};\trans{\pi};\trans{\tilde{\pi}}\sqcap\trans{f} && \mbox{Lemma \ref{Lem:Maps}(4)}\\
        &= \trans{R};\trans{\pi};\trans{\tilde{\pi}}\sqcap\trans{\rho};\trans{\tilde{\pi}}\\
        &= (\trans{R};\trans{\pi}\sqcap\trans{\rho});\trans{\tilde{\pi}} && \mbox{Lemma \ref{Lem:Maps}(1)}\\
        &= (\trans{R}\olessthan\id_B);\trans{\tilde{\pi}}.
    \end{xalignat*}
    These two properties imply
    \begin{xalignat*}{2}
        \lefteqn{(\Top_{BA};(\id_A\olessthan R);\trans{\pi}\sqcap(\id_B\olessthan S);\trans{\rho});i}\\
        &= \Top_{BA};(\id_A\olessthan R);\trans{\pi};i\sqcap(\id_B\olessthan S);\trans{\rho};i && \mbox{Lemma \ref{Lem:Maps}(1)}\\
        &= \Top_{BA};(\id_A\olessthan R);\trans{\tilde{\pi}}\sqcap(\id_B\olessthan S);\trans{\tilde{\rho}}\\
        &= \Top_{BA};(\id_A\olessthan R);\trans{\tilde{\pi}}\sqcap\trans{f}\sqcap(\id_B\olessthan S);\trans{\tilde{\rho}} && \mbox{see above}\\
        &= (\trans{R}\olessthan\id_B);\trans{\tilde{\pi}}\sqcap(\id_B\olessthan S);\trans{\tilde{\rho}} && \mbox{see above}
    \end{xalignat*}
    from which we immediately conclude
    \begin{xalignat*}{2}
        \lefteqn{(\vect{R}\olessthan\vect{S});i}\\
        &= (\Top_{1A};(\id_A\olessthan R);\trans{\pi}\sqcap\Top_{1B};(\id_B\olessthan S);\trans{\rho});i\\
        &= \Top_{1B};(\Top_{BA};(\id_A\olessthan R);\trans{\pi}\sqcap(\id_B\olessthan S);\trans{\rho});i && \mbox{Lemma \ref{Lem:Basics}(2)}\\
        &= \Top_{1B};((\trans{R}\olessthan\id_B);\trans{\tilde{\pi}}\sqcap(\id_B\olessthan S);\trans{\tilde{\rho}}). && \mbox{see above}
    \end{xalignat*}
    On the other hand, we have
    \begin{xalignat*}{2}
        \comp
        &= i;(\pi\otimes\rho)\\
        &= i;(\pi;\pi;\trans{\pi}\sqcap\rho;\rho;\trans{\rho})\\
        &= i;\pi;\pi;\trans{\pi}\sqcap i;\rho;\rho;\trans{\rho} && \mbox{Lemma \ref{Lem:Maps}(1)}\\
        &= \tilde{\pi};\pi;\trans{\pi}\sqcap\tilde{\rho};\rho;\trans{\rho}.
    \end{xalignat*}
    The following computation shows that the assumption of Lemma \ref{Lem:Desharnais} is satisfied
    \begin{xalignat*}{2}
        \lefteqn{\trans{(\trans{R}\olessthan\id_B)};(\id_B\olessthan S)\sqcap\trans{(\pi;\trans{\pi})};\rho;\trans{\rho}}\\
        &= \trans{(\trans{R}\olessthan\id_B)};(\id_B\olessthan S)\sqcap\pi;\trans{\pi};\rho;\trans{\rho}\\
        &= \trans{(\trans{R}\olessthan\id_B)};(\id_B\olessthan S)\sqcap\pi;\Top_{AC};\trans{\rho}\\
        &= \trans{(\trans{R}\olessthan\id_B)};(\id_B\olessthan S) && \mbox{$\pi, \rho$ total}\\
        &\sqsubseteq \rho;\trans{\pi}\\
        &= \rho;\trans{\pi}\sqcap\rho;\trans{\pi}\\
        &= (\id_{A\times B}\olessthan\rho;\trans{\pi});(\rho;\trans{\pi}\ogreaterthan\id_{B\times C}) && \mbox{sharpness}\\
        &= (\trans{\pi}\sqcap\rho;\trans{\pi};\trans{\rho});(\rho\sqcap\pi;\rho;\trans{\pi})\\
        &= \trans{\tilde{\pi}};\tilde{\rho},
    \end{xalignat*}
    so that we can conclude $((\trans{R}\olessthan\id_B);\trans{\tilde{\pi}}\sqcap(\id_B\olessthan S);\trans{\tilde{\rho}});(\tilde{\pi};\pi;\trans{\pi}\sqcap\tilde{\rho};\rho;\trans{\rho})=((\trans{R}\olessthan\id_B);\pi;\trans{\pi}\sqcap(\id_B\olessthan S);\rho;\trans{\rho})$.
    We finally obtain
    \begin{xalignat*}{2}
        \lefteqn{\vect{R;S}}\\
        &= \Top_{1A};(\id_A\olessthan R;S)\\
        &= \Top_{1B};(\trans{R}\olessthan S) && \mbox{by $(\ast)$}\\
        &= \Top_{1B};(\trans{R};\trans{\pi}\sqcap S;\trans{\rho})\\
        &= \Top_{1B};((\trans{R}\olessthan\id_B);\pi;\trans{\pi}\sqcap(\id_B\olessthan S);\rho;\trans{\rho})  && \mbox{Lemma \ref{Lem:Maps}(3)}\\
        &= \Top_{1B};((\trans{R}\olessthan\id_B);\trans{\tilde{\pi}}\sqcap(\id_B\olessthan S);\trans{\tilde{\rho}});(\tilde{\pi};\pi;\trans{\pi}\sqcap\tilde{\rho};\rho;\trans{\rho}) && \mbox{see above}\\
        &= (\vect{R}\olessthan\vect{S});i;i;(\pi\otimes\rho) && \mbox{see above}\\
        &= (\vect{R}\olessthan\vect{S});i;(\pi\otimes\rho) && \mbox{Lemma \ref{Lem:PartId}(2)}\\
        &= (\vect{R}\olessthan\vect{S});\comp.
    \end{xalignat*}
  \item This follows immediately from
    \begin{xalignat*}{2}
        \lefteqn{X\sqsubseteq\vect{\rres{R}{T}}}\\
        &\iff \rel{X}\sqsubseteq\rres{R}{T} && \mbox{Lemma \ref{Lem:VectBij}}\\
        &\iff \rel{X};T\sqsubseteq R\\
        &\iff \vect{\rel{X};T}\sqsubseteq\vect{R} && \mbox{Lemma \ref{Lem:VectBij}}\\
        &\iff (X\olessthan\vect{T});\comp\sqsubseteq\vect{R} && \mbox{by (5) and Lemma \ref{Lem:VectBij}}\\
        &\iff X\olessthan\vect{T}\sqsubseteq\rres{\vect{R}}{\comp}\\
        &\iff X;\trans{\pi}\sqcap\vect{T};\trans{\rho}\sqsubseteq\rres{\vect{R}}{\comp}\\
        &\iff X;\trans{\pi}\sqsubseteq(\vect{T};\trans{\rho})\to(\rres{\vect{R}}{\comp})\\
        &\iff X\sqsubseteq\rres{((\vect{T};\trans{\rho})\to(\rres{\vect{R}}{\comp}))}{\trans{\pi}}.\tag*{$\Box$}
    \end{xalignat*}
\end{enumerate}
\end{proof}

Please note that our approach to vectorization also covers complements in the case that the Heyting category is Boolean, i.e., that every lattice $\kat{R}[A,B]$ is actually a Boolean algebra.
As already mentioned above, in that case we have $\nega{Q}=Q\to\Bot_{AB}$ and we obtain
\begin{xalignat*}{2}
    \vect{\nega{Q}}
    &= \vect{Q\to\Bot_{AB}}\\
    &= \vect{Q}\to\vect{\Bot_{AB}} && \mbox{Lemma \ref{Lem:VectOps}(3)}\\
    &= \vect{Q}\to(\Top_{1A};(\trans{\pi}\sqcap\Bot_{AB};\trans{\rho}))\\
    &= \vect{Q}\to\Bot_{1A\times B}\\
    &= \nega{\vect{Q}}.
\end{xalignat*}

The following characterization of univalent relations utilizing vectorization will be used
later in the paper.

\begin{lemma}\label{Lem:UniChar}
Let $\kat{R}$ be a Heyting category. A relation $Q:A\to B$ is univalent iff $\Top_{1A}\sqsubseteq\rres{\vect{\id_A}}{(Q\olessthan Q)}$.
\end{lemma}

\begin{proof}
For the implication '$\Rightarrow$' assume that $\trans{Q};Q\sqsubseteq\id_B$. Lemma \ref{Lem:VectBij} implies $\vect{\trans{Q};Q}\sqsubseteq\vect{\id_B}$.
We obtain
\begin{xalignat*}{2}
    \Top_{1A};(Q\olessthan Q)
    &= \Top_{1A};(Q;\trans{\pi}\sqcap Q;\trans{\rho})\\
    &= \Top_{1B};(\trans{\pi}\sqcap\trans{Q};Q;\trans{\rho}) && \mbox{Lemma \ref{Lem:Basics}(3)}\\
    &= \vect{\trans{Q};Q}\\
    &\sqsubseteq \vect{\id_B}, && \mbox{see above}
\end{xalignat*}
from which we immediately conclude the assertion. For the opposite implication assume $\Top_{1A}\sqsubseteq\rres{\vect{\id_A}}{(Q\olessthan Q)}$.
Then we have
\begin{xalignat*}{2}
    \vect{\trans{Q};Q}
    &= \Top_{1B};(\trans{\pi}\sqcap\trans{Q};Q;\trans{\rho})\\
    &= \Top_{1A};(Q;\trans{\pi}\sqcap Q;\trans{\rho}) && \mbox{Lemma \ref{Lem:Basics}(3)}\\
    &= \Top_{1A};(Q\olessthan Q)\\
    &\sqsubseteq (\rres{\vect{\id_A}}{(Q\olessthan Q)});(Q\olessthan Q) && \mbox{assumption}\\
    &\sqsubseteq \vect{\id_A}. && \mbox{Lemma \ref{Lem:ResProps}(2)}
\end{xalignat*}
Lemma \ref{Lem:VectBij} implies that $Q$ is univalent.\qed
\end{proof}

\subsection*{Relational Powers}

The next construction we are interested in is an internal version of a power set, i.e., the object of all subsets of a given object. This can be defined
using the is-element relation $\epsi$ that relates an element with all the subsets that contain that element.

\begin{definition}
An object ${\mathcal P}(A)$ together with a relation $\epsi:A\to{\mathcal P}(A)$ is called
a relational power iff
$$ \syq{\epsi}{\epsi}=\id_{{\mathcal P}(A)}~~~~\mbox{and}~~~~\syq{R}{\epsi}\mbox{ is total for every }R:A\to B.$$
\end{definition}

Intuitively, the construction $\syq{R}{\epsi}$ for a relation $R:A\to B$ returns the map relating an element $b$ from $B$ to the set of elements from $A$ that are related to $b$,
i.e., the inverse image of $b$ under $R$. Analogously, the relation $\syq{\trans{R}}{\epsi}$ maps an element to its image under $R$. Therefore, we will use the abbreviation 
$\Lambda(R)=\syq{\trans{R}}{\epsi}$. We obtain the following lemma.

\begin{lemma}\label{Lem:SyqEpsProps}
Let ${\mathcal P}(B)$ be a relational power and $R:A\to B$ be a relation. Then we have:
\begin{enumerate}
    \item $\Lambda(R)$ is a map.
    \item $\Lambda(R);\trans{\epsi}=R$.
    \item $f;\Lambda(R)=\Lambda(f;R)$.
\end{enumerate}
\end{lemma}

\begin{proof}
\begin{enumerate}
    \item $\Lambda(R)=\syq{\trans{R}}{\epsi}$ is total by definition. From
        \begin{xalignat*}{2}
            \trans{\Lambda(R)};\Lambda(R)
            &= \syq{\epsi}{\trans{R}};\syq{\trans{R}}{\epsi} && \mbox{Lemma \ref{Lem:ResProps}(7)}\\
            &\sqsubseteq \syq{\epsi}{\epsi} && \mbox{Lemma \ref{Lem:ResProps}(3)}\\
            &\sqsubseteq \id_{{\mathcal P}(A)}
        \end{xalignat*}
        we obtain that $\Lambda(R)$ is also univalent.
    \item This follows from Lemma \ref{Lem:Maps}(4).
    \item This follows from Lemma \ref{Lem:Maps}(5).\qed
\end{enumerate}
\end{proof}

Using the relation $\epsi$ we can define the inclusion order $\Omega=\lres{\epsi}{\epsi}$ on the power set of $A$, i.e., two sets $M$ and $N$ are in relation $\Omega$ iff every element that is in $M$ is also in $N$. The next lemma shows in our abstract setting that this relation is an ordering.

The inclusion order $\Omega$ on the power set of $A$ is known to be complete. The next lemma shows this in our abstract setting.

\begin{lemma}\label{Lem:OmegaOrder}
Let ${\mathcal P}(A)$ be a relational power. Then $\Omega$ is a complete ordering.
\end{lemma}

\begin{proof}
First of all, $\epsi;\id_{{\mathcal P}(A)}\sqsubseteq$ implies that $\Omega$ is reflexive. From
$\epsi;\Omega;\Omega\sqsubseteq\epsi;\Omega\sqsubseteq\epsi$ we obtain that $\Omega$ is transitive.
Since $\Omega\sqcap\trans{\Omega}=\syq{\epsi}{\epsi}=\id_{{\mathcal P}(A)}$ it is also antisymmetric.
Now, suppose $R:C\to {\mathcal P}(A)$ and consider the following computation
\begin{xalignat*}{2}
    \syq{\epsi;\trans{R}}{\epsi}
    &= (\lres{(\epsi;\trans{R})}{\epsi})\sqcap(\rres{(R;\trans{\epsi})}{\trans{\epsi}})\\
    &= (\lres{\trans{R}}{(\lres{\epsi}{\epsi})})\sqcap(\rres{(R;\trans{\epsi})}{\trans{\epsi}}) && \mbox{Lemma \ref{Lem:ResProps}(6)}\\
    &\sqsubseteq (\lres{\trans{R}}{(\lres{\epsi}{\epsi})})\sqcap(\lres{(\rres{\trans{\epsi}}{(R;\trans{\epsi})})}{(\rres{\trans{\epsi}}{\trans{\epsi}})}) && \mbox{Lemma \ref{Lem:ResProps}(7)}\\
    &= \ma{\Omega}{R}\sqcap(\lres{\trans{\ma{\Omega}{R}}}{\trans{\Omega}})\\
    &= \ma{\Omega}{R}\sqcap\mi{\Omega}{\ma{\Omega}{R}}\\
    &= \lub{\Omega}{R}.
\end{xalignat*}
By Lemma \ref{Lem:Maps}(2) the inclusion above is in fact an equality since $\syq{\epsi;\trans{R}}{\epsi}$ is total and $\lub{\Omega}{R}$
is univalent by Lemma \ref{Lem:BoundLemma}(4). This shows that $\lub{\Omega}{R}$ is total so that the completeness of $\Omega$ follows from
Lemma \ref{Lem:ExternalCompleteness}.\qed
\end{proof}

We define the binary union $\join:{\mathcal P}(A)\times{\mathcal P}(a)\to{\mathcal P}(a)$ and binary intersection map $\meet::{\mathcal P}(A)\times{\mathcal P}(a)\to{\mathcal P}(a)$
by 
$$ \join:=\Lambda(\pi;\trans{\epsi}\sqcup\rho;\trans{\epsi}),~~~\meet:=\Lambda(\pi;\trans{\epsi}\sqcap\rho;\trans{\epsi}). $$
These two relations satisfy all of the known properties of union and intersection. We only list the following corresponding to the commutativity and idempotency of union. 

\begin{lemma}\label{Lem:JProps}
We have
\begin{enumerate}
	\item $\swap;\join=\join$,
	\item $(\id_A\olessthan\id_A);\join=\id_A$.
\end{enumerate}
\end{lemma}

\begin{proof}
\begin{enumerate}
	\item We immediately obtain
		\begin{xalignat*}{2}
			\swap;\join
			&= \Lambda(\swap;(\pi;\trans{\epsi}\sqcup\rho;\trans{\epsi})) && \mbox{Lemma \ref{Lem:SyqEpsProps}(3)}\\
			&= \Lambda(\swap;\pi;\trans{\epsi}\sqcup\swap;\rho;\trans{\epsi})\\
			&= \Lambda(\rho;\trans{\epsi}\sqcup\pi;\trans{\epsi}) && \mbox{Lemma \ref{Lem:Product}(2)}\\
			&= \join.
		\end{xalignat*}
	\item The computation
		\begin{xalignat*}{2}
			(\id_A\olessthan\id_A);\join
			&= \Lambda((\id_A\olessthan\id_A);(\pi;\trans{\epsi}\sqcup\rho;\trans{\epsi})) && \mbox{Lemma \ref{Lem:SyqEpsProps}(3)}\\
			&= \Lambda((\id_A\olessthan\id_A);\pi;\trans{\epsi}\sqcup(\id_A\olessthan\id_A);\rho;\trans{\epsi})\\
			&= \Lambda(\trans{\epsi}) && \mbox{Lemma \ref{Lem:Product}(2)}\\
			&= \id_A
		\end{xalignat*}
		shows (2).\qed
\end{enumerate}
\end{proof}

The next lemma shows a mixed monotonicity property of the operation $\Lambda$, i.e., it relates the external order $\sqsubseteq$ on relations with the internal order $\Omega$ on the relational power.

\begin{lemma}\label{Lem:RelInclusion}
Let ${\mathcal P}(A)$ and ${\mathcal P}(B)$ be a relational powers, and $Q, R:A\to B$ be a relation. Then the following are equivalent:
\begin{enumerate}
	\item $Q\sqsubseteq R$,
	\item $\syq{R}{\epsi}\sqsubseteq\syq{Q}{\epsi};\Omega$,
	\item $\syq{Q}{\epsi}\sqsubseteq\syq{R}{\epsi};\trans{\Omega}$,
	\item $\Lambda(Q)\sqsubseteq\Lambda(R);\trans{\Omega}$,
	\item $\Lambda(R)\sqsubseteq\Lambda(Q);\Omega$.
\end{enumerate}
\end{lemma}

\begin{proof}
We only show that (1), (2), and (3) are equivalent. The equivalence of (1), (4), and (5) is shown analogously.
\begin{description}
	\item[{\rm (1)$\Rightarrow$(2)}] First suppose $Q\sqsubseteq R$. Then we have
		\begin{xalignat*}{2}
			\epsi;\trans{\syq{Q}{\epsi}};\syq{R}{\epsi}
			&= \epsi;\syq{\epsi}{Q};\syq{R}{\epsi} && \mbox{Lemma \ref{Lem:ResProps}(8)}\\
			&= Q;\syq{R}{\epsi} && \mbox{Lemma \ref{Lem:Maps}(4)}\\
			&\sqsubseteq R;\syq{R}{\epsi} && \mbox{assumption}\\
			&\sqsubseteq \epsi, &&\mbox{Lemma \ref{Lem:ResProps}(9)}
		\end{xalignat*}
		which implies $\trans{\syq{Q}{\epsi}};\syq{R}{\epsi}\sqsubseteq\lres{\epsi}{\epsi}=\Omega$. Lemma \ref{Lem:Maps}(1) implies
		the assertion since $\syq{Q}{\epsi}$ is a map.
	\item[{\rm (2)$\Rightarrow$(3)}] This follows from Lemma \ref{Lem:Maps}(1) since $\syq{Q}{\epsi}$ and $\syq{R}{\epsi}$ are maps.
	\item[{\rm (3)$\Rightarrow$(1)}] Suppose $\syq{Q}{\epsi}\sqsubseteq\syq{R}{\epsi};\trans{\Omega}$. Then we have
		\begin{xalignat*}{2}
		  Q
		  &= \epsi;\syq{\epsi}{Q} && \mbox{Lemma \ref{Lem:Maps}(4)}\\
		  &= \epsi;\trans{\syq{Q}{\epsi}} && \mbox{Lemma \ref{Lem:ResProps}(8)}\\
		  &\sqsubseteq \epsi;\Omega;\trans{\syq{R}{\epsi}} && \mbox{assumption}\\
		  &\sqsubseteq \epsi;\trans{\syq{R}{\epsi}} && \mbox{Lemma \ref{Lem:ResProps}(2)}\\
		  &= \epsi;\syq{\epsi}{R} && \mbox{Lemma \ref{Lem:ResProps}(8)}\\
		  &\sqsubseteq R. && \mbox{Lemma \ref{Lem:ResProps}(9)}\tag*{$\Box$}
		\end{xalignat*}
\end{description}
\end{proof}

Last but not least, we want to show that the universal quantifier in the definition of a complete order can be avoided if we use the relation $\epsi$.

\begin{lemma}\label{Lem:ExternalCompleteness}
Let $E:A\to A$ be an order and ${\mathcal P}(A)$ be a relational power. Then the following properties are equivalent:
\begin{enumerate}
\item $\lub{E}{\trans{\epsi}}$ is total.
\item $E$ is complete.
\end{enumerate}
\end{lemma}

\begin{proof}
\begin{description}
\item[{\rm (1)$\Rightarrow$(2)}] Let $R:B\to A$ be a relation. Then we have
    \begin{xalignat*}{2}
        \lub{E}{R}
        &= \lub{E}{\syq{\trans{R}}{\epsi};\trans{\epsi}} && \mbox{Lemma \ref{Lem:SyqEpsProps}(2)}\\
        &= \syq{\trans{R}}{\epsi};\lub{E}{\epsi}. && \mbox{Lemma \ref{Lem:BoundLemma}(8)}
    \end{xalignat*}
    Since $\syq{\trans{R}}{\epsi}$ and $\lub{E}{\epsi}$ are total by definition resp.\ (1) we obtain that $\lub{E}{R}$ is total.
\item[{\rm (2)$\Rightarrow$(1)}] This follows immediately if we choose $\trans{\epsi}$ for $R$ in (2).\qed
\end{description}
\end{proof}

\section{Relations as Points}

In Section \ref{Sec:Vect} we have shown that all operations on relations can be internalized as relations on products. For example, composition of two relations can be computed
by applying the relation $\comp$ to the two corresponding vectors. In this section we will take the internalization one step further and establish a bijection between relations and suitable points.
Therefore we will from now assume that the Heyting category in question has all relational powers.
 
Given a relation $R:A\to B$ and a point $p:1\to {\mathcal P}(A\times B)$ we define $\point{R}:1\to {\mathcal P}(A\times B)$
and $\rel{p}:A\to B$ by
$$ \point{R} := \Lambda(\vect{R}),~~~\mbox{and}~~~\prel{p} := \rel{p;\trans{\epsi}}. $$

We will denote by ${\rm Points}(A)$ the collection of points of an object $A$, i.e., the collection ${\rm Map}(\kat{R}[1,A])$. The first lemma of this section establishes the fact that the two operations above form an isomorphism.

\begin{lemma}\label{Lem:PointBij}
The operations ${\rm pt}:\kat{R}[A,B]\to{\rm Points}({\mathcal P}(A\times B)])$ and ${\rm prel}:{\rm Points}({\mathcal P}(A\times B)])\to\kat{R}[A,B]$ are inverse to each other, 
i.e., we have the two equations $\prel{\point{R}}=R$ and $\point{\prel{p}}=p$ for all $R:A\to B$ and points $p:1\to {\mathcal P}(A\times B)$.
\end{lemma}

\begin{proof}
This follows immediately from Lemma \ref{Lem:VectBij}, Lemma \ref{Lem:SyqEpsProps}.\qed
\end{proof}

The two maps ${\rm pt}$ and ${\rm prel}$ also relate the external order structure $\sqsubseteq$ of relations to the internal order structure $\Omega$ as shown by the following lemma.

\begin{lemma}\label{Lem:PointBij2}
Let $Q,R:A\to B$, and $p,q:1\to{\mathcal P}(A\times B)$ be points. The we have
\begin{enumerate}
	\item $Q\sqsubseteq R$ iff $\point{R}\sqsubseteq\point{Q};\Omega$,
	\item $\prel{p}\sqsubseteq\prel{q}$ iff $p\sqsubseteq q;\Omega$.
\end{enumerate}
\end{lemma}

\begin{proof}
This follows immediately from Lemma \ref{Lem:SyqEpsProps}, Lemma \ref{Lem:RelInclusion}, and Lemma \ref{Lem:PointBij}.\qed
\end{proof}

In order to present an internal version of each operation on relation we need the following definition.

\begin{definition}
We define
\begin{xalignat*}{2}
	\CI_A &:=\point{\id_A}:1\to{\mathcal P}(A\times A)\\
	\Rpc &= \Lambda(\pi;\trans{\epsi}\to\rho;\trans{\epsi}):{\mathcal P}(A\times B)\times{\mathcal P}(A\times B)\to{\mathcal P}(A\times B)\\
	\Swap &= \Lambda(\trans{\epsi};\swap) : {\mathcal P}(A\times B)\to{\mathcal P}(B\times A)\\
	\Comp &:=\Lambda((\trans{\epsi}\otimes\trans{\epsi});\comp):{\mathcal P}(A\times B)\times{\mathcal P}(B\times C)\to{\mathcal P}(A\times C)\\
	\Rres &:= \Lambda(\rres{(\rho;\trans{\epsi};\trans{\rho}\to\pi;(\rres{\trans{\epsi}}{\comp}))}{\trans{\pi}}) : {\mathcal P}(A\times C)\times{\mathcal P}(B\times C)\to{\mathcal P}(A\times B)
\end{xalignat*}
\end{definition}

The internal operation defined above satisfy the same internal monotonicity properties as the corresponding external operation satisfies on the set of relations. Among all of these properties we will only show the ones collected in the next lemma.

\begin{lemma}\label{Lem:InternMono}
We have
\begin{enumerate}
	\item $\Omega;\Swap\sqsubseteq\Swap;\Omega$,
	\item $(\Omega\otimes\id_{{\mathcal P}(B\times C)});\Comp\sqsubseteq\Comp;\Omega$,		
	\item $(\id_{{\mathcal P}(A\times B)}\otimes\Omega);\Comp\sqsubseteq\Comp;\Omega$,	
	\item $(\Omega\otimes\id_{{\mathcal P}(B\times C)});\Rres\sqsubseteq\Rres;\Omega$,
\end{enumerate}
\end{lemma}

\begin{proof}
\begin{enumerate}
	\item We have
		\begin{xalignat*}{2}
			\epsi;\trans{\Swap};\Omega;\Swap
			&= \trans{\swap};\epsi;\Omega;\Swap && \mbox{Lemma \ref{Lem:SyqEpsProps}(2)}\\
			&\sqsubseteq \trans{\swap};\epsi;\Swap\\
			&\sqsubseteq \epsi && \mbox{Lemma \ref{Lem:ResProps}(9)}
		\end{xalignat*}
		so that $\trans{\Swap};\Omega;\Swap\sqsubseteq\Omega$ follows. This implies $\Omega;\Swap\sqsubseteq\Swap;\Omega$ by Lemma \ref{Lem:Maps}(1).
	\item We compute
		\begin{xalignat*}{2}
			\epsi;\trans{\Comp};(\Omega\otimes\id_{{\mathcal P}(B\times C)});\Comp
			&= \trans{\comp};(\epsi\otimes\epsi);(\Omega\otimes\id_{{\mathcal P}(B\times C)}) && \mbox{Lemma \ref{Lem:SyqEpsProps}(2)}\\
			&= \trans{\comp};(\epsi;\Omega\otimes\epsi);\Comp && \mbox{sharpness}\\
			&\sqsubseteq \trans{\comp};(\epsi\otimes\epsi);\Comp && \mbox{Lemma \ref{Lem:ResProps}(2)}\\
			&\sqsubseteq \epsi && \mbox{Lemma \ref{Lem:ResProps}(9)}
		\end{xalignat*}
		from which we conclude $\trans{\Comp};(\Omega\otimes\id_{{\mathcal P}(B\times C)});\Comp\sqsubseteq\Omega$, and, hence, the assertion by Lemma \ref{Lem:Maps}(1).
	\item This is shown similar to (2).
	\item We have $(\trans{\Omega}\otimes\id_{{\mathcal P}(B\times C)});\rho;\trans{\epsi};\trans{\rho}=\rho;\trans{\epsi};\trans{\rho}$ by Lemma \ref{Lem:Product}(2) so that 
		we compute
		\begin{xalignat*}{2}
			\lefteqn{(\trans{\Omega}\otimes\id_{{\mathcal P}(B\times C)});(\rres{(\rho;\trans{\epsi};\trans{\rho}\to\pi;(\rres{\trans{\epsi}}{\comp}))}{\trans{\pi}});\trans{\pi}\sqcap\rho;\trans{\epsi};\trans{\rho}}\\
			&\sqsubseteq (\trans{\Omega}\otimes\id_{{\mathcal P}(B\times C)});(\rho;\trans{\epsi};\trans{\rho}\to\pi;(\rres{\trans{\epsi}}{\comp}))\sqcap\rho;\trans{\epsi};\trans{\rho} && \mbox{Lemma \ref{Lem:ResProps}(2)}\\
			&\sqsubseteq (\rho;\trans{\epsi};\trans{\rho}\to(\trans{\Omega}\otimes\id_{{\mathcal P}(B\times C)});\pi;(\rres{\trans{\epsi}}{\comp}))\sqcap\rho;\trans{\epsi};\trans{\rho} && \mbox{Lemma \ref{Lem:Basics}(4) and above}\\
			&= (\rho;\trans{\epsi};\trans{\rho}\to\pi;\trans{\Omega};(\rres{\trans{\epsi}}{\comp}))\sqcap\rho;\trans{\epsi};\trans{\rho} && \mbox{Lemma \ref{Lem:Product}(2)}\\
			&\sqsubseteq \pi;\trans{\Omega};(\rres{\trans{\epsi}}{\comp})\\
			&\sqsubseteq \pi;(\rres{\trans{\epsi}}{\comp}). && \mbox{Lemma \ref{Lem:ResProps}(3)}
		\end{xalignat*}
		This implies
		$$ (\trans{\Omega}\otimes\id_{{\mathcal P}(B\times C)});(\rres{(\rho;\trans{\epsi};\trans{\rho}\to\pi;(\rres{\trans{\epsi}}{\comp}))}{\trans{\pi}});\trans{\pi}\sqsubseteq\rho;\trans{\epsi};\trans{\rho}\to\pi;(\rres{\trans{\epsi}}{\comp}), $$
		and, hence,
		$$ (\trans{\Omega}\otimes\id_{{\mathcal P}(B\times C)});(\rres{(\rho;\trans{\epsi};\trans{\rho}\to\pi;(\rres{\trans{\epsi}}{\comp}))}{\trans{\pi}})\sqsubseteq\rres{(\rho;\trans{\epsi};\trans{\rho}\to\pi;(\rres{\trans{\epsi}}{\comp}))}{\trans{\pi}}. $$
		We conclude
		\begin{xalignat*}{2}
			\lefteqn{(\trans{\Omega}\otimes\id_{{\mathcal P}(B\times C)});\Rres;\trans{\epsi}}\\
			&= (\trans{\Omega}\otimes\id_{{\mathcal P}(B\times C)});(\rres{(\rho;\trans{\epsi};\trans{\rho}\to\pi;(\rres{\trans{\epsi}}{\comp}))}{\trans{\pi}}) && \mbox{Lemma \ref{Lem:SyqEpsProps}(2)}\\
			&\sqsubseteq \rres{(\rho;\trans{\epsi};\trans{\rho}\to\pi;(\rres{\trans{\epsi}}{\comp}))}{\trans{\pi}} && \mbox{see above}\\
			&= \Rres;\trans{\epsi}, && \mbox{Lemma \ref{Lem:SyqEpsProps}(2)}
		\end{xalignat*}
	 	which implies $\trans{\Rres};(\trans{\Omega}\otimes\id_{{\mathcal P}(B\times C)});\Rres;\trans{\epsi}\sqsubseteq\trans{\epsi}$ by Lemma \ref{Lem:Maps}(1). From that we obtain
	 	$\trans{\Rres};(\trans{\Omega}\otimes\id_{{\mathcal P}(B\times C)});\Rres\sqsubseteq\trans{\Omega}$, and, hence, $\trans{\Rres};(\Omega\otimes\id_{{\mathcal P}(B\times C)});\Rres\sqsubseteq\Omega$, from which (2) follows by Lemma \ref{Lem:Maps}(1).\qed
\end{enumerate}
\end{proof}

The next lemma shows how the usual operations on relations can be performed directly on the corresponding points.

\begin{lemma}\label{Lem:PointOps}
Let be $Q,R:A\to B$, $S:B\to C$, and $T:C\to B$. Then we have:
\begin{enumerate}
\item $\point{Q\sqcup R}=(\point{Q}\olessthan\point{R});\join$,
\item $\point{Q\sqcap R}=(\point{Q}\olessthan\point{R});\meet$,
\item $\point{Q\to R}=(\point{Q}\olessthan\point{R});\Rpc$,
\item $\point{\trans{Q}}=\point{Q};\Swap$,
\item $\point{R;S}=(\point{R}\olessthan\point{S});\Comp$,
\item $\point{\rres{R}{T}}=(\point{R}\olessthan\point{S});\Rres$.
\end{enumerate}
\end{lemma}

\begin{proof}
\begin{enumerate}
	\item We immediately compute
		\begin{xalignat*}{2}
			\point{Q\sqcup R}
			&= \Lambda(\vect{Q\sqcup R})\\
			&= \Lambda(\vect{Q}\sqcup\vect{R}) && \mbox{Lemma \ref{Lem:VectOps}(1)}\\			
			&= \Lambda(\point{Q};\trans{\epsi}\sqcup\point{R};\trans{\epsi}) && \mbox{Lemma \ref{Lem:SyqEpsProps}(2)}\\			
			&= \Lambda((\point{Q}\olessthan\point{R});\pi;\trans{\epsi}\sqcup(\point{Q}\olessthan\point{R});\rho;\trans{\epsi}) && \mbox{Lemma \ref{Lem:Product}(2)}\\
			&= \Lambda((\point{Q}\olessthan\point{R});(\pi;\trans{\epsi}\sqcup\rho;\trans{\epsi}))\\			
			&= (\point{Q}\olessthan\point{R});\Lambda(\pi;\trans{\epsi}\sqcup\rho;\trans{\epsi}) && \mbox{Lemma \ref{Lem:SyqEpsProps}(3)}\\			
			&= (\point{Q}\olessthan\point{R});\join.
		\end{xalignat*}
	\item Consider the following computation
		\begin{xalignat*}{2}
			\point{Q\sqcap R}
			&= \Lambda(\vect{Q\sqcap R})\\
			&= \Lambda(\vect{Q}\sqcap\vect{R}) && \mbox{Lemma \ref{Lem:VectOps}(2)}\\			
			&= \Lambda(\point{Q};\trans{\epsi}\sqcap\point{R};\trans{\epsi}) && \mbox{Lemma \ref{Lem:SyqEpsProps}(2)}\\			
			&= \Lambda((\point{Q}\olessthan\point{R});\pi;\trans{\epsi}\sqcap(\point{Q}\olessthan\point{R});\rho;\trans{\epsi}) && \mbox{Lemma \ref{Lem:Product}(2)}\\
			&= \Lambda((\point{Q}\olessthan\point{R});(\pi;\trans{\epsi}\sqcap\rho;\trans{\epsi})) && \mbox{Lemma \ref{Lem:Univ}(1)}\\			
			&= (\point{Q}\olessthan\point{R});\Lambda(\pi;\trans{\epsi}\sqcap\rho;\trans{\epsi}) && \mbox{Lemma \ref{Lem:SyqEpsProps}(3)}\\			
			&= (\point{Q}\olessthan\point{R});\meet.
		\end{xalignat*}
	\item We obtain
		\begin{xalignat*}{2}
			\point{R\to S}
			&= \Lambda(\vect{R\to S})\\
			&= \Lambda((\vect{R}\to\vect{S})) && \mbox{Lemma \ref{Lem:VectOps}(3)}\\
			&= \Lambda(\point{R};\trans{\epsi}\to\point{S};\trans{\epsi}) && \mbox{Lemma \ref{Lem:SyqEpsProps}(2)}\\
			&= \Lambda((\point{Q}\olessthan\point{R});\pi;\trans{\epsi}\to(\point{Q}\olessthan\point{R});\rho;\trans{\epsi}) && \mbox{Lemma \ref{Lem:Product}(2)}\\
			&= \Lambda((\point{Q}\olessthan\point{R});(\pi;\trans{\epsi}\to\rho;\trans{\epsi})) && \mbox{Lemma \ref{Lem:Univ}(6)}\\			
			&= (\point{R}\olessthan\point{S});\Lambda(\pi;\trans{\epsi}\to\rho;\trans{\epsi}) && \mbox{Lemma \ref{Lem:SyqEpsProps}(3)}\\
			&= (\point{R}\olessthan\point{S});\Rpc.		
		\end{xalignat*}
	\item The computation
		\begin{xalignat*}{2}
			\point{\trans{Q}}
			&= \Lambda(\vect{\trans{Q}})\\
			&= \Lambda(\vect{Q};\swap) && \mbox{Lemma \ref{Lem:VectOps}(4)}\\
			&= \Lambda(\point{Q};\trans{\epsi};\swap) && \mbox{Lemma \ref{Lem:SyqEpsProps}(2)}\\
			&= \point{Q};\Lambda(\trans{\epsi};\swap) && \mbox{Lemma \ref{Lem:SyqEpsProps}(3)}\\
			&= \point{Q};\Swap			
		\end{xalignat*}
		shows the assertion.
	\item We have
		\begin{xalignat*}{2}
			\point{R;S}
			&= \Lambda(\vect{R;S})\\
			&= \Lambda((\vect{R}\olessthan\vect{S});\comp) && \mbox{Lemma \ref{Lem:VectOps}(5)}\\
			&= \Lambda((\point{R};\trans{\epsi}\olessthan\point{S};\trans{\epsi});\comp) && \mbox{Lemma \ref{Lem:SyqEpsProps}(2)}\\
			&= \Lambda((\point{R}\olessthan\point{S});(\trans{\epsi}\otimes\trans{\epsi});\comp) && \mbox{sharpness}\\
			&= (\point{R}\olessthan\point{S});\Lambda((\trans{\epsi}\otimes\trans{\epsi});\comp) && \mbox{Lemma \ref{Lem:SyqEpsProps}(3)}\\
			&= (\point{R}\olessthan\point{S});\Comp.			
		\end{xalignat*}
	\item Last but not least, from
		\begin{xalignat*}{2}
			\lefteqn{\point{\rres{R}{T}}}\\
			&= \Lambda(\vect{\rres{R}{T}})\\
			&= \Lambda(\rres{(\vect{T};\trans{\rho}\to(\rres{\vect{R}}{\comp}))}{\trans{\pi}}) && \mbox{Lemma \ref{Lem:VectOps}(6)}\\
			&= \Lambda(\rres{(\point{T};\trans{\epsi};\trans{\rho}\to(\rres{(\point{R};\trans{\epsi})}{\comp}))}{\trans{\pi}}) && \mbox{Lemma \ref{Lem:SyqEpsProps}(2)}\\
			&= \Lambda(\rres{(\point{T};\trans{\epsi};\trans{\rho}\to\point{R};(\rres{\trans{\epsi}}{\comp}))}{\trans{\pi}}) && \mbox{Lemma \ref{Lem:SyqEpsProps}(2)}\\
			&= \Lambda(\rres{((\point{R}\olessthan\point{T});\rho;\trans{\epsi};\trans{\rho}\to(\point{R}\olessthan\point{T});\pi;(\rres{\trans{\epsi}}{\comp}))}{\trans{\pi}})\nocomments\\
			& && \mbox{Lemma \ref{Lem:Product}(2)}\\
			&= \Lambda((\point{R}\olessthan\point{T});(\rres{(\rho;\trans{\epsi};\trans{\rho}\to\pi;(\rres{\trans{\epsi}}{\comp}))}{\trans{\pi}})) && \mbox{Lemma \ref{Lem:Univ}(6)}\\
			&= (\point{R}\olessthan\point{T});\Lambda(\rres{(\rho;\trans{\epsi};\trans{\rho}\to\pi;(\rres{\trans{\epsi}}{\comp}))}{\trans{\pi}}) && \mbox{Lemma  \ref{Lem:SyqEpsProps}(3)}\\
			&= (\point{R}\olessthan\point{S});\Rres		
		\end{xalignat*}
		we obtain (6).\qed
\end{enumerate}
\end{proof}

It is now possible to show an internal version of each axiom and/or property of the operations on relations for their internal morphism. We will only show that the identity is left and right neutral for composition ((2) and (4) below), that composition distributes over join from the left ((5) below), and that $\trans{(Q;R)}=\trans{R};\trans{Q}$ ((7) below).

\begin{lemma}\label{Lem:InternalCatProps}
We have:
\begin{enumerate}
	\item $(\Top_{A\times B\,1};\vect{\id_A}\olessthan\id_{A\times B});\comp=\id_{A\times B}$.
	\item $(\Top_{{\mathcal P}(A\times B)1};\CI_A\olessthan\id_{{\mathcal P}(A\times B)});\Comp=\id_{{\mathcal P}(A\times B)}$,
	\item $(\id_{B\times A}\olessthan\Top_{B\times A\,1};\vect{\id_A});\comp=\id_{B\times A}$.
	\item $(\id_{{\mathcal P}(B\times A)}\olessthan\Top_{{\mathcal P}(B\times A)1};\CI_A);\Comp=\id_{{\mathcal P}(B\times A)}$,
	\item $(\id_{{\mathcal P}(A\times B)}\otimes\join);\Comp=((\id_{{\mathcal P}(A\times B)}\otimes\pi);\Comp\olessthan(\id_{{\mathcal P}(A\times B)}\otimes\rho);\Comp);\join$,
	\item $\Comp;\Swap=(\Swap\otimes\Swap);\swap;\Comp$.
\end{enumerate}
\end{lemma}

\begin{proof}
\begin{enumerate}
	\item First of all, using the abbreviation $i=\id_{(A\times A)\times(A\times B)}\sqcap\pi;\rho;\trans{\pi};\trans{\rho}$ we have
		\begin{xalignat*}{2}
			\lefteqn{(\Top_{A\times B\,1};\vect{\id_A}\olessthan\id_{A\times B});i}\\
			&= (\Top_{A\times B\,1};\vect{\id_A};\trans{\pi}\sqcap\trans{\rho});i\\
			&= \Top_{A\times B\,1};\vect{\id_A};\trans{\pi};i\sqcap\trans{\rho};i && \mbox{Lemma \ref{Lem:Univ}(1)}\\
			&= \Top_{A\times B\,1};\vect{\id_A};(\trans{\pi}\sqcap\rho;\trans{\pi};\trans{\rho})\sqcap\trans{\rho}\sqcap\pi;\trans{\rho};\trans{\pi} && \mbox{Lemma \ref{Lem:Univ}(3)}\\
			&= \Top_{A\times B\,1};\Top_{1A};(\id_A\olessthan\id_A);(\trans{\pi}\sqcap\rho;\trans{\pi};\trans{\rho})\sqcap\trans{\rho}\sqcap\pi;\trans{\rho};\trans{\pi}\\
			&= \Top_{A\times B\,A};(\id_A\olessthan\id_A);(\trans{\pi}\sqcap\rho;\trans{\pi};\trans{\rho})\sqcap\trans{\rho}\sqcap\pi;\trans{\rho};\trans{\pi} && \mbox{$1$ unit}\\
			&= \Top_{A\times B\,A};((\id_A\olessthan\id_A);\trans{\pi}\sqcap(\id_A\olessthan\id_A);\rho;\trans{\pi};\trans{\rho})\sqcap\trans{\rho}\sqcap\pi;\trans{\rho};\trans{\pi} && \mbox{Lemma \ref{Lem:Univ}(1)}\\
			&= \Top_{A\times B\,A};((\id_A\olessthan\id_A);\trans{\pi}\sqcap\trans{\pi};\trans{\rho})\sqcap\trans{\rho}\sqcap\pi;\trans{\rho};\trans{\pi} && \mbox{Lemma \ref{Lem:Product}(2)}\\
			&= \Top_{A\times B\,A};(\trans{\pi};\trans{\pi}\sqcap\trans{\rho};\trans{\pi}\sqcap\trans{\pi};\trans{\rho})\sqcap\trans{\rho}\sqcap\pi;\trans{\rho};\trans{\pi} && \mbox{Lemma \ref{Lem:Univ}(1)}\\
			&= \Top_{A\times B\,A\times B};(\pi;(\trans{\pi};\trans{\pi}\sqcap\trans{\rho};\trans{\pi})\sqcap\trans{\rho})\sqcap\trans{\rho}\sqcap\pi;\trans{\rho};\trans{\pi} && \mbox{Lemma \ref{Lem:Basics}(3)}\\	
			&= \Top_{A\times B\,A\times B};(\pi;\trans{\pi};\trans{\pi}\sqcap\pi;\trans{\rho};\trans{\pi}\sqcap\trans{\rho})\sqcap\trans{\rho}\sqcap\pi;\trans{\rho};\trans{\pi} && \mbox{Lemma \ref{Lem:Univ}(1)}\\
			&= \pi;\trans{\pi};\trans{\pi}\sqcap\pi;\trans{\rho};\trans{\pi}\sqcap\trans{\rho} && \mbox{Lemma \ref{Lem:Univ}(4)}\\
			&= \pi;(\trans{\pi}\sqcap\trans{\rho});\trans{\pi}\sqcap\trans{\rho} && \mbox{Lemma \ref{Lem:Univ}(4)}\\			
			&= \pi;(\id_A\olessthan\id_A);\trans{\pi}\sqcap\trans{\rho}\\
			&= \pi;(\id_A\olessthan\id_A)\olessthan\id_{A\times B}.
		\end{xalignat*}
		This implies
		\begin{xalignat*}{2}
			(\Top_{A\times B\,1};\vect{\id_A}\olessthan\id_{A\times B});\comp
			&= (\Top_{A\times B\,1};\vect{\id_A}\olessthan\id_{A\times B});i;(\pi\otimes\rho)\\
			&= (\pi;(\id_A\olessthan\id_A)\olessthan\id_{A\times B});(\pi\otimes\rho) && \mbox{see above}\\			
			&= \pi;(\id_A\olessthan\id_A);\pi\olessthan\rho && \mbox{sharpness}\\
			&= \pi\olessthan\rho && \mbox{Lemma \ref{Lem:Product}(2)}\\
			&= \id_{A\times B}.
		\end{xalignat*}
	\item We immediately conclude
		\begin{xalignat*}{2}
			\lefteqn{(\Top_{{\mathcal P}(A\times B)1};\CI_A\olessthan\id_{{\mathcal P}(A\times B)});\Comp}\\
			&= \Lambda((\Top_{{\mathcal P}(A\times B)1};\CI_A\olessthan\id_{{\mathcal P}(A\times B)});(\trans{\epsi}\otimes\trans{\epsi});\comp) && \mbox{Lemma \ref{Lem:SyqEpsProps}(3)}\\
			&= \Lambda((\Top_{{\mathcal P}(A\times B)1};\CI_A;\trans{\epsi}\olessthan\trans{\epsi});\comp) && \mbox{sharpness}\\
			&= \Lambda((\Top_{{\mathcal P}(A\times B)1};\vect{\id_A})\olessthan\trans{\epsi});\comp) && \mbox{Lemma \ref{Lem:SyqEpsProps}(2)}\\
			&= \Lambda(\trans{\epsi};(\Top_{A\times B1};\vect{\id_A})\olessthan\id_{A\times B});\comp) && \mbox{Lemma \ref{Lem:Basics}(2)}\\
			&= \Lambda(\trans{\epsi}) && \mbox{by (1)}\\
			&= \id_{{\mathcal P}(A\times B)}.
		\end{xalignat*}
	\item This is shown similar to (1).
	\item This follows analogously to (2).
	\item We conclude (5) from
		\begin{xalignat*}{2}
			\lefteqn{(\id_{{\mathcal P}(A\times B)}\otimes\join);\Comp}\\
			&= \Lambda((\id_{{\mathcal P}(A\times B)}\otimes\join);(\trans{\epsi}\otimes\trans{\epsi});\comp) && \mbox{Lemma \ref{Lem:SyqEpsProps}(3)}\\
			&= \Lambda((\trans{\epsi}\otimes\join;\trans{\epsi});\comp) && \mbox{sharpness}\\
			&= \Lambda((\trans{\epsi}\otimes(\pi;\trans{\epsi}\sqcup\rho;\trans{\epsi});\comp) && \mbox{Lemma \ref{Lem:SyqEpsProps}(2)}\\
			&= \Lambda(((\trans{\epsi}\otimes\pi;\trans{\epsi})\sqcup(\trans{\epsi}\otimes\rho;\trans{\epsi}));\comp)\\
			&= \Lambda((\trans{\epsi}\otimes\pi;\trans{\epsi});\comp\sqcup(\trans{\epsi}\otimes\rho;\trans{\epsi});\comp)\\
			&= \Lambda((\id_{{\mathcal P}(A\times B)}\otimes\pi);(\trans{\epsi}\otimes\trans{\epsi});\comp\sqcup(\id_{{\mathcal P}(A\times B)}\otimes\rho);(\trans{\epsi}\otimes\trans{\epsi});\comp)\nocomments\\
			&&& \mbox{sharpness}\\
			&= \Lambda((\id_{{\mathcal P}(A\times B)}\otimes\pi);\Comp;\trans{\epsi}\sqcup(\id_{{\mathcal P}(A\times B)}\otimes\rho);\Comp;\trans{\epsi}) && \mbox{Lemma \ref{Lem:SyqEpsProps}(2)}\\
			&= \Lambda(((\id_{{\mathcal P}(A\times B)}\otimes\pi);\Comp\olessthan(\id_{{\mathcal P}(A\times B)}\otimes\rho);\Comp);\pi;\trans{\epsi}\\
			&~~~~~~\sqcup((\id_{{\mathcal P}(A\times B)}\otimes\pi);\Comp\olessthan(\id_{{\mathcal P}(A\times B)}\otimes\rho);\Comp);\rho;\Comp;\trans{\epsi}) && \mbox{Lemma \ref{Lem:Product}(2)}\\	
			&= \Lambda(((\id_{{\mathcal P}(A\times B)}\otimes\pi);\Comp\olessthan(\id_{{\mathcal P}(A\times B)}\otimes\rho);\Comp);(\pi;\trans{\epsi}\sqcup\rho;\Comp;\trans{\epsi}))\nocomments\\	
			&= ((\id_{{\mathcal P}(A\times B)}\otimes\pi);\Comp\olessthan(\id_{{\mathcal P}(A\times B)}\otimes\rho);\Comp);\Lambda(\pi;\trans{\epsi}\sqcup\rho;\Comp;\trans{\epsi})\nocomments\\
			&&& \mbox{Lemma \ref{Lem:SyqEpsProps}(3)}\\
			&= ((\id_{{\mathcal P}(A\times B)}\otimes\pi);\Comp\olessthan(\id_{{\mathcal P}(A\times B)}\otimes\rho);\Comp);\join.
		\end{xalignat*}
	\item Consider the following computation
		\begin{xalignat*}{2}
			\Comp;\Swap
			&= \Lambda(\Comp;\trans{\epsi};\swap) && \mbox{Lemma \ref{Lem:SyqEpsProps}(3)}\\
			&= \Lambda((\trans{\epsi}\otimes\trans{\epsi});\comp;\swap) && \mbox{Lemma \ref{Lem:SyqEpsProps}(2)}\\
			&= \Lambda((\trans{\epsi}\otimes\trans{\epsi});(\swap\otimes\swap);\swap;\comp) && \mbox{Lemma \ref{Lem:SwapETC} (9)}\\
			&= \Lambda((\trans{\epsi};\swap\otimes\trans{\epsi};\swap);\swap;\comp) && \mbox{sharpness}\\
			&= \Lambda((\Swap;\trans{\epsi}\otimes\Swap;\trans{\epsi});\swap;\comp) && \mbox{Lemma \ref{Lem:SyqEpsProps}(2)}\\
			&= \Lambda((\Swap\otimes\Swap);(\trans{\epsi}\otimes\trans{\epsi});\swap;\comp) && \mbox{sharpness}\\
			&= \Lambda((\Swap\otimes\Swap);\swap;(\trans{\epsi}\otimes\trans{\epsi});\comp) && \mbox{Lemma \ref{Lem:SwapETC}(6)}\\
			&= (\Swap\otimes\Swap);\swap;\Comp. && \mbox{Lemma \ref{Lem:SyqEpsProps}(3)}\tag*{$\Box$}
		\end{xalignat*}
\end{enumerate}
\end{proof}

The last theorem of this section shows that the internal completeness of $\Omega$ can be used to show the existence of arbitrary unions and intersections of relations assuming that the set of relations in question can be internalized.

\begin{theorem}
Suppose $Q_i:A\to B$ for all $i\in I$. Furthermore, assume that there is a relation $j:{\mathcal P}(A\times B)\to{\mathcal P}(A\times B)$ with
\begin{enumerate}
	\item $j\sqsubseteq\id_{{\mathcal P}(A\times B)}$,
	\item $\point{Q_i};j=\point{Q_i}$ for all $i\in I$,
	\item if $k\sqsubseteq\id_{{\mathcal P}(A\times B)}$ and $\point{Q_i};k=\point{Q_i}$ for all $i\in I$, then $j\sqsubseteq k$.
\end{enumerate}
Then the least upper bound and greatest lower bound of the set $\{Q_i\mid i\in I\}$ exist, and we have 
$$ \bigsqcup\limits_{i\in I}Q_i=\prel{\lub{\Omega}{\Top_{1{\mathcal P}(A\times B)};j}}~~\mbox{and}~~\bigsqcap\limits_{i\in I}Q_i=\prel{\glb{\Omega}{\Top_{1{\mathcal P}(A\times B)};j}}. $$
\end{theorem}

\begin{proof}
We only show that the least upper bound of $\{Q_i\mid i\in I\}$ does exist and is given by the right-hand side of the equation above, i.e., by the relation $\prel{\lub{\Omega}{\Top_{1{\mathcal P}(A\times B)};j}}$. The result for the greatest lower bound follows analogously. First, we want to show that the relation $\prel{\lub{\Omega}{\Top_{1{\mathcal P}(A\times B)};j}}$ is an upper bound of the set $\{Q_i\mid i\in I\}$. Therefore, we compute
\begin{xalignat*}{2}
	\point{Q_i}
	&= \point{Q_i};j && \mbox{by (2)}\\	
	&\sqsubseteq \Top_{1{\mathcal P}(A\times B)};j\\	
	&\sqsubseteq \lub{\Omega}{\Top_{1{\mathcal P}(A\times B)};j};\trans{\Omega}. && \mbox{Lemma \ref{Lem:BoundLemma}(9)}
\end{xalignat*}
From Lemma \ref{Lem:RelInclusion} we obtain $Q_i\sqsubseteq\prel{\lub{\Omega}{\Top_{1{\mathcal P}(A\times B)};j}}$. Now suppose $R:A\to B$ is another upper bound of $\{Q_i\mid i\in I\}$. Then we have $\point{Q_i}\sqsubseteq\point{R};\trans{\Omega}$ for all $i\in I$ by Lemma \ref{Lem:RelInclusion}. This implies
\begin{xalignat*}{2}
	\lefteqn{\point{Q_i};(\Top_{{\mathcal P}(A\times B)1};\point{R};\trans{\Omega}\sqcap\id_{{\mathcal P}(A\times B)})}\\
	&= \Top_{11};\point{R};\trans{\Omega}\sqcap\point{Q_i} && \mbox{Lemma \ref{Lem:Basics}(2)}\\
	&= \point{R};\trans{\Omega}\sqcap\point{Q_i} && \Top_{11}=\id_1\\	
	&= \point{Q_i}, && \mbox{see above}
\end{xalignat*}
for all $i\in I$ so that $j\sqsubseteq\Top_{{\mathcal P}(A\times B)1};\point{R};\trans{\Omega}\sqcap\id_{{\mathcal P}(A\times B)}$ follows from (3). We conclude
\begin{xalignat*}{2}
	\Top_{1{\mathcal P}(A\times B)};j
	&\sqsubseteq \Top_{1{\mathcal P}(A\times B)};(\Top_{{\mathcal P}(A\times B)1};\point{R};\trans{\Omega}\sqcap\id_{{\mathcal P}(A\times B)})\\	
	&\sqsubseteq \Top_{11};\point{R};\trans{\Omega}\sqcap\Top_{1{\mathcal P}(A\times B)} && \mbox{Lemma \ref{Lem:Basics}(2)}\\
	&= \point{R};\trans{\Omega}.
\end{xalignat*}
Lemma \ref{Lem:BoundLemma}(11) implies $\lub{\Omega}{\Top_{1{\mathcal P}(A\times B)};j}\sqsubseteq\point{R};\trans{\Omega}$ so that 
$\prel{\lub{\Omega}{\Top_{1{\mathcal P}(A\times B)};j}}\sqsubseteq R$ follows immediately from Lemma \ref{Lem:RelInclusion}.\qed
\end{proof}

The partial identity $j$ of the previous theorem is an internal version of the set $\{Q_i\mid i\in I\}$. The second property of $j$ simply guarantees that $j$ contains each $Q_i$ as a point. The third property requires that $j$ does not contain any other points. The point $\lub{\Omega}{\Top_{1{\mathcal P}(A\times B)};j}$ resp.\ the point $\glb{\Omega}{\Top_{1{\mathcal P}(A\times B)};j}$ represent the least upper resp.\ greatest lower bound of the set as an element of ${\mathcal P}(A\times B)$.

\section{Adjoint Maps}

As part of an internal version of the fixed point calculus \cite{FPC} we need an internal notion of a pair of adjoint maps, i.e., a pair of maps $f:A\to B$ and $f^\#:B\to A$ satisfying
$$ f(x)\leq y\iff x\leq f^\#(y). $$
The following definition is an immediate translation of the property above.

\begin{definition}\label{Def:adjunction}
Let $E_A:A\to A$ and $E_B:B\to B$ be orderings. A pair of maps $f:A\to B$ and $f^\#:B\to A$
is called an adjunction (or adjoint maps) with respect to $E_A$ and $E_B$ iff 
$$ f;E_B=E_A;\trans{f^\#}. $$
We call $f$ and $f^\#$ the lower and upper adjoint, respectively.
\end{definition}

As usual we will not mention the orderings involved in an adjunction if it is clear from the context.

If $f:C\times A\to B$ and $g:C\times B\to A$ are binary maps, then we call the pair an adjunction if $\pi\olessthan f:C\times A\to C\times B$ and
$\pi\olessthan g:C\times B\to C\times A$ is an adjunction with respect to $\id_C\otimes E_A$ and $\id_C\otimes E_B$. This generalization to binary maps
corresponds to Definition \ref{Def:adjunction} in the following sense. If the binary maps do not depend on the additional parameter, i.e., if $f=\rho;f'$
and $g=\rho;g'$ for maps $f':A\to B$ and $g':B\to A$, then $f,g$ is an adjunction iff $f',g'$ is an adjunction. The next lemma shows this in our abstract setting.
Please note that this lemma requires $\Top_{AC};\Top_{CB}=\Top_{AB}$. In the concrete case that simply says that $C$ is not the empty set since otherwise
$C\times A$ and $C\times B$ will be empty. In that case $f$ and $g$ are the empty maps, which always form an adjunction even if $f'$ and $g'$ do not.

\begin{lemma}
Let $E_A:A\to A$ and $E_B:B\to B$ be orderings, $f:A\to B$ and $g:B\to A$ a pair of maps, and $\Top_{AC};\Top_{CB}=\Top_{AB}$. Then $f,g$ is and adjunction iff 
$\rho;f:C\times A\to B$ and $\rho;g:C\times B\to A$ is an adjunction.
\end{lemma}

\begin{proof}
First suppose $\rho;f:C\times A\to B$ and $\rho;g:C\times B\to A$ is an adjunction with respect to $\id_C\otimes E_A$ and $\id_C\otimes E_B$ . Then we have
\begin{xalignat*}{2}
  f;E_B
  &= \Top_{AB}\sqcap f;E_B\\
  &= \Top_{AC};\Top_{CB}\sqcap f;E_B && \mbox{assumption}\\
  &= \trans{\rho};\pi;\trans{\pi};\rho\sqcap f;E_B\\
  &= \trans{\rho};(\pi;\trans{\pi}\sqcap\rho;f;E_B;\trans{\rho});\rho && \mbox{Lemma \ref{Lem:Univ}(1)}\\
  &= \trans{\rho};(\pi\olessthan\rho;f;E_B);\rho\\
  &= \trans{\rho};(\pi\olessthan\rho;f);(\id_C\otimes E_B);\rho && \mbox{sharpness}\\
  &= \trans{\rho};(\id_C\otimes E_A);\trans{(\pi\olessthan\rho;g)};\rho && \mbox{$\rho;f$ and $\rho;g$ adjunction}\\
  &= \trans{\rho};(\id_C\otimes E_A);(\trans{\pi}\ogreaterthan\trans{g};\trans{\rho});\rho\\
  &= \trans{\rho};(\trans{\pi}\ogreaterthan E_A;\trans{g};\trans{\rho});\rho && \mbox{sharpness}\\
  &= \trans{\rho};(\pi;\trans{\pi}\sqcap\rho;E_A;\trans{g};\trans{\rho});\rho\\
  &= \trans{\rho};\pi;\trans{\pi};\rho\sqcap E_A;\trans{g} && \mbox{Lemma \ref{Lem:Univ}(1)}\\
  &= \Top_{AC};\Top_{CB}\sqcap E_A;\trans{g}\\
  &= \Top_{AB}\sqcap E_A;\trans{g} && \mbox{assumption}\\
  &= E_A;\trans{g}.
\end{xalignat*}
Now, assume that $f,g$ is an adjunction. Then we obtain
\begin{xalignat*}{2}
  (\pi\olessthan\rho;f);(\id_C\otimes E_B)
  &= \pi\olessthan\rho;f;E_B && \mbox{sharpness}\\
  &= \pi\olessthan\rho;E_A;\trans{g} && \mbox{$f,g$ adjunction}\\
  &= \trans{\pi}\ogreaterthan E_A;\trans{g};\trans{\rho}\\
  &= (\id_C\otimes E_A);(\trans{\pi}\ogreaterthan\trans{g};\trans{\rho}) && \mbox{sharpness}\\
  &= (\id_C\otimes E_A);\trans{(\pi\olessthan\rho;g)},
\end{xalignat*}
i.e., that $\rho;f$ and $\rho;g$ form an adjunction.\qed
\end{proof}

The next lemma establishes an alternative characterization of an adjunction that is often better suited to show that a given pair of maps is indeed an
adjoint pair. 

\begin{lemma}\label{Lem:AdjointAlt}
Let $E_A:A\to A$ and $E_B:B\to B$ be orderings and $f:A\to B$ and $g:B\to A$ be maps. Then $f$ and $g$ are an adjunction iff
 $f;E_B;g\sqsubseteq E_A$ and $g;\trans{E}_A;f\sqsubseteq\trans{E}_B$.
 \end{lemma}
 
 \begin{proof}
Consider the following computation
 \begin{xalignat*}{2}
 	f;E_B=E_A;\trans{g}
 	&\iff f;E_B\sqsubseteq E_A;\trans{g}\mbox{ and }E_A;\trans{g}\sqsubseteq f;E_B\\
 	&\iff f;E_B;g\sqsubseteq E_A\mbox{ and }\trans{f};E_A;\trans{g}\sqsubseteq E_B && \mbox{Lemma \ref{Lem:Maps}(1)}\\
 	&\iff f;E_B;g\sqsubseteq E_A\mbox{ and }g;\trans{E}_A;f\sqsubseteq\trans{E}_B\tag*{$\Box$}
\end{xalignat*}
\end{proof}

The next lemma shows some well-known properties of adjoint maps in our abstract setting. The lemma actually shows that $f;f^\#$ is a closure and $f^\#;f$ is a kernel operation. In fact, Property (1) states that $f;f^\#$ is expanding and $f^\#;f$ is contracting. Property (2) is just the monotonicy of $f $ and $f^\#$, and Property (3) immediately implies the idempotency of $f;f^\#$ and $f^\#;f$.
 
\begin{lemma}\label{Lem:Adjoints}
Let $E_A:A\to A$ and $E_B:B\to B$ be orderings and $f:A\to B$ and $f^\#:B\to A$ be an adjunction. Then we have:
\begin{enumerate}
    \item $f;f^\#\sqsubseteq E_A$ and $f^\#;f\sqsubseteq\trans{E}_2$.
    \item $f$ and $f^\#$ are monotone.
    \item $f;f^\#;f=f$ and $f^\#;f;f^\#=f^\#$.
\end{enumerate}
\end{lemma}

\begin{proof}
\begin{enumerate}
    \item The first inclusion follows immediately from
        \begin{xalignat*}{2}
            f;f^\#
            &\sqsubseteq f;E_B;f^\#\\
            &= E_A;\trans{f^\#};f^\# && \mbox{adjunction}\\
            &\sqsubseteq E_A. && \mbox{$f^\#$ univalent}
        \end{xalignat*}
        The second inclusion is shown analogously.
    \item First we have
        \begin{xalignat*}{2}
            E_A;f;f^\#
            &\sqsubseteq E_A;E_A&& \mbox{by (1)}\\
            &\sqsubseteq E_A.
        \end{xalignat*}
        This implies 
        \begin{xalignat*}{2}
           E_A;f
           &\sqsubseteq E_A;\trans{f^\#} && \mbox{see above and Lemma \ref{Lem:Maps}(1)}\\
           &= f;E_B. && \mbox{adjunction}
        \end{xalignat*}
       The monotonicity of $f^\#$ is shown analogously.
	\item First we obtain $f;f^\#;f\sqsubseteq f;\trans{E}_B$ by (1). On the other hand, we have
	    \begin{xalignat*}{2}
           f;f^\#;f
           &\sqsubseteq E_A;f && \mbox{by (1)}\\
           &\sqsubseteq f;E_B. && \mbox{by (2)}
        \end{xalignat*}
        Lemma \ref{Lem:AntiSymm} now implies $f;f^\#;f=f$. The second assertion is shown analogously.\qed
\end{enumerate}
\end{proof}

The next lemma shows that the composition of two adjunctions leads to another adjunction.

\begin{lemma}\label{Lem:AdjointComp}
Let $E_A:A\to A, E_B:B\to B, E_C:C\to C$ be orderings, $f:A\to B$ and $f^\#:B\to A$ be an adjunction, and $g:B\to C$ and $g^\#:C\to B$ be an adjunction. 
Then $f;g$ and $g^\#;f^\#$ is an adjunction.
\end{lemma}

\begin{proof}
This follows immediately from
$$ f;g;E_C = f;E_B;\trans{g^\#}=E_A;\trans{f^\#};\trans{g^\#}=E_A;\trans{(g^\#;f^\#)} $$
only using the properties of the adjunctions.\qed
\end{proof}

The next lemma focuses on adjunctions of binary maps. In that case we are always allowed to modify the additional parameter before applying the
adjunction without violating the adjoint property.

\begin{lemma}\label{Lem:BinAdjointComp}
Let $E_A:A\to A, E_B:B\to B$ be orderings, $f:C\times A\to B$ and $f^\#:C\times B\to A$ be an adjunction, and $g:D\to C$ be a map. 
Then $(g\otimes\id_A);f:D\times A\to B$ and $(g\otimes\id_B);f^\#:D\times B\to A$ is an adjunction.
\end{lemma}

\begin{proof}
In order to show that $(g\otimes\id_A);f$ and $(g\otimes\id_B);f^\#$ form an adjunction we need to verify
$(\pi\olessthan(g\otimes\id_A);f);(\id_D\otimes E_B)=(\id_D\otimes E_A);\trans{(\pi\olessthan(g\otimes\id_B);f^\#)}$. In order to apply
the property $(\pi\olessthan f);(\id_D\otimes E_B)=(\id_D\otimes E_A);\trans{(\pi\olessthan f^\#)}$ of the adjoint maps $f$ and $f^\#$ we
need to move $g$ to the outside, i.e., we want to first show that
$$ \pi\olessthan(g\otimes\id_A);f=((\id_D\olessthan g)\otimes\id_A);\assoc;(\id_D\otimes(\pi\olessthan f));\trans{\assoc};((\id_D\ogreaterthan\trans{g})\otimes\id_B). $$
Therefore, consider the following computation
\begin{xalignat*}{2}
  ((\id_D\olessthan g)\otimes\id_A);\assoc
  &= (\pi;(\id_D\olessthan g)\olessthan\rho);\assoc\\
  &= ((\pi\olessthan\pi;g)\olessthan\rho);\assoc && \mbox{Lemma \ref{Lem:Univ}(1)}\\
  &= \pi\olessthan(\pi;g\olessthan\rho) && \mbox{Lemma \ref{Lem:SwapETC}(8)}\\
  &= \pi\olessthan(g\otimes\id_A).
\end{xalignat*}
Obviously, the property above is also true if we replace $\id_A$ by $\id_B$. Now we obtain
\begin{xalignat*}{2}
  \lefteqn{(\id_D\otimes(\pi\olessthan f));\trans{\assoc};((\id_D\ogreaterthan\trans{g})\otimes\id_B)}\\
  &= (\id_D\otimes(\pi\olessthan f));(\trans{\pi}\ogreaterthan(\trans{g}\otimes\id_B)) && \mbox{see above}\\
  &= \trans{\pi}\ogreaterthan(\pi\olessthan f);(\trans{g}\otimes\id_B) && \mbox{sharpness}\\
  &= \trans{\pi}\ogreaterthan(\pi;\trans{g}\olessthan f), && \mbox{sharpness}
\end{xalignat*}
and finally
\begin{xalignat*}{2}
  \lefteqn{((\id_D\olessthan g)\otimes\id_A);\assoc;(\id_D\otimes(\pi\olessthan f));\trans{\assoc};((\id_D\ogreaterthan\trans{g})\otimes\id_B)}\\
  &= (\pi\olessthan(g\otimes\id_A));(\trans{\pi}\ogreaterthan(\pi;\trans{g}\olessthan f)) && \mbox{see above}\\  
  &= \pi;\trans{\pi}\sqcap(g\otimes\id_A);(\pi;\trans{g}\olessthan f) && \mbox{sharpness}\\
  &= \pi;\trans{\pi}\sqcap((g\otimes\id_A);\pi;\trans{g}\olessthan(g\otimes\id_A);f) && \mbox{Lemma \ref{Lem:Univ}(1)}\\
  &= \pi;\trans{\pi}\sqcap(\pi;g;\trans{g}\olessthan(g\otimes\id_A);f) && \mbox{Lemma \ref{Lem:Product}(2)}\\ 
  &= \pi;\trans{\pi}\sqcap\pi;g;\trans{g};\trans{\pi}\sqcap(g\otimes\id_A);f;\trans{\rho}\\
  &= \pi;\trans{\pi}\sqcap(g\otimes\id_A);f;\trans{\rho} && \mbox{$g$ total}\\
  &= \pi\olessthan(g\otimes\id_A);f.
\end{xalignat*}
The property
$$ \pi\olessthan(g\otimes\id_B);f^\#=((\id_D\olessthan g)\otimes\id_B);\assoc;(\id_D\otimes(\pi\olessthan f^\#));\trans{\assoc};((\id_D\ogreaterthan\trans{g})\otimes\id_A) $$
is shown analogously. In addition, we have
\begin{xalignat*}{2}
   \lefteqn{(\id_D\otimes(\pi\olessthan f));\trans{\assoc};((\id_D\ogreaterthan\trans{g})\otimes\id_B);(\id_D\otimes E_B)}\\
   &= (\id_D\otimes(\pi\olessthan f));\trans{\assoc};((\id_D\ogreaterthan\trans{g})\otimes E_B) && \mbox{sharpness}\\
   &= (\id_D\otimes(\pi\olessthan f));\trans{\assoc};(\id_{D\times C}\otimes E_B);((\id_D\ogreaterthan\trans{g})\otimes\id_B) && \mbox{sharpness}\\
   &= (\id_D\otimes(\pi\olessthan f));\trans{\assoc};((\id_D\otimes\id_C)\otimes E_B);((\id_D\ogreaterthan\trans{g})\otimes\id_B)\\
   &= (\id_D\otimes(\pi\olessthan f));(\id_D\otimes(\id_C\otimes E_B));\trans{\assoc};((\id_D\ogreaterthan\trans{g})\otimes\id_B) && \mbox{Lemma \ref{Lem:SwapETC}(8)}\\
   &= (\id_D\otimes(\pi\olessthan f);(\id_C\otimes E_B));\trans{\assoc};((\id_D\ogreaterthan\trans{g})\otimes\id_B), && \mbox{sharpness}
\end{xalignat*}  
and analogously
\begin{xalignat*}{2}
  \lefteqn{((\id_D\olessthan g)\otimes\id_A);\assoc;(\id_D\otimes(\id_C\otimes E_A);\trans{(\pi\olessthan f^\#)})}\\
  &~~~~~~~~~~~~~~~~~~~=(\id_C\otimes E_A);((\id_D\olessthan g)\otimes\id_A);\assoc;(\id_D\otimes\trans{(\pi\olessthan f^\#)}).
\end{xalignat*}
Now, we obtain
\begin{xalignat*}{2}
   \lefteqn{(\pi\olessthan(g\otimes\id_A);f);(\id_D\otimes E_B)}\\
   &= ((\id_D\olessthan g)\otimes\id_A);\assoc;(\id_D\otimes(\pi\olessthan f));\trans{\assoc};((\id_D\ogreaterthan\trans{g})\otimes\id_B);(\id_D\otimes E_B)\\
   &= ((\id_D\olessthan g)\otimes\id_A);\assoc;(\id_D\otimes(\pi\olessthan f);(\id_C\otimes E_B));\trans{\assoc};((\id_D\ogreaterthan\trans{g})\otimes\id_B)\\
   &= ((\id_D\olessthan g)\otimes\id_A);\assoc;(\id_D\otimes(\id_C\otimes E_A);\trans{(\pi\olessthan f^\#)});\trans{\assoc};((\id_D\ogreaterthan\trans{g})\otimes\id_B)\\
   &= (\id_C\otimes E_A);((\id_D\olessthan g)\otimes\id_A);\assoc;(\id_D\otimes\trans{(\pi\olessthan f^\#)});\trans{\assoc};((\id_D\ogreaterthan\trans{g})\otimes\id_B)\\
   &= (\id_C\otimes E_A);\trans{(\pi\olessthan(g\otimes\id_B);f^\#)},
\end{xalignat*}
where each step uses the properties shown so far or the fact that $f,f^\#$ is an adjunction.\qed
\end{proof}

Last but not least, we want to show that the internal morphisms of composition and the residual form an adjunction. In particular, Property (1) shows that $\Rres$ is the upper adjoint of $\Comp$ in the first parameter. Please note that our definition of an adjunction of binary maps is based on the second parameter so that an additional application of $\swap$ in (1) is necessary. Property (2) shows that $\Lres$, defined analogously to the left residual, is the upper adjoint of $\Comp$ in the second parameter. 

\begin{lemma}\label{Lem:CompResAdj}
The following pairs of binary maps form an adjunction
\begin{enumerate}
	\item $\swap;\Comp$ and $\swap;\Rres$,
	\item $\Comp$ and $\Lres:=(\Swap\otimes\Swap);\swap;\Rres;\Swap$.
\end{enumerate}
\end{lemma}

\begin{proof}
First of all we have
\begin{xalignat*}{2}
	\swap;\Comp 
	&= \swap;\Lambda((\trans{\epsi}\otimes\trans{\epsi});\comp)\\
	&= \Lambda(\swap;(\trans{\epsi}\otimes\trans{\epsi});\comp) && \mbox{Lemma \ref{Lem:SyqEpsProps}(3)}\\
	&= \Lambda((\trans{\epsi}\otimes\trans{\epsi});\swap;\comp), && \mbox{Lemma \ref{Lem:SwapETC}(6)}\\
  	\swap;\Rres 
  	&= \swap;\Lambda(\rres{(\rho;\trans{\epsi};\trans{\rho}\to\pi;(\rres{\trans{\epsi}}{\comp}))}{\trans{\pi}})\\
  	&= \Lambda(\swap;(\rres{(\rho;\trans{\epsi};\trans{\rho}\to\pi;(\rres{\trans{\epsi}}{\comp}))}{\trans{\pi}})) && \mbox{Lemma \ref{Lem:SyqEpsProps}(3)}\\
  	&= \Lambda(\rres{(\swap;(\rho;\trans{\epsi};\trans{\rho}\to\pi;(\rres{\trans{\epsi}}{\comp})))}{\trans{\pi}}) && \mbox{Lemma \ref{Lem:Maps}(2)}\\
  	&= \Lambda(\rres{(\swap;\rho;\trans{\epsi};\trans{\rho}\to\swap;\pi;(\rres{\trans{\epsi}}{\comp}))}{\trans{\pi}}) && \mbox{Lemma \ref{Lem:Maps}(3)}\\
  	&= \Lambda(\rres{(\pi;\trans{\epsi};\trans{\rho}\to\rho;(\rres{\trans{\epsi}}{\comp}))}{\trans{\pi}}) && \mbox{Lemma \ref{Lem:Product}(2)}\\
  	&= \Lambda(\rres{(\pi;\trans{\epsi};\trans{\rho}\to(\rres{\rho;\trans{\epsi}}{\comp}))}{\trans{\pi}}). && \mbox{Lemma \ref{Lem:Maps}(2)}
\end{xalignat*}
Furthermore, we have
\begin{xalignat*}{2}
  \lefteqn{(\pi\olessthan\swap;\Comp);(\rres{(\pi;\trans{\epsi};\trans{\rho}\to(\rres{\rho;\trans{\epsi}}{\comp}))}{\trans{\pi}})}\\
  &= \rres{((\pi\olessthan\swap;\Comp);(\pi;\trans{\epsi};\trans{\rho}\to(\rres{\rho;\trans{\epsi}}{\comp})))}{\trans{\pi}} && \mbox{Lemma \ref{Lem:Maps}(2)}\\  
  &= \rres{(((\pi\olessthan\swap;\Comp);\pi;\trans{\epsi};\trans{\rho}\to(\pi\olessthan\swap;\Comp);(\rres{\rho;\trans{\epsi}}{\comp})))}{\trans{\pi}} && \mbox{Lemma \ref{Lem:Maps}(3)}\\
  &= \rres{(\pi;\trans{\epsi};\trans{\rho}\to(\pi\olessthan\swap;\Comp);(\rres{\rho;\trans{\epsi}}{\comp}))}{\trans{\pi}} && \mbox{Lemma \ref{Lem:Product}(2)}\\
  &= \rres{(\pi;\trans{\epsi};\trans{\rho}\to(\rres{(\pi\olessthan\swap;\Comp);\rho;\trans{\epsi}}{\comp}))}{\trans{\pi}} && \mbox{Lemma \ref{Lem:Maps}(2)}\\
  &= \rres{(\pi;\trans{\epsi};\trans{\rho}\to(\rres{\swap;\Comp;\trans{\epsi}}{\comp}))}{\trans{\pi}} && \mbox{Lemma \ref{Lem:Product}(2)}\\
  &= \rres{(\pi;\trans{\epsi};\trans{\rho}\to(\rres{((\trans{\epsi}\otimes\trans{\epsi});\swap;\comp)}{\comp}))}{\trans{\pi}} && \mbox{see above}\\
  &\sqsupseteq \rres{(\pi;\trans{\epsi};\trans{\rho}\to((\trans{\epsi}\otimes\trans{\epsi});\swap))}{\trans{\pi}} && \mbox{Lemma \ref{Lem:ResProps}(2)}\\
  &= \rres{(\pi;\trans{\epsi};\trans{\rho}\to((\pi;\trans{\epsi}\olessthan\rho;\trans{\epsi});(\trans{\rho}\ogreaterthan\trans{\pi})))}{\trans{\pi}}\\ 
  &= \rres{(\pi;\trans{\epsi};\trans{\rho}\to(\pi;\trans{\epsi};\trans{\rho}\sqcap\rho;\trans{\epsi};\trans{\pi}))}{\trans{\pi}} && \mbox{sharpness}\\
  &= \rres{(\pi;\trans{\epsi};\trans{\rho}\to\pi;\trans{\epsi};\trans{\rho}\sqcap\pi;\trans{\epsi};\trans{\rho}\to\rho;\trans{\epsi};\trans{\pi})}{\trans{\pi}} && \mbox{Theorem \ref{Th:HCequal}(4d)}\\  
  &= \rres{(\pi;\trans{\epsi};\trans{\rho}\to\rho;\trans{\epsi};\trans{\pi})}{\trans{\pi}} && \mbox{Theorem \ref{Th:HCequal}(4a)}\\
  &\sqsupseteq \rres{(\rho;\trans{\epsi};\trans{\pi})}{\trans{\pi}} && \mbox{Theorem \ref{Th:HCequal}(4c)}\\
  &\sqsupseteq \rho;\trans{\epsi}. && \mbox{Lemma \ref{Lem:ResProps}(2)}
\end{xalignat*}
This implies $\Lambda((\pi\olessthan\swap;\Comp);(\rres{(\pi;\trans{\epsi};\trans{\rho}\to(\rres{\rho;\trans{\epsi}}{\comp}))}{\trans{\pi}}))\sqsubseteq\Lambda(\rho;\trans{\epsi});\Omega$ by Lemma \ref{Lem:RelInclusion}. From this we obtain Property (a) as
\begin{xalignat*}{2}
  \lefteqn{(\pi\olessthan\swap;\Comp);\swap;\Rres}\\
  &= (\pi\olessthan\swap;\Comp);\Lambda(\rres{(\pi;\trans{\epsi};\trans{\rho}\to(\rres{\rho;\trans{\epsi}}{\comp}))}{\trans{\pi}}) && \mbox{see above}\\
  &= \Lambda( (\pi\olessthan\swap;\Comp);(\rres{(\pi;\trans{\epsi};\trans{\rho}\to(\rres{\rho;\trans{\epsi}}{\comp}))}{\trans{\pi}})) && \mbox{Lemma \ref{Lem:SyqEpsProps}(3)}\\
  &\sqsubseteq \Lambda(\rho;\trans{\epsi});\Omega && \mbox{see above}\\
  &= \rho;\Lambda(\trans{\epsi});\Omega && \mbox{Lemma \ref{Lem:SyqEpsProps}(3)}\\
  &= \rho;\Omega.
\end{xalignat*}
Last but not least, we start with the computation
\begin{xalignat*}{2}
  \lefteqn{(\pi\olessthan\swap;\Rres);(\trans{\epsi}\otimes\trans{\epsi});\swap;\comp}\\
  &= (\pi;\trans{\epsi}\olessthan\swap;\Rres;\trans{\epsi});\swap;\comp && \mbox{sharpness}\\
  &= (\pi;\trans{\epsi}\olessthan\rres{(\pi;\trans{\epsi};\trans{\rho}\to(\rres{\rho;\trans{\epsi}}{\comp}))}{\trans{\pi}});\swap;\comp && \mbox{see above}\\
  &= (\pi;\trans{\epsi}\olessthan\rres{(\pi;\trans{\epsi};\trans{\rho}\to(\rres{\rho;\trans{\epsi}}{\comp}))}{\trans{\pi}});(\trans{\rho}\ogreaterthan\trans{\pi});\comp\\
  &= (\pi;\trans{\epsi};\trans{\rho}\sqcap(\rres{(\pi;\trans{\epsi};\trans{\rho}\to(\rres{\rho;\trans{\epsi}}{\comp}))}{\trans{\pi}});\trans{\pi});\comp && \mbox{sharpness}\\
  &\sqsubseteq (\pi;\trans{\epsi};\trans{\rho}\sqcap(\pi;\trans{\epsi};\trans{\rho}\to(\rres{\rho;\trans{\epsi}}{\comp})));\comp && \mbox{Lemma \ref{Lem:ResProps}(2)}\\
  &\sqsubseteq (\rres{\rho;\trans{\epsi}}{\comp});\comp\\
  &\sqsubseteq \rho;\trans{\epsi}. && \mbox{Lemma \ref{Lem:ResProps}(2)}
\end{xalignat*}
This implies $\Lambda((\pi\olessthan\swap;\Rres);(\trans{\epsi}\otimes\trans{\epsi});\swap;\comp)\sqsubseteq\Lambda(\rho;\trans{\epsi});\trans{\Omega}$
by Lemma \ref{Lem:RelInclusion}. From this we obtain Property (b) as
\begin{xalignat*}{2}
  (\pi\olessthan\swap;\Rres);\swap;\Comp
  &= (\pi\olessthan\swap;\Rres);\Lambda(\trans{\epsi}\otimes\trans{\epsi});\swap;\comp) && \mbox{see above}\\
  &= \Lambda((\pi\olessthan\swap;\Rres);(\trans{\epsi}\otimes\trans{\epsi});\swap;\comp) && \mbox{Lemma \ref{Lem:SyqEpsProps}(3)}\\
  &\sqsubseteq \Lambda(\rho;\trans{\epsi});\trans{\Omega} && \mbox{see above}\\
  &= \rho;\Lambda(\trans{\epsi});\trans{\Omega} && \mbox{Lemma \ref{Lem:SyqEpsProps}(3)}\\
  &= \rho;\trans{\Omega}.
\end{xalignat*}
After these preparations we are now ready to prove the lemma.
\begin{enumerate}
	\item Now, recall that by Lemma \ref{Lem:AdjointAlt} it is sufficient to show the following two inclusions:
		\begin{xalignat*}{2}
		  \mbox{(i)}~~~ & (\pi\olessthan\swap;\Comp);(\id_{{\mathcal P}(B\times C)}\otimes\Omega);(\pi\olessthan\swap;\Rres)\sqsubseteq\id_{{\mathcal P}(B\times C)}\otimes\Omega,\\
		  \mbox{(ii)}~~~ & (\pi\olessthan\swap;\Rres);\trans{(\id_{{\mathcal P}(B\times C)}\otimes\Omega)};(\pi\olessthan\swap;\Comp)\sqsubseteq\trans{(\id_{{\mathcal P}(B\times C)}\otimes\Omega)}.
		\end{xalignat*}
		(i) is shown by 
		\begin{xalignat*}{2}
		  \lefteqn{(\pi\olessthan\swap;\Comp);(\id_{{\mathcal P}(B\times C)}\otimes\Omega);(\pi\olessthan\swap;\Rres)}\\  
		  &\sqsubseteq (\pi\olessthan\swap;\Comp);((\id_{{\mathcal P}(B\times C)}\otimes\Omega);\pi\olessthan(\id_{{\mathcal P}(B\times C)}\otimes\Omega);\swap;\Rres)\\
		  &= (\pi\olessthan\swap;\Comp);(\pi\olessthan(\id_{{\mathcal P}(B\times C)}\otimes\Omega);\swap;\Rres) && \mbox{Lemma \ref{Lem:Product}(2)}\\
		  &= (\pi\olessthan\swap;\Comp);(\pi\olessthan\swap;(\Omega\otimes\id_{{\mathcal P}(B\times C)});\Rres) && \mbox{Lemma \ref{Lem:SwapETC}(6)}\\  
		  &\sqsubseteq (\pi\olessthan\swap;\Comp);(\pi\olessthan\swap;\Rres;\Omega) && \mbox{Lemma \ref{Lem:InternMono}(4)}\\
		  &\sqsubseteq (\pi\olessthan\swap;\Comp);(\pi\olessthan\swap;\Rres);(\id_{{\mathcal P}(B\times C)}\otimes\Omega) && \mbox{sharpness}\\ 
		  &= ((\pi\olessthan\swap;\Comp);\pi\olessthan (\pi\olessthan\swap;\Comp);\swap;\Rres);(\id_{{\mathcal P}(B\times C)}\otimes\Omega)\nocomments\\
		  &&& \mbox{Lemma \ref{Lem:Univ}(1)}\\
		  &= (\pi\olessthan (\pi\olessthan\swap;\Comp);\swap;\Rres);(\id_{{\mathcal P}(B\times C)}\otimes\Omega) && \mbox{Lemma \ref{Lem:Product}(2)}\\
		  &\sqsubseteq (\pi\olessthan\rho;\Omega);(\id_{{\mathcal P}(B\times C)}\otimes\Omega) && \mbox{by (a)}\\
		  &= (\id_{{\mathcal P}(B\times C)}\otimes\Omega);(\id_{{\mathcal P}(B\times C)}\otimes\Omega)\\
		  &\sqsubseteq \id_{{\mathcal P}(B\times C)}\otimes\Omega
		\end{xalignat*}
		and (ii) by
		\begin{xalignat*}{2}
		  \lefteqn{(\pi\olessthan\swap;\Rres);\trans{(\id_{{\mathcal P}(B\times C)}\otimes\Omega)};(\pi\olessthan\swap;\Comp)}\\
		  &\sqsubseteq (\pi\olessthan\swap;\Rres);(\trans{(\id_{{\mathcal P}(B\times C)}\otimes\Omega)};\pi\olessthan\trans{(\id_{{\mathcal P}(B\times C)}\otimes\Omega)};\swap;\Comp)\nocomments\\
		  &= (\pi\olessthan\swap;\Rres);(\pi\olessthan\trans{(\id_{{\mathcal P}(B\times C)}\otimes\Omega)};\swap;\Comp)~~~~~~~~~~~~~~ && \mbox{Lemma \ref{Lem:Product}(2)}\\
		  &= (\pi\olessthan\swap;\Rres);(\pi\olessthan\swap;\trans{(\Omega\otimes\id_{{\mathcal P}(B\times C)})};\Comp) && \mbox{Lemma \ref{Lem:SwapETC}(6)}\\
		  &\sqsubseteq (\pi\olessthan\swap;\Rres);(\pi\olessthan\swap;\Comp;\trans{\Omega}) && \mbox{Lemma \ref{Lem:InternMono}(2)}\\
		  &\sqsubseteq (\pi\olessthan\swap;\Rres);(\pi\olessthan\swap;\Comp);\trans{(\id_{{\mathcal P}(B\times C)}\otimes\Omega)} && \mbox{sharpness}\\ 
		  &= ((\pi\olessthan\swap;\Rres);\pi\olessthan (\pi\olessthan\swap;\Rres);\swap;\Comp);\trans{(\id_{{\mathcal P}(B\times C)}\otimes\Omega)}\nocomments\\
		  &&& \mbox{Lemma \ref{Lem:Univ}(1)}\\
		  &= (\pi\olessthan (\pi\olessthan\swap;\Rres);\swap;\Comp);\trans{(\id_{{\mathcal P}(B\times C)}\otimes\Omega)} && \mbox{Lemma \ref{Lem:Product}(2)}\\
		  &\sqsubseteq (\pi\olessthan\rho;\trans{\Omega});\trans{(\id_{{\mathcal P}(B\times C)}\otimes\Omega)} && \mbox{by (b)}\\
		  &= \trans{(\id_{{\mathcal P}(B\times C)}\otimes\Omega)};\trans{(\id_{{\mathcal P}(B\times C)}\otimes\Omega)}\\
		  &\sqsubseteq \trans{(\id_{{\mathcal P}(B\times C)}\otimes\Omega)}.
		\end{xalignat*}
	\item As in (1) we use Lemma \ref{Lem:AdjointAlt} and show
		\begin{xalignat*}{2}
		  \mbox{(i)}~~~ & (\pi\olessthan\Comp);(\id_{{\mathcal P}(A\times B)}\otimes\Omega);(\pi\olessthan\Lres)\sqsubseteq\id_{{\mathcal P}(A\times B)}\otimes\Omega,\\
		  \mbox{(ii)}~~~ & (\pi\olessthan\Lres);\trans{(\id_{{\mathcal P}(A\times B)}\otimes\Omega)};(\pi\olessthan\Comp)\sqsubseteq\trans{(\id_{{\mathcal P}(A\times B)}\otimes\Omega)}.
		\end{xalignat*}
		In order to show (i) we first compute 
		\begin{xalignat*}{2}
		  \lefteqn{(\pi\olessthan\Comp);\Lres}\\
		  &= (\pi\olessthan\Comp);(\Swap\otimes\Swap);\swap;\Rres;\Swap\\
		  &= (\pi;\Swap\olessthan\Comp;\Swap);\swap;\Rres;\Swap && \mbox{sharpness}\\
		  &= (\pi;\Swap\olessthan(\Swap\otimes\Swap);\swap;\Comp);\swap;\Rres;\Swap && \mbox{Lemma \ref{Lem:InternalCatProps}(6)}\\
		  &= ((\Swap\otimes\Swap);\pi\olessthan(\Swap\otimes\Swap);\swap;\Comp);\swap;\Rres;\Swap\nocomments\\
		  &&& \mbox{Lemma \ref{Lem:Product}(2)}\\
		  &= (\Swap\otimes\Swap);(\pi\olessthan\swap;\Comp);\swap;\Rres;\Swap && \mbox{Lemma \ref{Lem:Univ}(1)}\\
		  &\sqsubseteq (\Swap\otimes\Swap);\rho;\Omega;\Swap && \mbox{by (a)}\\
		  &= \rho;\Swap;\Omega;\Swap && \mbox{Lemma \ref{Lem:Product}(2)}\\
		  &\sqsubseteq \rho;\Swap;\Swap;\Omega && \mbox{Lemma \ref{Lem:InternMono}(1)}\\
		  &= \rho;\Omega  
		\end{xalignat*}
		and then
		\begin{xalignat*}{2}
		  \lefteqn{(\id_{{\mathcal P}(A\times B)}\otimes\Omega);\Lres}\\
		  &= (\id_{{\mathcal P}(A\times B)}\otimes\Omega);(\Swap\otimes\Swap);\swap;\Rres;\Swap\\
		  &= (\Swap\otimes\Omega;\Swap);\swap;\Rres;\Swap && \mbox{sharpness}\\
		  &\sqsubseteq (\Swap\otimes\Swap;\Omega);\swap;\Rres;\Swap && \mbox{Lemma \ref{Lem:InternMono}(1)}\\
		  &\sqsubseteq (\Swap\otimes\Swap);(\id_{{\mathcal P}(A\times B)}\otimes\Omega);\swap;\Rres;\Swap && \mbox{sharpness}\\
		  &= (\Swap\otimes\Swap);\swap;(\Omega\otimes\id_{{\mathcal P}(A\times B)});\Rres;\Swap && \mbox{Lemma \ref{Lem:SwapETC}(6)}\\
		  &\sqsubseteq (\Swap\otimes\Swap);\swap;\Rres;\Omega;\Swap && \mbox{Lemma \ref{Lem:InternMono}(4)}\\
		  &\sqsubseteq (\Swap\otimes\Swap);\swap;\Rres;\Swap;\Omega && \mbox{Lemma \ref{Lem:InternMono}(1)}\\
		  &= \Lres;\Omega.
		\end{xalignat*}
		Now we obtain (i) from
		\begin{xalignat*}{2}
		  \lefteqn{(\pi\olessthan\Comp);(\id_{{\mathcal P}(A\times B)}\otimes\Omega);(\pi\olessthan\Lres)}\\  
		  &\sqsubseteq (\pi\olessthan\Comp);((\id_{{\mathcal P}(A\times B)}\otimes\Omega);\pi\olessthan(\id_{{\mathcal P}(A\times B)}\otimes\Omega);\Lres)\\
		  &= (\pi\olessthan\Comp);(\pi\olessthan(\id_{{\mathcal P}(A\times B)}\otimes\Omega);\Lres) && \mbox{Lemma \ref{Lem:Product}(2)}\\
		  &\sqsubseteq (\pi\olessthan\Comp);(\pi\olessthan\Lres;\Omega) && \mbox{see above}\\
		  &= (\pi\olessthan\Comp);(\pi\olessthan\Lres);(\id_{{\mathcal P}(A\times B)}\otimes\Omega) && \mbox{sharpness}\\
		  &= ((\pi\olessthan\Comp);\pi\olessthan(\pi\olessthan\Comp);\Lres);(\id_{{\mathcal P}(A\times B)}\otimes\Omega) && \mbox{Lemma \ref{Lem:Univ}(1)}\\
		  &= (\pi\olessthan(\pi\olessthan\Comp);\Lres);(\id_{{\mathcal P}(A\times B)}\otimes\Omega) && \mbox{Lemma \ref{Lem:Product}(2)}\\
		  &\sqsubseteq (\pi\olessthan\rho;\Omega);(\id_{{\mathcal P}(A\times B)}\otimes\Omega) && \mbox{see above}\\
		  &= (\id_{{\mathcal P}(A\times B)}\otimes\Omega);(\id_{{\mathcal P}(A\times B)}\otimes\Omega)\\
		  &\sqsubseteq \id_{{\mathcal P}(A\times B)}\otimes\Omega.
		\end{xalignat*}
		In order to prove (ii) we first have
		\begin{xalignat*}{2}
			\Swap;\Swap
			&= \Lambda(\Swap;\trans{\epsi};\swap) && \mbox{Lemma \ref{Lem:SyqEpsProps}(3)}\\
			&= \Lambda(\trans{\epsi};\swap;\swap) && \mbox{Lemma \ref{Lem:SyqEpsProps}(2)}\\
			&= \Lambda(\trans{\epsi}) && \mbox{Lemma \ref{Lem:SwapETC}(5)}\\
			&= \id_{{\mathcal P}(A\times B)}.
		\end{xalignat*}
		This implies
		\begin{xalignat*}{2}
			\lefteqn{(\pi\olessthan\Lres);\Comp}\\
			&= (\pi\olessthan(\Swap\otimes\Swap);\swap;\Rres;\Swap);\Comp\\
			&= (\pi\olessthan(\Swap\otimes\Swap);\swap;\Rres;\Swap);\Comp;\Swap;\Swap && \mbox{see above}\\
			&= (\pi\olessthan(\Swap\otimes\Swap);\swap;\Rres;\Swap);(\Swap\otimes\Swap);\swap;\Comp;\Swap\nocomments\\
			&&& \mbox{Lemma \ref{Lem:InternalCatProps}(6)}\\
			&= (\pi;\Swap\olessthan(\Swap\otimes\Swap);\swap;\Rres;\Swap;\Swap);\swap;\Comp;\Swap\nocomments\\ 
			&&& \mbox{sharpness}\\
			&= (\pi;\Swap\olessthan(\Swap\otimes\Swap);\swap;\Rres);\swap;\Comp;\Swap && \mbox{see above}\\	
			&= ((\Swap\otimes\Swap);\pi\olessthan(\Swap\otimes\Swap);\swap;\Rres);\swap;\Comp;\Swap\nocomments\\
			&&& \mbox{Lemma \ref{Lem:Product}(2)}\\
			&= (\Swap\otimes\Swap);(\pi\olessthan\swap;\Rres);\swap;\Comp;\Swap && \mbox{Lemma \ref{Lem:Univ}(1)}\\
			&\sqsubseteq (\Swap\otimes\Swap);\rho;\trans{\Omega};\Swap && \mbox{by (b)}\\
			&= \rho;\Swap;\trans{\Omega};\Swap && \mbox{Lemma \ref{Lem:Product}(2)}\\
			&\sqsubseteq \rho;\Swap;\Swap;\trans{\Omega} && \mbox{Lemma \ref{Lem:InternMono}(1)}\\
			&\sqsubseteq \rho;\trans{\Omega}. && \mbox{see above}
		\end{xalignat*}	
		Finally, we obtain
		\begin{xalignat*}{2}
		  \lefteqn{(\pi\olessthan\Lres);\trans{(\id_{{\mathcal P}(A\times B)}\otimes\Omega)};(\pi\olessthan\Comp)}\\
		  &\sqsubseteq (\pi\olessthan\Lres);(\trans{(\id_{{\mathcal P}(A\times B)}\otimes\Omega)};\pi\olessthan\trans{(\id_{{\mathcal P}(A\times B)}\otimes\Omega)};\Comp)\\
		  &= (\pi\olessthan\Lres);(\pi\olessthan\trans{(\id_{{\mathcal P}(A\times B)}\otimes\Omega)};\Comp) && \mbox{Lemma \ref{Lem:Product}(2)}\\
		  &\sqsubseteq (\pi\olessthan\Lres);(\pi\olessthan\Comp;\trans{\Omega}) && \mbox{Lemma \ref{Lem:InternMono}(3)}\\
		  &= (\pi\olessthan\Lres);(\pi\olessthan\Comp);\trans{(\id_{{\mathcal P}(A\times B)}\otimes\Omega)} && \mbox{sharpness}\\ 
		  &= ((\pi\olessthan\Lres);\pi\olessthan (\pi\olessthan\Lres);\Comp);\trans{(\id_{{\mathcal P}(A\times B)}\otimes\Omega)} && \mbox{Lemma \ref{Lem:Univ}(1)}\\
		  &= (\pi\olessthan (\pi\olessthan\Lres);\Comp);\trans{(\id_{{\mathcal P}(A\times B)}\otimes\Omega)} && \mbox{Lemma \ref{Lem:Product}(2)}\\
		  &\sqsubseteq (\pi\olessthan\rho;\trans{\Omega});\trans{(\id_{{\mathcal P}(A\times B)}\otimes\Omega)} && \mbox{see above}\\
		  &= \trans{(\id_{{\mathcal P}(A\times B)}\otimes\Omega)};\trans{(\id_{{\mathcal P}(A\times B)}\otimes\Omega)}\\
		  &\sqsubseteq \trans{(\id_{{\mathcal P}(A\times B)}\otimes\Omega)}.\tag*{$\Box$}
		\end{xalignat*}
\end{enumerate}
\end{proof}

\section{Internal Fixed Point Theorem}

In this section we are going to establish an internal version of the well-known fixed point theorem for monotone maps
on a power set. 

In order to show the fixed point theorem we need an internal version of monotonicity.

Later we might need to apply the fixed point theorem iteratively two or more times to a given map by focusing on a particular parameter each time. For this reason we will present the fixed point 
theorem for monotone maps in a parametrized version, i.e., for binary maps.

\begin{definition}
Let $E:A\to A$ be an ordering, and $f:C\times A\to A$ be a map. Then a map $h:C\to A$ is called an internal fixed point in the
second parameter of $f$ iff $(\id_C\olessthan h);f=h$.
\end{definition}

Consider the special case of a map $f:A\to A$. Then a fixed point $h:1\to A$ in the second parameter of $\rho;f:1\times A\to A$ is a point and satisfies
\begin{xalignat*}{2}
	h;f
  	&=  (\id_1\olessthan h);\rho;f &&\mbox{Lemma \ref{Lem:Product}(2)}\\
  	&= h && \mbox{$h$ fixed point}
\end{xalignat*}
Conversely, if $p:1\to A$ is a point satisfying $p;f=p$, then
\begin{xalignat*}{2}
	(\id_1\olessthan p);\rho;f
	&= p;f  &&\mbox{Lemma \ref{Lem:Product}(2)}\\
	&= p,
\end{xalignat*}
i.e., $p$ is a fixed point in the second parameter of $\rho;f$. Therefore, we say that $p$ is a fixed point of $f:A\to A$ iff $p;f=p$.

Now, we are going to prove an internal version of the fixed point theorem for monotone maps for complete orderings. Please note that
the proof is actually just a relation algebraic translation of the well-known set-theoretic proof.

\begin{theorem}\label{Th:FixedPointTheorem}
Let $E:A\to A$ be a complete ordering, and $f:C\times A\to A$ be a monotone map in the second parameter with respect to $E$. Then
$\mu_2(f):=\glb{E}{\trans{\pi};(\rho\sqcap f;E)}$ is a fixed point in the second parameter of $f$. Furthermore, the following
(internal) fixed point induction principle is valid:
$$ g\sqsubseteq(\id_C\olessthan g);f;E\mbox{ implies }g\sqsubseteq\mu_2(f);E\mbox{ for all maps $g:C\to A$}. $$
\end{theorem}

\begin{proof}
First of all, $\mu_2(f)$ is a map since $E$ is complete. If we use the abbreviation $M:=\trans{\pi};(\rho\sqcap f;E)$,
then we obtain
\begin{xalignat*}{2}
    M
    &= \trans{\pi};(\rho\sqcap f;E)\\
    &= \trans{\pi};(\id_{C\times A}\sqcap f;E;\trans{\rho});\rho && \mbox{Lemma \ref{Lem:Maps}(3)}\\
    &= \trans{\pi};(\id_{C\times A}\sqcap f;E;\trans{\rho});(\id_{C\times A}\sqcap f;E;\trans{\rho});\rho && \mbox{Lemma \ref{Lem:PartId}(2)}\\
    &\sqsubseteq \trans{\pi};(\id_{C\times A}\sqcap f;E;\trans{\rho});f;E;\trans{\rho};\rho\\
    &\sqsubseteq \trans{\pi};(\id_{C\times A}\sqcap f;E;\trans{\rho});f;E && \mbox{$\rho$ univalent}\\
    &= \trans{\pi};(\pi;\trans{\pi}\sqcap\rho;\trans{\rho}\sqcap f;E;\trans{\rho});f;E\\
    &= \trans{\pi};(\pi;\trans{\pi}\sqcap(\rho\sqcap f;E);\trans{\rho});f;E && \mbox{Lemma \ref{Lem:Maps}(1)}\\
    &= (\trans{\pi}\sqcap\trans{\pi};(\rho\sqcap f;E);\trans{\rho});f;E && \mbox{Lemma \ref{Lem:Maps}(3)}\\
    &= (\trans{\pi}\sqcap M;\trans{\rho});f;E\\
    &= (\id_C\olessthan M);f;E\\
    &\sqsubseteq (\id_C\olessthan\ma{E}{\mu_2(f)});f;E && \mbox{Lemma \ref{Lem:BoundLemma}(2)}\\
    &= (\id_C\olessthan\mu_2(f);E);f;E && \mbox{Lemma \ref{Lem:BoundLemma}(6)\&(7)}\\
    &= (\id_C\olessthan\mu_2(f));(\id_C\otimes E);f;E\\
    &\sqsubseteq (\id_C\olessthan\mu_2(f));f;E;E && \mbox{$f$ monotone}\\
    &\sqsubseteq (\id_C\olessthan\mu_2(f));f;E\\
    &= \ma{E}{(\id_C\olessthan\mu_2(f));f}. && \mbox{Lemma \ref{Lem:BoundLemma}(6)\&(7)}
\end{xalignat*}
From this we immediately conclude
\begin{xalignat*}{2}
    \mu_2(f)
    &=\glb{E}{M}\\
    &\sqsubseteq \ma{E}{\mi{E}{M}}\\
    &= \ma{E}{\mi{E}{\ma{E}{(\id_C\olessthan\mu_2(f));f}}} && \mbox{see above and Lemma \ref{Lem:ResProps}(1)}\\
    &= \ma{E}{(\id_C\olessthan\mu_2(f));f} && \mbox{Lemma \ref{Lem:BoundLemma}(3)}\\
    &= (\id_C\olessthan\mu_2(f));f;E. && \mbox{Lemma \ref{Lem:BoundLemma}(6)\&(7)}
\end{xalignat*}
Furthermore, we have
\begin{xalignat*}{2}
   (\id_C\olessthan\mu_2(f));f
   &= (\id_C\olessthan(\mu_2(f)\sqcap(\id_C\olessthan\mu_2(f));f;E));f && \mbox{see above}\\
   &= (\trans{\pi}\sqcap(\mu_2(f)\sqcap(\id_C\olessthan\mu_2(f));f;E);\trans{\rho});f\\
   &= (\trans{\pi}\sqcap\mu_2(f);\trans{\rho}\sqcap(\id_C\olessthan\mu_2(f));f;E;\trans{\rho});f && \mbox{Lemma \ref{Lem:Maps}(1)}\\
   &= ((\id_C\olessthan\mu_2(f))\sqcap(\id_C\olessthan\mu_2(f));f;E;\trans{\rho});f\\
   &= (\id_C\olessthan\mu_2(f));(\id_{C\times A}\sqcap f;E;\trans{\rho});f && \mbox{Lemma \ref{Lem:Maps}(1)}\\
   &= (\id_C\olessthan\mu_2(f));(\id_{C\times A}\sqcap\pi;\trans{\pi}\sqcap f;E;\trans{\rho});f && \mbox{$\pi$ total}\\
   &= (\id_C\olessthan\mu_2(f));(\id_{C\times A}\sqcap(\pi\olessthan f;E));f\\
   &\sqsubseteq (\id_C\olessthan\mu_2(f));(f\sqcap(\pi\olessthan f;E);f)\\
   &= (\id_C\olessthan\mu_2(f));(f\sqcap(\pi\olessthan f);(\id_C\otimes E);f)\\
   &\sqsubseteq (\id_C\olessthan\mu_2(f));(f\sqcap(\pi\olessthan f);f;E) && \mbox{$f$ monotone}\\
   &= (\id_C\olessthan\mu_2(f));((\pi\olessthan f);\rho\sqcap(\pi\olessthan f);f;E)\\
   &= (\id_C\olessthan\mu_2(f));(\pi\olessthan f);(\rho\sqcap f;E) && \mbox{Lemma \ref{Lem:Maps}(1)}\\
   &\sqsubseteq \trans{\pi};\pi;\trans{\pi};(\rho\sqcap f;E)\\
   &\sqsubseteq \trans{\pi};(\rho\sqcap f;E) && \mbox{$\pi$ univalent}\\
   &= M\\
   &\sqsubseteq \ma{E}{\mu_2(f)} && \mbox{Lemma \ref{Lem:BoundLemma}(2)}\\
   &= \mu_2(f);E. && \mbox{Lemma \ref{Lem:BoundLemma}(6)\&(7)}
\end{xalignat*}
We obtain $\mu_2(f)=(\id_C\olessthan\mu_2(f));f$ from Lemma \ref{Lem:AntiSymm} and the computations above.
This shows that $\mu_2(f)$ is a fixed point in the second parameter of $f$. In order to prove the (internal) fixed point induction principle
suppose $g:C\to A$ is a map satisfying $g\sqsubseteq(\id_C\olessthan g);f;E$. Then we have
\begin{xalignat*}{2}
    g
    &= g\sqcap (\id_C\olessthan g);f;E\\
    &= (\id_C\olessthan g);\rho\sqcap (\id_C\olessthan g);f;E\\
    &= (\id_C\olessthan g);(\rho\sqcap f;E) && \mbox{Lemma \ref{Lem:Maps}(1)}\\
    &\sqsubseteq \trans{\pi};(\id_A\sqcap f;E)\\
    &= M\\
    &\sqsubseteq \ma{E}{\mu_2(f)} && \mbox{Lemma \ref{Lem:BoundLemma}(2)}\\
    &= \mu_2(f);E. && \mbox{Lemma \ref{Lem:BoundLemma}(6)\&(7)}\tag*{$\Box$}
\end{xalignat*}
\end{proof}

Obviously, the relation $\glb{E}{\trans{\pi};(\rho\sqcap f;E)}$ always exists. If $E$ is complete, then this relation is a map. In the
remainder of the paper we will use $\mu_2(f)$ for the relation above only if $f$ is monotone in its second parameter, i.e., if $\mu_2(f)$
is used, it is implied (or has to be shown) that $f$ is monotone in its second parameter.

Please note that $\mu_2(f)$ is actually the least fixed point in the second parameter of $f$. In fact, if $g$ is another fixed point in the
second parameter of $f$, i.e., $(\id_C\olessthan g);f=g$, then $g\sqsubseteq\mu_2(f);E$ by using the fixed point induction principle.

A special case of the previous theorem is given if $f:A\to A$ is monotone. As already discussed above $\rho;f$ is monotone in the
second parameter and $\mu_2(\rho;f)$ is a fixed point of $f$. In this case we will simply write $\mu(f)$ instead of $\mu_2(\rho;f)$.
Furthermore, if $p:1\to A$ is a point with $p\sqsubseteq p;f;E$, then we have $p\sqsubseteq(\id_1\olessthan p);\rho;f;E$ so that
we obtain $p\sqsubseteq\mu_2(\rho;f);E$. With other words, we have the following version of the fixed point induction principle:
$$ p\sqsubseteq p;f;E\mbox{ implies }p\sqsubseteq\mu(f);E\mbox{ for all points $p:1\to A$}. $$

As discussed above we use the notation $\mu(f)$ only if $f$ is monotone, i.e., if $\mu(f)$ is used, it is implied (or has to be shown) that
$f$ is monotone.

The next lemma shows that the least fixed point is monotone assuming the original map was.

\begin{lemma}\label{Lem:PFixMono}
Let $E_1:A\to A$ be a complete order and $E_2:C\to C$ be an order. If $f:C\times A\to A$ is a monotone map with respect to $E_2\otimes E_1$ and $E_1$, then
$\mu_2(f)$ is monotone with respect to $E_2$ and $E_1$.
\end{lemma}

\begin{proof}
First, we want to verify that $f$ is monotone in its second parameter so that the use of the notation $\mu_2(f)$ is justified. This follows immediately
from the monotonicity of $f$ by $(\id_C\otimes E_1);f\sqsubseteq(E_2\otimes E_1);f\sqsubseteq f;E_1$. With the notation $M:=\trans{\pi};(\rho\sqcap f;E)$
from the previous theorem, we show first that $E_2;M\sqsubseteq M$. This follows from 
\begin{xalignat*}{2}
    E_2;M
    &= E_2;\trans{\pi};(\rho\sqcap f;E_1)\\
    &= \trans{\pi};(E_2\otimes\id_A);(\rho\sqcap f;E_1) &&\mbox{Lemma \ref{Lem:Product}(2)}\\
    &\sqsubseteq \trans{\pi};((E_2\otimes\id_A);\rho\sqcap(E_2\otimes\id_A);f;E_1)\\
    &= \trans{\pi};(\rho\sqcap(E_2\otimes\id_A);f;E_1) &&\mbox{Lemma \ref{Lem:Product}(2)}\\
    &\sqsubseteq \trans{\pi};(\rho\sqcap(E_2\otimes E_1);f;E_1)\\
    &\sqsubseteq \trans{\pi};(\rho\sqcap f;E_1;E_1) && \mbox{$f$ monotone}\\
    &\sqsubseteq \trans{\pi};(\rho\sqcap f;E_1)\\
    &= M.
\end{xalignat*}
From this we obtain
\begin{xalignat*}{2}
    \trans{E}_2;\mi{E_1}{M}
    &= \trans{E}_2;(\lres{\trans{M}}{\trans{E}_1})\\
    &\sqsubseteq \trans{E}_2;(\lres{\trans{(E_2;M)}}{\trans{E}_1}) && \mbox{above and Lemma \ref{Lem:ResProps}(1)}\\
    &= \trans{E}_2;\mi{E_1}{E_2;M}\\
    &\sqsubseteq \mi{E_1}{M} && \mbox{Lemma \ref{Lem:BoundLemma}(9)}
\end{xalignat*}
and then
\begin{xalignat*}{2}
   \trans{\glb{E_1}{M}};E_2;\glb{E_1}{M}
    &\sqsubseteq \trans{\mi{E_1}{M}};E_2;\glb{E_1}{M}\\
    &\sqsubseteq \trans{\mi{E_1}{M}};\glb{E_1}{M} && \mbox{see above}\\
    &\sqsubseteq \trans{\mi{E_1}{M}};\ma{E_1}{\mi{E_1}{M}}\\
    &\sqsubseteq E_1. && \mbox{Lemma \ref{Lem:BoundLemma}(10)}
\end{xalignat*}
This finally implies
\begin{xalignat*}{2}
    E_2;\mu_2(f)
    &\sqsubseteq \mu_2(f);\trans{\mu_2(f)};E_2;\mu_2(f) && \mbox{$\mu_2(f)$ total}\\
    &= \mu_2(f);\trans{\glb{E_1}{M}};E_2;\glb{E_1}{M}\\
    &\sqsubseteq \mu_2(f);E_1, && \mbox{see above}
\end{xalignat*}
i.e., that $\mu_2(f)$ is monotone.\qed
\end{proof}

\section{Fixed Point Calculus}

In this section we want to present the rules of the so-called fixed point calculus \cite{FPC} in relation algebraic form. We will use them
later as a convenient tool to prove properties about fixed points when we apply our theory. All rules will be presented in a parametrized form,
i.e., for binary instead of unary maps. The reason is again that maps in the Heyting category are nor necessarily functions between sets so that
fixing additional parameters is not possible. We will also present the unary version of each rule by specializing the general case.

We will start with the left fusion rule. Please notice that this rule was not mentioned in \cite{FPC} because it relates directly to the problem
of fixing additional parameters. For set-theoretic function this is immediate and not explicitly mentioned. In our approach we have to make this explicit.

\begin{theorem}[Left fusion rule]
Let $E:A\to A$ be a complete ordering, $f:C\to B$, and $g:B\times A\to A$ a monotone map with respect to $\id_B\otimes E$ and $E$. Then we have:
$$ f;\mu_2(g)=\mu_2((f\otimes\id_A);g). $$
\end{theorem}

\begin{proof}
We immediately compute
\begin{xalignat*}{2}
	f;\mu_2(g)
	&= f;\glb{E}{\trans{\pi};(\rho\sqcap g;E)}\\
	&= \glb{E}{f;\trans{\pi};(\rho\sqcap g;E)} && \mbox{Lemma \ref{Lem:BoundLemma}(8)}\\	
	&= \glb{E}{\trans{\pi};(f\otimes\id_A);(\rho\sqcap g;E)} && \mbox{Lemma \ref{Lem:Product}(2)}\\
	&= \glb{E}{\trans{\pi};((f\otimes\id_A);\rho\sqcap (f\otimes\id_A);g;E)} && \mbox{Lemma \ref{Lem:Maps}(1)}\\
	&= \glb{E}{\trans{\pi};(\rho\sqcap (f\otimes\id_A);g;E)} && \mbox{Lemma \ref{Lem:Product}(2)}\\
	&= \mu_2((f\otimes\id_A);g).\tag*{$\Box$}
\end{xalignat*}
\end{proof}

Please note that if $f$ is a point, then the previous theorem says that it does not matter whether one fixes the additional parameter of $g$ before
or after computing the fixed point. For set-theoretic functions we usually apply this without mentioning.

Now we are going to show the so-called diagonal rule from \cite{FPC} in a parametrized version. This rule focuses on
obtaining a fixed point by considering two parameters simultaneously vs.\ computing the fixed points for each parameter individually.

\begin{theorem}[Diagonal rule]
Let $E:A\to A$ be a complete ordering, and $f:(B\times A)\times A\to A$ a monotone map with respect to $(\id_B\otimes E)\otimes E$ and $E$. Then we have:
$$ \mu_2((\id_{B\times A}\olessthan\rho);f)=\mu_2(\mu_2(f)). $$
\end{theorem}

\begin{proof}
First, we have to verify that $f$ is monotone with respect to $\id_{B\times A}\otimes E$ and $E$, and that $\mu_2(f):B\times A\to A$ and $(\id_{B\times A}\olessthan\rho);f:B\times A\to A$ are monotone with respect to $\id_B\otimes E$ and $E$. The second property is shown by Lemma \ref{Lem:PFixMono} and the other two follow from
\begin{xalignat*}{2}
    (\id_{B\times A}\otimes E);f
    &\sqsubseteq ((\id_B\otimes E)\otimes E);f && E \mbox{ reflexive}\\
    &\sqsubseteq f;E,\\
    (\id_B\otimes E);(\id_{B\times A}\olessthan\rho);f
    &\sqsubseteq ((\id_B\otimes E)\olessthan(\id_{B\times A}\otimes E);\rho);f\\
    &= ((\id_B\otimes E)\olessthan\rho;E);f\\
    &= (\id_{B\times A}\olessthan\rho);((\id_B\otimes E)\otimes E);f\\
    &\sqsubseteq (\id_{B\times A}\olessthan\rho);f;E.
\end{xalignat*}
From the computation
\begin{xalignat*}{2}
    \lefteqn{\mu_2(\mu_2(f))}\\
    &= (\id_B\olessthan\mu_2(\mu_2(f)));\mu_2(f) && \mbox{$\mu_2(\mu_2(f))$ fixed point}\\
    &= (\id_B\olessthan\mu_2(\mu_2(f)));(\id_A\olessthan\mu_2(f));f && \mbox{$\mu_2(f)$ fixed point}\\
    &= ((\id_B\olessthan\mu_2(\mu_2(f)))\olessthan(\id_B\olessthan\mu_2(\mu_2(f)));\mu_2(f));f && \mbox{Lemma \ref{Lem:Maps}(1)}\\
    &= ((\id_B\olessthan\mu_2(\mu_2(f)))\olessthan\mu_2(\mu_2(f)));f && \mbox{$\mu_2(\mu_2(f))$ fixed point}\\
    &= ((\id_B\olessthan\mu_2(\mu_2(f)))\olessthan(\id_B\olessthan\mu_2(\mu_2(f)));\rho);f && \mbox{Lemma \ref{Lem:Product}(2)}\\
    &= (\id_B\olessthan\mu_2(\mu_2(f)));(\id_{B\times A}\olessthan\rho);f && \mbox{Lemma \ref{Lem:Maps}(1)}\\
    &\sqsubseteq  (\id_B\olessthan\mu_2(\mu_2(f)));(\id_{B\times A}\olessthan\rho);f;E
\end{xalignat*}
we obtain $\mu_2(\mu_2(f))\sqsubseteq\mu_2((\id_{B\times A}\olessthan\rho);f);E$ by fixed point induction. Now, we get
\begin{xalignat*}{2}
    \lefteqn{\mu_2((\id_{B\times A}\olessthan\rho);f)}\\
    &= (\id_B\olessthan\mu_2((\id_{B\times A}\olessthan\rho);f));(\id_{B\times A}\olessthan\rho);f && \mbox{fixed point}\\
    &= ((\id_B\olessthan\mu_2((\id_{B\times A}\olessthan\rho);f))\olessthan(\id_B\olessthan\mu_2((\id_{B\times A}\olessthan\rho);f));\rho);f && \mbox{Lemma \ref{Lem:Maps}(1)}\\
    &= ((\id_B\olessthan\mu_2((\id_{B\times A}\olessthan\rho);f))\olessthan\mu_2((\id_{B\times A}\olessthan\rho);f));f && \mbox{Lemma \ref{Lem:Product}(2)}\\
    &= (\id_B\olessthan\mu_2((\id_{B\times A}\olessthan\rho);f));((\id_B\olessthan\mu_2((\id_{B\times A}\olessthan\rho);f))\otimes\id_A);f && \mbox{sharpness}\\
    &\sqsubseteq (\id_B\olessthan\mu_2((\id_{B\times A}\olessthan\rho);f));((\id_B\olessthan\mu_2((\id_{B\times A}\olessthan\rho);f))\otimes\id_A);f;E
\end{xalignat*}
so that the principle of fixed point induction implies 
\begin{xalignat*}{2}
   \mu_2((\id_{B\times A}\olessthan\rho);f)
   &\sqsubseteq \mu_2(((\id\olessthan\mu_2((\id_{B\times A}\olessthan\rho);f))\otimes\id);f);E && \mbox{fixed point induction}\\
   &= (\id\olessthan\mu_2((\id_{B\times A}\olessthan\rho);f));\mu_2(f);E && \mbox{Left fusion rule}
\end{xalignat*}
This implies $\mu_2((\id_{B\times A}\olessthan\rho);f)\sqsubseteq\mu_2(\mu_2(f));E$ by fixed point induction. Lemma \ref{Lem:AntiSymm}
now shows the assertion.\qed
\end{proof}

Now we want to specialize the diagonal to the unary case, i.e., obtain the diagonal rule as an immediate translation of the set-theoretic version of \cite{FPC}.

\begin{corollary}[Diagonal rule (special case)]
Let $E:A\to A$ be a complete ordering, and $f:A\times A\to A$ a monotone map with respect to $E\otimes E$ and $E$. Then we have:
$$ \mu((\id_A\olessthan\id_A);f)=\mu(\mu_2(f)). $$
\end{corollary}

\begin{proof}
Consider the map $(\rho\otimes\id_A);f:(1\times A)\times A\to A$. Because of
\begin{xalignat*}{2}
	((\id_1\otimes E)\otimes E);(\rho\otimes\id_A);f
	&= ((\id_1\otimes E);\rho\otimes E);f && \mbox{sharpness}\\
	&= (\rho;E\otimes E);f && \mbox{Lemma \ref{Lem:Product}(2)}\\
	&= (\rho\otimes\id_A);(E\otimes E);f && \mbox{sharpness}\\
	&\sqsubseteq (\rho\otimes\id_A);f;E
\end{xalignat*}
this map is monotone and the diagonal rule implies
$$ \mu_2((\id_{1\times A}\olessthan\rho);(\rho\otimes\id_A);f)=\mu_2(\mu_2((\rho\otimes\id_A);f)). $$
Now, we conclude
\begin{xalignat*}{2}
  	\mu((\id_A\olessthan\id_A);f)
  	&= \mu_2(\rho;(\id_A\olessthan\id_A);f) && \mbox{Definition}\\
  	&= \mu_2((\rho\olessthan\rho);f) && \mbox{Lemma \ref{Lem:Maps}(1)}\\
  	&= \mu_2((\id_{1\times A}\olessthan\rho);(\rho\otimes\id_A);f) && \mbox{sharpness}\\
  	&= \mu_2(\mu_2((\rho\otimes\id_A);f)) && \mbox{see above}\\
  	&= \mu_2(\rho;\mu_2(f)) && \mbox{Left fusion rule}\\
  	&= \mu(\mu_2(f)). && \mbox{Definition}\tag*{$\Box$}
\end{xalignat*}
\end{proof}

The next rule is called rolling rule. It allows to modify the order of composition if fixed points are concerned. As before we present the rule in a more general, i.e., parameterized, version.

\begin{theorem}[Rolling rule]
Let $E:A\to A$ be a complete order, and $f,g:B\times A\to A$ be monotone maps with respect to $\id_B\otimes E$ and $E$. Then we have:
$$ \mu_2((\pi\olessthan f);g)=(\id_B\olessthan\mu_2((\pi\olessthan g);f));g. $$
\end{theorem}

\begin{proof}
First, we have
\begin{xalignat*}{2}
   \lefteqn{\mu_2((\pi\olessthan g);f)}\\
   &= (\id_B\olessthan\mu_2((\pi\olessthan g);f));(\pi\olessthan g);f && \mbox{$\mu_2((\pi\olessthan g);f)$ fixed point}\\
   &= [(\id_B\olessthan\mu_2((\pi\olessthan g);f));\pi\olessthan(\id_B\olessthan\mu_2((\pi\olessthan g);f));g];f && \mbox{Lemma \ref{Lem:Maps}(1)}\\
   &= [\id_B\olessthan(\id_B\olessthan\mu_2((\pi\olessthan g);f));g];f.
\end{xalignat*}
This implies
\begin{xalignat*}{2}
    \lefteqn{(\id_B\olessthan\mu_2((\pi\olessthan g);f));g}\\
    &= (\id_B\olessthan[\id_B\olessthan(\id_B\olessthan\mu_2((\pi\olessthan g);f));g];f);g && \mbox{see above}\\
    &= ([\id_B\olessthan(\id_B\olessthan\mu_2((\pi\olessthan g);f));g];\pi\olessthan[\id_B\olessthan(\id_B\olessthan\mu_2((\pi\olessthan g);f));g];f);g\\
    &= (\id_B\olessthan(\id_B\olessthan\mu_2((\pi\olessthan g);f));g);(\pi\olessthan f);g && \mbox{Lemma \ref{Lem:Maps}(1)}\\
    &\sqsubseteq (\id_B\olessthan(\id_B\olessthan\mu_2((\pi\olessthan g);f));g);(\pi\olessthan f);g;E
\end{xalignat*}
so that we conclude $(\id_B\olessthan\mu_2((\pi\olessthan g);f));g\sqsubseteq\mu_2((\pi\olessthan f);g);E$ by fixed point induction. Analogously,
we get $(\id_B\olessthan\mu_2((\pi\olessthan f);g));f\sqsubseteq\mu_2((\pi\olessthan g);f);E$. This implies
\begin{xalignat*}{2}
    \lefteqn{\mu_2((\pi\olessthan f);g)}\\
    &= (\id_B\olessthan\mu_2((\pi\olessthan f);g));(\pi\olessthan f);g && \mbox{$\mu_2((\pi\olessthan f);g)$ fixed point}\\
    &= [(\id_B\olessthan\mu_2((\pi\olessthan f);g));\pi\olessthan (\id_B\olessthan\mu_2((\pi\olessthan f);g));f];g && \mbox{\mbox{Lemma \ref{Lem:Maps}(1)}}\\
    &= [\id_B\olessthan (\id_B\olessthan\mu_2((\pi\olessthan f);g));f];g\\
    &\sqsubseteq (\id_B\olessthan\mu_2((\pi\olessthan g);f);E);g && \mbox{see above}\\
    &= (\id_B\olessthan\mu_2((\pi\olessthan g);f));(\id_B\otimes E);g && \mbox{sharpness}\\
    &= (\id_B\olessthan\mu_2((\pi\olessthan g);f));g;E && \mbox{$g$ monotone}
\end{xalignat*}
Lemma \ref{Lem:AntiSymm} now shows $\mu_2((\pi\olessthan f);g)=(\id_B\olessthan\mu_2((\pi\olessthan g);f));g$.\qed
\end{proof}

As in the case of the diagonal rule we now specialize the rolling to the unary case obtaining it as an immediate translation of the set-theoretic version of \cite{FPC}.

\begin{corollary}[Rolling rule (special case)]
Let $E:A\to A$ be a complete order, and $f,g:A\to A$ be monotone maps with respect to $E$. Then we have:
$$ \mu(f;g)=\mu(g;f);g. $$ 
\end{corollary}

\begin{proof}
We immediately compute
\begin{xalignat*}{2}
  \mu(f;g)
  &= \mu_2(\rho;f;g) && \mbox{definition $\mu$}\\
  &= \mu_2((\id_1\olessthan\rho;f);\rho;g)\\
  &= (\id_1\olessthan\mu_2((\pi\olessthan\rho;g);\rho;f));\rho;g && \mbox{Rolling rule}\\
  &= \mu_2((\pi\olessthan\rho;g);\rho;f);g\\
  &= \mu_2(\rho;g;f);g\\
  &= \mu(g;f);g. && \mbox{definition $\mu$}\tag*{$\Box$}
\end{xalignat*}
\end{proof}

Now we are ready to present the fusion rule.

\begin{theorem}[Fusion rule]
Let $E:A\to A$ be a complete order, $f,g,h:B\times A\to A$ be monotone maps so that $g$ is a lower adjoint.
If $(\pi\olessthan g);h=(\pi\olessthan f);g$, then we have:
$$ (\id_B\olessthan\mu_2(f));g=\mu_2(h). $$
\end{theorem}

\begin{proof}
First we have
\begin{xalignat*}{2}
    (\id_B\olessthan\mu_2(f));g
    &= (\id_B\olessthan(\id_B\olessthan\mu_2(f));f);g && \mbox{$\mu_2(f)$ fixed point}\\
    &=  ((\id_B\olessthan\mu_2(f));\pi\olessthan(\id_B\olessthan\mu_2(f));f);g && \mbox{Lemma \ref{Lem:Product}(2)}\\
    &=  (\id_B\olessthan\mu_2(f));(\pi\olessthan f);g && \mbox{Lemma \ref{Lem:Univ}(1)}\\
    &=  (\id_B\olessthan\mu_2(f));(\pi\olessthan g);h && \mbox{assumption}\\
    &=  ((\id_B\olessthan\mu_2(f));\pi\olessthan(\id_B\olessthan\mu_2(f));g);h && \mbox{Lemma \ref{Lem:Univ}(1)}\\
    &=  (\id_B\olessthan(\id_B\olessthan\mu_2(f));g);h && \mbox{Lemma \ref{Lem:Product}(2)}\\
    &\sqsubseteq (\id_B\olessthan(\id_B\olessthan\mu_2(f));g);h;E
\end{xalignat*}
so that we conclude $(\id_B\olessthan\mu_2(f));g\sqsubseteq\mu_2(h);E$ by fixed point induction. Now, let us denote by $g^\#$ the
upper adjoint of $g$. From Lemma \ref{Lem:Adjoints}(1) we obtain $(\pi\olessthan g^\#);(\pi\olessthan g)\sqsubseteq\id_B\otimes\trans{E}_A$. 
Applying Lemma \ref{Lem:Maps}(1) twice leads to 
$$ (\ast)~\id_{B\times A}=\trans{\id}_{B\times A}\sqsubseteq\trans{((\id_B\otimes\trans{E}_A);\trans{(\pi\olessthan g)};\trans{(\pi\olessthan g^\#)})}=(\pi\olessthan g^\#);(\pi\olessthan g);(\id_B\otimes E_A). $$
Now we have
\begin{xalignat*}{2}
    (\pi\olessthan h);g^\#
    &\sqsubseteq (\pi\olessthan g^\#);(\pi\olessthan g);(\id_B\otimes E_A);(\pi\olessthan h);g^\# && (\ast)\\
    &\sqsubseteq (\pi\olessthan g^\#);(\pi\olessthan g);(\pi\olessthan h);(\id_B\otimes E_A);g^\# && \mbox{Lemma \ref{Lem:Adjoints}(2)}\\
    &= (\pi\olessthan g^\#);((\pi\olessthan g);\pi\olessthan(\pi\olessthan g);h);(\id_B\otimes E_A);g^\# && \mbox{Lemma \ref{Lem:Univ}(1)}\\
    &= (\pi\olessthan g^\#);(\pi\olessthan(\pi\olessthan g);h);(\id_B\otimes E_A);g^\# && \mbox{Lemma \ref{Lem:Product}(2)}\\
    &= (\pi\olessthan g^\#);(\pi\olessthan(\pi\olessthan f);g);(\id_B\otimes E_A);g^\# && \mbox{assumption}\\ 
    &= (\pi\olessthan g^\#);((\pi\olessthan f);\pi\olessthan(\pi\olessthan f);g);(\id_B\otimes E_A);g^\# && \mbox{Lemma \ref{Lem:Product}(2)}\\
    &= (\pi\olessthan g^\#);(\pi\olessthan f);(\pi\olessthan g);(\id_B\otimes E_A);g^\# && \mbox{Lemma \ref{Lem:Univ}(1)}\\
    &= (\pi\olessthan g^\#);(\pi\olessthan f);(\pi\olessthan g);(\id_B\otimes E_A);(\pi\olessthan g^\#);\rho && \mbox{Lemma \ref{Lem:Product}(2)}\\
    &\sqsubseteq (\pi\olessthan g^\#);(\pi\olessthan f);(\id_B\otimes E_A);\rho && \mbox{Lemma \ref{Lem:AdjointAlt}}\\
    &= (\pi\olessthan g^\#);(\pi\olessthan f);\rho;E_A && \mbox{Lemma \ref{Lem:Product}(2)}\\
    &= (\pi\olessthan g^\#);f;E_A && \mbox{Lemma \ref{Lem:Product}(2)}
\end{xalignat*}
This implies
\begin{xalignat*}{2}
    (\id_B\olessthan\mu_2(h));g^\#
    &= (\id_B\olessthan(\id_B\olessthan\mu_2(h));h);g^\# && \mbox{$\mu_2(h)$ fixed point}\\
    &= ((\id_B\olessthan\mu_2(h));\pi\olessthan(\id_B\olessthan\mu_2(h));h);g^\# && \mbox{Lemma \ref{Lem:Product}(2)}\\
    &= (\id_B\olessthan\mu_2(h));(\pi\olessthan h);g^\# && \mbox{Lemma \ref{Lem:Univ}(1)}\\
    &\sqsubseteq (\id_B\olessthan\mu_2(h));(\pi\olessthan g^\#);f;E_A && \mbox{see above}\\
    &= ((\id_B\olessthan\mu_2(h));\pi\olessthan(\id_B\olessthan\mu_2(h));g^\#);f;E_A && \mbox{Lemma \ref{Lem:Univ}(1)}\\
    &= (\id_B\olessthan(\id_B\olessthan\mu_2(h));g^\#);f;E_A && \mbox{Lemma \ref{Lem:Product}(2)}
\end{xalignat*}
so that we conclude $(\id_B\olessthan\mu_2(h));g^\#\sqsubseteq\mu_2(f);E_A$ by fixed point induction. Now we obtain
\begin{xalignat*}{2}
    \mu_2(h)
    &= (\id_B\olessthan\mu_2(h));\rho && \mbox{Lemma \ref{Lem:Product}(2)}\\
    &\sqsubseteq (\id_B\olessthan\mu_2(h));(\pi\olessthan g^\#);(\pi\olessthan g);(\id_B\otimes E_A);\rho && (\ast)\\
    &= ((\id_B\olessthan\mu_2(h));\pi\olessthan(\id_B\olessthan\mu_2(h));g^\#);(\pi\olessthan g);(\id_B\otimes E_A);\rho && \mbox{Lemma \ref{Lem:Univ}(1)}\\
    &= (\id_B\olessthan(\id_B\olessthan\mu_2(h));g^\#);(\pi\olessthan g);(\id_B\otimes E_A);\rho && \mbox{Lemma \ref{Lem:Product}(2)}\\
    &\sqsubseteq (\id_B\olessthan\mu_2(f);E_A);(\pi\olessthan g);(\id_B\otimes E_A);\rho && \mbox{see above}\\
    &= (\id_B\olessthan\mu_2(f));(\id_B\otimes E_A);(\pi\olessthan g);(\id_B\otimes E_A);\rho && \mbox{sharpness}\\
    &\sqsubseteq (\id_B\olessthan\mu_2(f));(\pi\olessthan g);(\id_B\otimes E_A);(\id_B\otimes E_A);\rho && \mbox{Lemma \ref{Lem:Adjoints}(2)}\\
    &\sqsubseteq (\id_B\olessthan\mu_2(f));(\pi\olessthan g);(\id_B\otimes E_A);\rho\\
    &= (\id_B\olessthan\mu_2(f));(\pi\olessthan g);\rho;E_A && \mbox{Lemma \ref{Lem:Product}(2)}\\
    &= (\id_B\olessthan\mu_2(f));g;E_A && \mbox{Lemma \ref{Lem:Product}(2)}
\end{xalignat*}
Lemma \ref{Lem:AntiSymm} now shows $(\id_B\olessthan\mu_2(f));g=\mu_2(h)$.\qed
\end{proof}

As for the previous rules we want present the fusion rule for unary maps as a special case.

\begin{corollary}[Fusion rule (special case)]
Let $E:A\to A$ be a complete order, $f,g,h:A\to A$ be monotone maps so that $g$ is a lower adjoint.
If $g;h=f;g$, then we have:
$$ \mu(f);g=\mu(h). $$
\end{corollary}

\begin{proof}
It is immediate that $\rho;g:1\times A\to A$ is also a lower adjoint with upper adjoint $\rho;g^\#$. Furthermore,
we have
$$ (\pi\olessthan\rho;f);\rho;g=\rho;g;f=\rho;g;h= (\pi\olessthan\rho;g);\rho;h $$
so that the maps $\rho;f, \rho;g, \rho;h:1\times A\to A$ satisfy the assmptions of the fusion rule. We obtain
\begin{xalignat*}{2}
	\mu(f);g
	&= \mu_2(\rho;f);g && \mbox{Definition $\mu(f)$}\\
	&= (\id_B\olessthan\mu_2(\rho;f));\rho;g && \mbox{Lemma \ref{Lem:Product}(2)}\\
	&= \mu_2(\rho;h) && \mbox{fusion rule}\\
	&= \mu(h). && \mbox{Definition $\mu(h)$}\tag*{$\Box$}
\end{xalignat*}
\end{proof}

The final rule is called exchange rule. Under the given assumptions this rule allows to exchange a part of the map when computing its least fixed point.

\begin{theorem}[Exchange rule]
Let $E:A\to A$ be a complete order, $f,g,h:B\times A\to A$ be monotone maps so that $f$ and $g$ are a lower adjoint.
If $(\pi\olessthan g);(\pi\olessthan h);f=(\pi\olessthan f);(\pi\olessthan h);g$, then we have:
$$ \mu_2((\pi\olessthan f);h)=\mu((\pi\olessthan g);h). $$
\end{theorem}

\begin{proof}
First of all, we have
\begin{xalignat*}{2}
    \lefteqn{\mu_2((\pi\olessthan f);h)}\\
    &= (\id_B\olessthan\mu_2((\pi\olessthan h);f));h && \mbox{Rolling rule}\\
    &= (\id_B\olessthan(\id_B\olessthan\mu_2((\pi\olessthan f);h));g);h  && \mbox{Fusion rule}\\
    &= ((\id_B\olessthan\mu_2((\pi\olessthan f);h));\pi\olessthan(\id_B\olessthan\mu_2((\pi\olessthan f);h));g);h  && \mbox{Lemma \ref{Lem:Product}(2)}\\
    &= (\id_B\olessthan\mu_2((\pi\olessthan f);h));(\pi\olessthan g);h  && \mbox{Lemma \ref{Lem:Univ}(1)}\\
    &\sqsubseteq (\id_B\olessthan\mu_2((\pi\olessthan f);h));(\pi\olessthan g);h;E
\end{xalignat*}
so that we conclude $\mu_2((\pi\olessthan f);h)\sqsubseteq\mu_2((\pi\olessthan g);h);E$ by fixed point induction. Analogously,
we obtain $\mu_2((\pi\olessthan g);h)\sqsubseteq\mu_2((\pi\olessthan f);h);E$. Finally, Lemma \ref{Lem:AntiSymm} now shows 
$\mu_2((\pi\olessthan f);h)=\mu_2((\pi\olessthan g);h)$.\qed
\end{proof}

Finally, we obtain the following special case of the exchange rule for unary maps.

\begin{corollary}[Exchange rule (special case)]
Let $E:A\to A$ be a complete order, $f,g,h:A\to A$ be monotone maps so that $f$ and $g$ are a lower adjoint.
If $g;h;f=f;h;g$, then we have:
$$ \mu(f;h)=\mu(g;h). $$
\end{corollary}

\begin{proof}
It is immediate that $\rho;f:1\times A\to A$ and $\rho;g:1\times A\to A$ are also a lower adjoint with upper adjoint $\rho;f^\#$ and $\rho;g^\#$, respectively. Furthermore,
we have
\begin{xalignat*}{2}
	(\pi\olessthan\rho;g);(\pi\olessthan\rho;h);\rho;f
	&= (\pi\olessthan\rho;g);\rho;h;f\\
	&= \rho;g;h;f\\
	&= \rho;f;h;g && \mbox{assumption}\\
	&= (\pi\olessthan\rho;f);\rho;h;g\\
	&= (\pi\olessthan\rho;f);(\pi\olessthan\rho;h);g
\end{xalignat*}
so that the maps $\rho;f, \rho;g, \rho;h:1\times A\to A$ satisfy the assumptions of the exchange rule. We obtain
\begin{xalignat*}{2}
	\mu(f;h)
	&= \mu_2(\rho;f;h) && \mbox{Definition $\mu(f;h)$}\\
	&= \mu_2((\pi\olessthan\rho;f);\rho;h) && \mbox{Lemma \ref{Lem:Product}(2)}\\
	&= \mu_2((\pi\olessthan\rho;g);\rho;h) && \mbox{Exchange rule}\\
	&= \mu_2(\rho;g;h) && \mbox{Lemma \ref{Lem:Product}(2)}\\
	&= \mu(g;h). && \mbox{Definition $\mu(g;h)$}\tag*{$\Box$}
\end{xalignat*}
\end{proof}

\section{Reflexive and Transitive Closure}

In this section we want to apply the theory developed so far and show that reflexive transitive closure $R^\ast$ exists for every relation $R:A\to A$. In order to do so one usually verifies that $R^\ast$ is the least fixed point of the operation $C(X)=F_l(\id_A,R,X)=\id_A\sqcup X;R$ where $F_l(Q,R,X):=Q\sqcup X;R$. In order to obtain in internal version of $F_l$ we use the abbreviation $p:=(\point{Q}\olessthan\point{R})\olessthan\point{X}$ so that $p;\pi;\pi=\point{Q}$ and $p;\pi;\rho=\point{R}$ $p;\rho=\point{X}$ follows, and compute
\begin{xalignat*}{2}
	\point{F_l(Q,R,X)}
	&= (\point{Q}\olessthan\point{X;R});\join && \mbox{Lemma \ref{Lem:PointOps}(1)}\\	
	&= (\point{Q}\olessthan(\point{X}\olessthan{R});\Comp);\join && \mbox{Lemma \ref{Lem:PointOps}(5)}\\	
	&= (p;\pi;\pi\olessthan(p;\rho\olessthan p;\pi;\rho);\Comp);\join && \mbox{see above}\\	
	&= (p;\pi;\pi\olessthan p;(\rho\olessthan\pi;\rho);\Comp);\join && \mbox{Lemma \ref{Lem:Univ}(1)}\\	
	&= p;(\pi;\pi\olessthan(\rho\olessthan\pi;\rho);\Comp);\join && \mbox{Lemma \ref{Lem:Univ}(1)}\\	
	&= p;(\pi;\pi\olessthan(\pi;\rho\olessthan\rho);\swap;\Comp);\join && \mbox{Lemma \ref{Lem:SwapETC}(6)}\\
	&= p;(\pi;\pi\olessthan(\rho\otimes\id);\swap;\Comp);\join.
\end{xalignat*}
The relation $(\pi;\pi\olessthan(\rho\otimes\id);\swap;\Comp);\join$ now serves as an internal representation of $F_l$. For convenience we further compute
\begin{xalignat*}{2}
	\lefteqn{(\pi;\pi\olessthan(\rho\otimes\id);\swap;\Comp);\join}\\
	&= \Lambda((\pi;\pi\olessthan(\rho\otimes\id);\swap;\Comp);(\pi;\trans{\epsi}\sqcup\rho;\trans{\epsi}))~~~~~~~~~~~~~~~~~~~~~ && \mbox{Lemma \ref{Lem:SyqEpsProps}(3)}\\
	&= \Lambda((\pi;\pi\olessthan(\rho\otimes\id);\swap;\Comp);\pi;\trans{\epsi}\sqcup(\pi;\pi\olessthan(\rho\otimes\id);\swap;\Comp);\rho;\trans{\epsi})\nocomments\\
	&= \Lambda(\pi;\pi;\trans{\epsi}\sqcup(\rho\otimes\id);\swap;\Comp;\trans{\epsi}) && \mbox{Lemma \ref{Lem:Product}(2)}\\
	&= \Lambda(\pi;\pi;\trans{\epsi}\sqcup(\rho\otimes\id);\swap;(\trans{\epsi}\otimes\trans{\epsi});\comp) && \mbox{Lemma \ref{Lem:SyqEpsProps}(2)}\\
	&= \Lambda(\pi;\pi;\trans{\epsi}\sqcup(\rho\otimes\id);(\trans{\epsi}\otimes\trans{\epsi});\swap;\comp) && \mbox{Lemma \ref{Lem:SwapETC}(6)}\\	
	&= \Lambda(\pi;\pi;\trans{\epsi}\sqcup(\rho;\trans{\epsi}\otimes\trans{\epsi});\swap;\comp). && \mbox{sharpness}
\end{xalignat*}

In the following we will write $A^n$ with $n\geq 1$ for the (left-sided) iterated relational product of $A$ with itself, i.e., $A^1=A$ and $A^{n+1}:=A^n\times A$. 
For example, we have $A^3=(A\times A)\times A$. Furthermore we will use the abbreviations $\id_n:= \id_{{\mathcal P}(A\times A)^n}$ and $\Top_n:= \Top_{{\mathcal P}(A\times A)^n1}$.

In the proof of the fact that the least fixed point of $C(X)$ is the reflexive, transitive closure of $R$ (Theorem \ref{Th:Trans}) one has to show that it is also the least fixed point of $D(X)=F_r(\id_A,R,X):=\id_A\sqcup R;X$ where $F_r(Q,R,X):=Q\sqcup R;X$, i.e., that the least fixed points of $C$ and $D$ are equal. Therefore, we perform a similar computation to $F_r(Q,R,X)$ and then define two relations $T_l,T_r:{\mathcal P}(A\times A)^3\to A\times A$ and four maps $\tau_l,\tau_r:{\mathcal P}(A\times A)^3\to{\mathcal P}(A\times A)$ and $\sigma_l,\sigma_r:{\mathcal P}(A\times A)^2\to{\mathcal P}(A\times A)$ as follows:
\begin{xalignat*}{2}
	T_l &:= \pi;\pi;\trans{\epsi}\sqcup(\rho;\trans{\epsi}\otimes\trans{\epsi});\swap;\comp,\\
	T_r &:= \pi;\pi;\trans{\epsi}\sqcup(\rho;\trans{\epsi}\otimes\trans{\epsi});\comp,\\
	\tau_l &= \Lambda(T_l),\\
	\tau_r &= \Lambda(T_r),\\
	\sigma_l &:= ((\Top_1;\CI_A\olessthan\id_1)\otimes\id_1);\tau_l,\\
	\sigma_r &:= ((\Top_1;\CI_A\olessthan\id_1)\otimes\id_1);\tau_r.
\end{xalignat*}
According to the computations above $\tau_l,\tau_r$ are internal versions of the external operations $F_l,F_r$, respectively. Similarly, $\sigma_l,\sigma_r$ are internal versions of the external operations $G_l,G_r:\kat{R}[A,A]\times\kat{R}[A,A]\to\kat{R}[A,A]$ defined by $G_l(R,X):=F_l(\id_A,R,X)=\id_A\sqcup X;R$ and $G_r(R,X):=F_r(\id_A,R,X)=\id_A\sqcup R;X$, respectively.

We will now use the internal maps $\tau_l,\tau_r$ and $\sigma_l,\sigma_r$ in order to obtain this result using the internal fixed point theorem. We start with the following lemma.

\begin{lemma}\label{Lem:tauMono}
\begin{enumerate}
	\item $\tau_l,\tau_r$ are monotone with respect to $(\Omega\otimes\Omega)\otimes\Omega$ and $\Omega$.
	\item $\sigma_l,\sigma_r$ are monotone with respect to $\Omega\otimes\Omega$ and $\Omega$.
	\item $(\Top_1;\CI_A\olessthan\id_1);\mu_2(\tau_l)=\mu_2(\sigma_l)$.
	\item $(\Top_1;\CI_A\olessthan\id_1);\mu_2(\tau_r)=\mu_2(\sigma_r)$.
	\item $\sigma_l=\Lambda(\Top_2;\vect{\id_A}\sqcup(\trans{\epsi}\otimes\trans{\epsi});\swap;\comp)$.
	\item $\sigma_r=\Lambda(\Top_2;\vect{\id_A}\sqcup(\trans{\epsi}\otimes\trans{\epsi});\comp)$.
\end{enumerate}
\end{lemma}

\begin{proof}
\begin{enumerate}
	\item This is an easy consequence of Lemma \ref{Lem:InternMono}.
	\item This follows immediately from (1).
	\item This follows immediately from the left fusion rule.
	\item Similar to (3).
	\item First of all we compute the following two properties:
	    \begin{xalignat*}{2}
			((\Top_1;\CI_A\olessthan\id_1)\otimes\id_1);\pi;\pi;\trans{\epsi}
			&= \pi;(\Top_1;\CI_A\olessthan\id_1);\pi;\trans{\epsi} && \mbox{Lemma \ref{Lem:Product}(2)}\\
			&= \pi;\Top_1;\CI_A;\trans{\epsi} && \mbox{Lemma \ref{Lem:Product}(2)}\\
			&= \pi;\Top_1;\vect{\id_A} && \mbox{Lemma \ref{Lem:SyqEpsProps}(2)}\\
			&= \Top_2;\vect{\id_A}, && \mbox{$\pi$ total}\\
			((\Top_1;\CI_A\olessthan\id_1)\otimes\id_1);(\rho;\trans{\epsi}\otimes\trans{\epsi})
			&= ((\Top_1;\CI_A\olessthan\id_1);\rho;\trans{\epsi}\otimes\trans{\epsi})\\
			&= \trans{\epsi}\otimes\trans{\epsi}.
		\end{xalignat*}
		This immediately implies 
		$$ ((\Top_1;\CI_A\olessthan\id_1)\otimes\id_1);T_l=\Top_2;\vect{\id_A}\sqcup(\trans{\epsi}\otimes\trans{\epsi});\swap;\comp. $$
		We conclude
		\begin{xalignat*}{2}
			\sigma_l
			&=  ((\Top_1;\CI_A\olessthan\id_1)\otimes\id_1);\tau_l\\
     		&=  \Lambda(((\Top_1;\CI_A\olessthan\id_1)\otimes\id_1);T_l) && \mbox{Lemma \ref{Lem:SyqEpsProps}(3)}\\
			&= \Lambda(\Top_2;\vect{\id_A}\sqcup(\trans{\epsi}\otimes\trans{\epsi});\swap;\comp). && \mbox{see above}
		\end{xalignat*}
	\item Similar to (5).\qed
\end{enumerate}
\end{proof}

The following lemma shows certain properties of the maps $\tau_l,\tau_r$ and $\sigma_l,\sigma_r$ and their least fixed points. In particular, Property (9) shows that the least fixed points of $\sigma_l$ and $\sigma_r$ are the same. Anticipating the existence of $R^\ast$ as the least fixed point of the external operation $G_l$ resp.\ $G_r$, we want to phrase the remaining properties of the lemma in terms $R^\ast$. Property (1) and (2) specialized to $\sigma_l$ resp.\ $\sigma_r$ show that $\id_A$ and $R$ are included in $R^\ast$. For Property (3) we fix $R=\id_A$ and obtain $\id_A^\ast=\id_A$. Property (4) shows $Q;R^\ast=\mu(F_l(Q,R,X))$ (resp.\ $R^\ast;Q=\mu(F_r(Q,R,X))$). In (5) we verify that $(Q\sqcup R)^\ast=R^\ast;(Q;R^\ast)^\ast$ (resp.\ $(Q\sqcup R)^\ast=(R^\ast;Q)^\ast;R^\ast$). $(R^\ast)^\ast=R^\ast$ is shown in (6). In (7) we verify the transitivity of $R^\ast$. Property (8) relates the fixed points of $\sigma_l$ and $\sigma_r$, and (9) verifies that these fixed points are indeed the same. Finally, (10) shows $R;R^\ast=R^\ast;R$.

\begin{lemma}\label{Lem:tauProps}
The maps $\tau_l,\tau_r$ and $\sigma_l,\sigma_r$ satisfy the following properties:
\begin{enumerate}
	\item $\mu_2(\tau_l)\sqsubseteq\pi;\Omega$ and $\mu_2(\tau_r)\sqsubseteq\pi;\Omega$. Furthermore, 
			$\mu_2(\sigma_l)\sqsubseteq\Top_1;\CI_A;\Omega$ and $\mu_2(\sigma_r)\sqsubseteq\Top_1;\CI_A;\Omega$.
	\item $\mu_2(\tau_l)\sqsubseteq\Comp;\Omega$ and $\mu_2(\tau_r)\sqsubseteq\swap;\Comp;\Omega$. Furthermore, 
			$\mu_2(\sigma_l)\sqsubseteq\Omega$ and $\mu_2(\sigma_r)\sqsubseteq\Omega$.
	\item $(\id_1\olessthan\Top_1;\CI_A);\mu_2(\tau_l)=\id_1$ and $(\id_1\olessthan\Top_1;\CI_A);\mu_2(\tau_r)=\id_1$.  Furthermore, we have
			$\CI_A;\mu_2(\sigma_l)=\CI_A$ and $\CI_A;\mu_2(\sigma_r)=\CI_A$.
	\item $(\id_1\otimes\mu_2(\sigma_l));\Comp=\mu_2(\tau_l)$ and $(\id_1\otimes\mu_2(\sigma_r));\swap;\Comp=\mu_2(\tau_r)$.
	\item $\join;\mu_2(\sigma_l)=(\id_1\otimes\mu_2(\sigma_l));(\rho\olessthan\Comp;\mu_2(\sigma_l));\Comp$ and\\ $\join;\mu_2(\sigma_r)=(\id_1\otimes\mu_2(\sigma_r));(\swap;\Comp;\mu_2(\sigma_r)\olessthan\rho);\Comp$
	\item $\mu_2(\sigma_l);\mu_2(\sigma_l)=\mu_2(\sigma_l)$ and $\mu_2(\sigma_r);\mu_2(\sigma_r)=\mu_2(\sigma_r)$.
	\item $(\mu_2(\sigma_l)\olessthan\mu_2(\sigma_l));\Comp=\mu_2(\sigma_l)$ and $(\mu_2(\sigma_r)\olessthan\mu_2(\sigma_r));\Comp=\mu_2(\sigma_r)$.
	\item $(\pi\olessthan\swap;\Comp;\mu_2(\sigma_l));\Comp=(\Comp;\mu_2(\sigma_r)\olessthan\pi);\Comp$.
	\item $\mu_2(\sigma_l)=\mu_2(\sigma_r)$.
	\item $(\mu_2(\sigma_l)\olessthan\id_1);\Comp=(\id_1\olessthan\mu_2(\sigma_l));\Comp$.
\end{enumerate}
\end{lemma}

\begin{proof}
\begin{enumerate}
	\item We compute
		\begin{xalignat*}{2}
			\mu_2(\tau_l)
			&= (\id_2\olessthan\mu_2(\tau_l));\tau_l && \mbox{$\mu_2(\tau_l)$ fixed point}\\
			&\sqsubseteq (\id_2\olessthan\mu_2(\tau_l));\Lambda(\pi;\pi;\trans{\epsi});\Omega && \mbox{Lemma \ref{Lem:RelInclusion}(5)}\\
			&= (\id_2\olessthan\mu_2(\tau_l));\pi;\pi;\Lambda(\trans{\epsi});\Omega && \mbox{Lemma \ref{Lem:SyqEpsProps}(3)}\\
			&= (\id_2\olessthan\mu_2(\tau_l));\pi;\pi;\Omega\\
			&= \pi;\Omega. && \mbox{Lemma \ref{Lem:Product}(2)}
	   	\end{xalignat*}
	   	Furthermore, we have
	   	\begin{xalignat*}{2}
			\mu_2(\sigma_l)
			&= (\Top_1;\CI_A\olessthan\id_1);\mu_2(\tau_l) && \mbox{Lemma \ref{Lem:tauMono}(3)}\\
			&\sqsubseteq (\Top_1;\CI_A\olessthan\id_1);\pi;\Omega && \mbox{see above}\\
			&= \Top_1;\CI_A;\Omega. && \mbox{Lemma \ref{Lem:Product}(2)}
		\end{xalignat*}
	   	The assertions for $\tau_r$ and $\sigma_r$ are shown analogously.
	\item We obtain
		\begin{xalignat*}{2}
			\mu_2(\tau_l)
			&= (\id_2\olessthan\mu_2(\tau_l));\tau_l && \mbox{$\mu_2(\tau)$ fixed point}\\
			&\sqsubseteq (\id_2\olessthan\mu_2(\tau_l));\Lambda((\rho;\trans{\epsi}\otimes\trans{\epsi});\swap;\comp);\Omega && \mbox{Lemma \ref{Lem:RelInclusion}(5)}\\
			&\sqsubseteq (\id_2\olessthan\pi;\Omega);\Lambda((\rho;\trans{\epsi}\otimes\trans{\epsi});\swap;\comp);\Omega && \mbox{by (1)}\\
			&= (\id_2\olessthan\pi;\Omega);\Lambda((\rho\otimes\id_1);(\trans{\epsi}\otimes\trans{\epsi});\swap;\comp);\Omega && \mbox{sharpness}\\
			&= (\id_2\olessthan\pi;\Omega);\Lambda((\rho\otimes\id_1);\swap;(\trans{\epsi}\otimes\trans{\epsi});\comp);\Omega && \mbox{Lemma \ref{Lem:SwapETC}(6)}\\			
			&= (\id_2\olessthan\pi;\Omega);(\rho\otimes\id_1);\swap;\Lambda((\trans{\epsi}\otimes\trans{\epsi});\comp);\Omega && \mbox{Lemma \ref{Lem:SyqEpsProps}(3)}\\
			&= (\rho\olessthan\pi;\Omega);\swap;\Comp;\Omega && \mbox{sharpness}\\
			&= (\rho\olessthan\pi);(\id_1\otimes\Omega);\swap;\Comp;\Omega && \mbox{sharpness}\\
			&= \swap;\swap;(\Omega\otimes\id_1);\Comp;\Omega && \mbox{Lemma \ref{Lem:SwapETC}(6)}\\
			&= (\Omega\otimes\id_1);\Comp;\Omega && \mbox{Lemma \ref{Lem:SwapETC}(5)}\\
			&\sqsubseteq \Comp;\Omega;\Omega &&\mbox{Lemma \ref{Lem:InternMono}(2)}\\
			&\sqsubseteq \Comp;\Omega.
	   	\end{xalignat*}
	   	Furthermore, we have
	   	\begin{xalignat*}{2}
			\mu_2(\sigma_l)
			&= (\Top_1;\CI_A\olessthan\id_1);\mu_2(\tau_l) && \mbox{Lemma \ref{Lem:tauMono}(3)}\\
			&\sqsubseteq (\Top_1;\CI_A\olessthan\id_1);\Comp;\Omega && \mbox{see above}\\
			&= \Omega. && \mbox{Lemma \ref{Lem:InternalCatProps}(2)}		
		\end{xalignat*}
	   	The assertions for $\tau_r$ and $\sigma_r$ are shown analogously.
	\item We want to show the first assertion by using Lemma \ref{Lem:AntiSymm}. The one inlcusion can be obtained from
		\begin{xalignat*}{2}
			\lefteqn{(\id_1\olessthan\Top_1;\CI_A);\mu_2(\tau_l)}\\
			&\sqsubseteq (\id_1\olessthan\Top_1;\CI_A);\pi;\Omega && \mbox{by (1)}\\
			&= \Omega. && \mbox{Lemma \ref{Lem:Product}(2)}
	   	\end{xalignat*}
	   	It remains to show the inclusion $\id_1\sqsubseteq(\id_1\olessthan\Top_1;\CI_A);\mu_2(\tau_l);\Omega$.
	   	Because we have $(\id_1\olessthan\Top_1;\CI_A);\mu_2(\tau_l)=\mu_2(((\id_1\olessthan\Top_1;\CI_A)\otimes\id_1);\tau_l)$ by the left fusion rule this
	   	is implied by the inclusion $\id_1\sqsubseteq(\id_1\olessthan\id_1);((\id_1\olessthan\Top_1;\CI_A)\otimes\id_1);\tau_l;\Omega$ using
	   	fixed point induction for the monotone map $((\id_1\olessthan\Top_1;\CI_A)\otimes\id_1);\tau_l$. In order to show the latter inclusion we start by computing
	   	\begin{xalignat*}{2}
	   		((\id_1\olessthan\Top_1;\CI_A)\olessthan\id_1);\pi;\pi;\trans{\epsi}
	   		&= (\id_1\olessthan\Top_1;\CI_A);\pi;\trans{\epsi} && \mbox{Lemma \ref{Lem:Product}(2)}\\	
	   		&= \trans{\epsi}, && \mbox{Lemma \ref{Lem:Product}(2)}\\
	   		((\id_1\olessthan\Top_1;\CI_A)\olessthan\id_1);(\rho;\trans{\epsi}\otimes\trans{\epsi})
	   		&= (\id_1\olessthan\Top_1;\CI_A);\rho;\trans{\epsi}\olessthan\trans{\epsi} && \mbox{sharpness}\\
	   		&= \Top_1;\CI_A;\trans{\epsi}\olessthan\trans{\epsi} && \mbox{Lemma \ref{Lem:Product}(2)}\\
	   		&= \Top_1;\vect{\id_A}\olessthan\trans{\epsi} && \mbox{Lemma \ref{Lem:SyqEpsProps}(2)}\\
	   		&= \trans{\epsi};(\Top_1;\vect{\id_A}\olessthan\id_1). && \mbox{Lemma \ref{Lem:Basics}(2)}
	   	\end{xalignat*}
	   	Combining the two results above we conclude 
	   	\begin{xalignat*}{2}
			\lefteqn{(\id_1\olessthan\id_1);((\id_1\olessthan\Top_1;\CI_A)\otimes\id_1);\tau_l;\trans{\epsi}}\\
			&= ((\id_1\olessthan\Top_1;\CI_A)\olessthan\id_1);\tau_l;\trans{\epsi} && \mbox{sharpness}\\
			&= ((\id_1\olessthan\Top_1;\CI_A)\olessthan\id_1);T_l && \mbox{Lemma \ref{Lem:SyqEpsProps}(2)}\\
     		&= \trans{\epsi}\sqcup\trans{\epsi};(\Top_1;\vect{\id_A}\olessthan\id_1);\swap;\comp && \mbox{see above}\\
     		&= \trans{\epsi}\sqcup\trans{\epsi};(\id_1\olessthan\Top_1;\vect{\id_A});\comp && \mbox{Lemma \ref{Lem:SwapETC}(6)}\\
     		&= \trans{\epsi}. && \mbox{Lemma \ref{Lem:InternalCatProps}(3)}
	   	\end{xalignat*}
	   	From this we get $(\id_1\olessthan\id_1);((\id_1\olessthan\Top_1;\CI_A)\otimes\id_1);\tau_l\sqsubseteq\trans{\Omega}$. Now, using Lemma \ref{Lem:Maps}(1) we obtain
	   	$\id_1\sqsubseteq\trans{\Omega};\trans{((\id_1\olessthan\id_1);((\id_1\olessthan\Top_1;\CI_A)\otimes\id_1);\tau_l)}$, and, hence,
	   	$\id_1=\trans{\id}_1\sqsubseteq(\id_1\olessthan\id_1);((\id_1\olessthan\Top_1;\CI_A)\otimes\id_1);\tau_l;\Omega$. 
	   	The second assertion follows from
	   	\begin{xalignat*}{2}
			\lefteqn{\CI_A;\mu_2(\sigma_l)}\\
			&= \CI_A;(\Top_1;\CI_A\olessthan\id_1);\mu_2(\tau_l) && \mbox{Lemma \ref{Lem:tauMono}(3)}\\
			&= (\Top_{11};\CI_A\olessthan\CI_A);\mu_2(\tau_l) && \mbox{Lemma \ref{Lem:Univ}(1)}\\			
			&= (\CI_A\olessthan\Top_{11};\CI_A);\mu_2(\tau_l) && \Top_{11}=\id_1\\
			&= \CI_A;(\id_1\olessthan \Top_1;\CI_A);\mu_2(\tau_l) && \mbox{Lemma \ref{Lem:Basics}(2)}\\
			&= \CI_A. && \mbox{first assertion}
	   	\end{xalignat*}
	   	The assertions for $\tau_r$ and $\sigma_r$ are shown analogously.
	\item First of all, we have
		\begin{xalignat*}{2}
			\id_1\otimes\mu_2(\sigma_l)
			&= \pi\olessthan\rho;\mu_2(\sigma_l)\\
			&= \pi\olessthan\mu_2((\rho\otimes\id_1);\sigma_l) && \mbox{Left fusion rule}\\
			&= (\id_2\olessthan\mu_2((\rho\otimes\id_1);\sigma_l));(\pi\otimes\id), && \mbox{sharpness}\\
			(\pi\otimes\id);\Comp
			&= \Lambda((\pi\otimes\id);(\trans{\epsi}\otimes\trans{\epsi});\comp) && \mbox{Lemma \ref{Lem:SyqEpsProps}(3)}\\
			&= \Lambda((\pi;\trans{\epsi}\otimes\trans{\epsi});\comp), && \mbox{sharpness}
		\end{xalignat*}
		so that $(\id_1\otimes\mu_2(\sigma_l));\Comp=(\id_2\olessthan\mu_2((\rho\otimes\id_1);\sigma_l));\Lambda((\pi;\trans{\epsi}\otimes\trans{\epsi});\comp)$ follows.
	   	In order to apply the right fusion rule with 
		$$ f=(\rho\otimes\id_1);\sigma_l,~~~g=(\pi\otimes\id);\Comp,~~~\mbox{and}~~~h=\tau_l $$ 
	   	we need to show that $g$ is a lower adjoint and that $(\pi\olessthan f);g=(\pi\olessthan g);h$. For the first property it is sufficient by Lemma \ref{Lem:BinAdjointComp} that 
	   	$\Comp$ is a lower adjoint, which was shown in Lemma \ref{Lem:CompResAdj}(2). For the second property we first have
	   	\begin{xalignat*}{2}
	   		f 
	   		&= (\rho\otimes\id_1);\sigma_l\\
	   		&= (\rho\otimes\id_1);\Lambda(\Top_2;\vect{\id_A}\sqcup(\trans{\epsi}\otimes\trans{\epsi});\swap;\comp) && \mbox{Lemma \ref{Lem:tauMono}(4)}\\
	   		&= \Lambda((\rho\otimes\id_1);(\Top_2;\vect{\id_A}\sqcup(\trans{\epsi}\otimes\trans{\epsi});\swap;\comp)) && \mbox{Lemma \ref{Lem:SyqEpsProps}(3)}\\
	   		&= \Lambda(\Top_3;\vect{\id_A}\sqcup(\rho\otimes\id_1);(\trans{\epsi}\otimes\trans{\epsi});\swap;\comp) && \mbox{$(\rho\otimes\id_1)$ total}\\
      		&= \Lambda(\Top_3;\vect{\id_A}\sqcup(\rho;\trans{\epsi}\otimes\trans{\epsi});\swap;\comp) && \mbox{sharpness}	   		
	   	\end{xalignat*}
	   	Furthermore, from the two computations
	   	\begin{xalignat*}{2}
			\lefteqn{(\pi;\pi;\trans{\epsi}\olessthan\Top_3;\vect{\id_A});\comp}\\
			&= \pi;\pi;\trans{\epsi};(\id_{A\times A}\olessthan\Top_{A\times A1};\vect{\id_A});\comp && \mbox{Lemma \ref{Lem:Basics}(2)}\\
			&= \pi;\pi;\trans{\epsi}, && \mbox{Lemma \ref{Lem:InternalCatProps}(3)}\\
			&= (\pi\olessthan g);\pi;\pi;\trans{\epsi}, && \mbox{Lemma \ref{Lem:Product}(2)}\\
			\lefteqn{(\pi;\pi;\trans{\epsi}\olessthan(\rho;\trans{\epsi}\otimes\trans{\epsi});\swap;\comp);\comp}\\
			&= (\pi;\pi;\trans{\epsi}\olessthan(\rho;\trans{\epsi}\otimes\trans{\epsi});\swap);(\id_{A\times A}\otimes\comp);\comp && \mbox{sharpness}\\
			&= (\pi;\pi;\trans{\epsi}\olessthan(\pi;\rho;\trans{\epsi}\olessthan\rho;\trans{\epsi});\swap);(\id_{A\times A}\otimes\comp);\comp\\ 
			&= (\pi;\pi;\trans{\epsi}\olessthan(\rho;\trans{\epsi}\olessthan\pi;\rho;\trans{\epsi}));(\id_{A\times A}\otimes\comp);\comp && \mbox{Lemma \ref{Lem:SwapETC}(6)}\\
			&= (\pi;\pi;\trans{\epsi}\olessthan(\rho;\trans{\epsi}\olessthan\pi;\rho;\trans{\epsi}));\trans{\assoc};(\comp\otimes\id_{A\times A});\comp && \mbox{Lemma \ref{Lem:SwapETC}(10)}\\
			&= ((\pi;\pi;\trans{\epsi}\olessthan\rho;\trans{\epsi})\olessthan\pi;\rho;\trans{\epsi});(\comp\otimes\id_{A\times A});\comp && \mbox{Lemma \ref{Lem:SwapETC}(8)}\\
			&= ((\pi;\trans{\epsi}\otimes\trans{\epsi});\comp\olessthan\pi;\rho;\trans{\epsi});\comp && \mbox{sharpness}\\
			&= (g;\trans{\epsi}\olessthan\pi;\rho;\trans{\epsi});\comp && \mbox{Lemma \ref{Lem:SyqEpsProps}(2)}\\
			&= (\pi;\rho;\trans{\epsi}\olessthan g;\trans{\epsi});\swap;\comp && \mbox{Lemma \ref{Lem:SwapETC}(6)}\\
			&= (\pi\olessthan g);(\rho;\trans{\epsi}\otimes\trans{\epsi});\swap;\comp && \mbox{sharpness}
		\end{xalignat*}
		we obtain 
		\begin{xalignat*}{2}
			\lefteqn{(\pi;\pi;\trans{\epsi}\olessthan f;\trans{\epsi});\comp}\\
			&= (\pi;\pi;\trans{\epsi}\olessthan\Lambda(\Top_3;\vect{\id_A}\sqcup(\rho;\trans{\epsi}\otimes\trans{\epsi});\swap;\comp);\trans{\epsi});\comp~~~  && \mbox{see above}\\
			&= (\pi;\pi;\trans{\epsi}\olessthan\Top_3;\vect{\id_A}\sqcup(\rho;\trans{\epsi}\otimes\trans{\epsi});\swap;\comp);\comp && \mbox{Lemma \ref{Lem:SyqEpsProps}(2)}\\
			&= ((\pi;\pi;\trans{\epsi}\olessthan\Top_3;\vect{\id_A})\sqcup(\pi;\pi;\trans{\epsi}\olessthan(\rho;\trans{\epsi}\otimes\trans{\epsi});\swap;\comp));\comp\nocomments\\
			&= (\pi;\pi;\trans{\epsi}\olessthan\Top_3;\vect{\id_A});\comp\sqcup(\pi;\pi;\trans{\epsi}\olessthan(\rho;\trans{\epsi}\otimes\trans{\epsi});\swap;\comp);\comp\nocomments\\
			&= (\pi\olessthan g);\pi;\pi;\trans{\epsi}\sqcup(\pi\olessthan g);(\rho;\trans{\epsi}\otimes\trans{\epsi});\swap;\comp && \mbox{see above}\\
			&= (\pi\olessthan g);(\pi;\pi;\trans{\epsi}\sqcup(\rho;\trans{\epsi}\otimes\trans{\epsi});\swap;\comp)\\
			&= (\pi\olessthan g);T_l.
		\end{xalignat*}
		This finally leads to the following verification of the second property
		\begin{xalignat*}{2}
			(\pi\olessthan f);g
		 	&= (\pi\olessthan f);\Lambda((\pi;\trans{\epsi}\otimes\trans{\epsi});\comp)\\
			&= \Lambda((\pi\olessthan f);(\pi;\trans{\epsi}\otimes\trans{\epsi});\comp) && \mbox{Lemma \ref{Lem:SyqEpsProps}(3)}\\
 			&= \Lambda((\pi;\pi;\trans{\epsi}\olessthan f;\trans{\epsi});\comp) && \mbox{sharpness}\\
   			&= \Lambda((\pi\olessthan g);T_l) && \mbox{see above}\\
    		&= (\pi\olessthan g);\Lambda(T_l) && \mbox{Lemma \ref{Lem:SyqEpsProps}(3)}\\
    		&= (\pi\olessthan g);h.
		\end{xalignat*}
		The second assertion is shown analogously.
	\item For this proof we will use the abbreviations $k_1:=(\pi\otimes\id_1);\sigma_l\olessthan\pi;\rho$ and $k_2:=\rho;\mu_2(\sigma)\olessthan(\id_1\otimes\mu_2(\sigma));\Comp$.
	 	First we will show the following two properties
		\begin{xalignat*}{2}
			\mbox{(a)}~~& (\join\otimes\id_1);\sigma_l=(\id_3\olessthan\rho);(k_1\otimes\id_1);\tau_l.\\
			\mbox{(b)}~~& k_1;(\id_1\otimes\mu_2(\sigma_l));\Comp=(k_2\otimes\id_1);\tau_l.
         \end{xalignat*}
         In order prove (a) we start with
	    	\begin{xalignat*}{2}
		    	\lefteqn{(\join\otimes\id_1);(\trans{\epsi}\otimes\trans{\epsi})}\\
				&= \join;\trans{\epsi}\otimes\trans{\epsi} && \mbox{sharpness}\\
				&= (\pi;\trans{\epsi}\sqcup\rho;\trans{\epsi})\otimes\trans{\epsi} && \mbox{Lemma \ref{Lem:SyqEpsProps}(2)}\\
				&= (\pi;\trans{\epsi}\otimes\trans{\epsi})\sqcup(\rho;\trans{\epsi}\otimes\trans{\epsi})\\
				&= (\pi;\trans{\epsi}\otimes\trans{\epsi})\sqcup(\pi\olessthan\rho);(\rho;\trans{\epsi}\otimes\trans{\epsi})\\
				&= (\pi;\trans{\epsi}\otimes\trans{\epsi})\sqcup(\id_3\olessthan\rho);(\pi\otimes\id_1);(\rho;\trans{\epsi}\otimes\trans{\epsi}) && \mbox{sharpness}\\
				&= (\pi;\trans{\epsi}\otimes\trans{\epsi})\sqcup(\id_3\olessthan\rho);(\pi;\rho;\trans{\epsi}\otimes\trans{\epsi}) && \mbox{sharpness}\\
				&= (\id_3\olessthan\rho);\pi;(\pi;\trans{\epsi}\otimes\trans{\epsi})\sqcup(\id_3\olessthan\rho);(\pi;\rho;\trans{\epsi}\otimes\trans{\epsi}) && \mbox{Lemma \ref{Lem:Product}(2)}\\
				&= (\id_3\olessthan\rho);(\pi;(\pi;\trans{\epsi}\otimes\trans{\epsi})\sqcup(\pi;\rho;\trans{\epsi}\otimes\trans{\epsi})).
	    	\end{xalignat*}
	    	Furthermore, we have
	    	\begin{xalignat*}{2}
	        	\lefteqn{\Top_4;\vect{\id_A}\sqcup\pi;(\pi;\trans{\epsi}\otimes\trans{\epsi});\swap;\comp}\\
	        	&= \Top_4;\vect{\id_A}\sqcup\pi;(\pi\otimes\id_1);(\trans{\epsi}\otimes\trans{\epsi});\swap;\comp && \mbox{sharpness}\\
				&= \pi;(\pi\otimes\id_1);\Top_2;\vect{\id_A}\sqcup\pi;(\pi\otimes\id_1);(\trans{\epsi}\otimes\trans{\epsi});\swap;\comp && \mbox{$\pi;(\pi\otimes\id_1)$ total}\\
	      		&= \pi;(\pi\otimes\id_1);(\Top_2;\vect{\id_A}\sqcup(\trans{\epsi}\otimes\trans{\epsi});\swap;\comp)\\
	      		&= \pi;(\pi\otimes\id_1);\Lambda(\Top_2;\vect{\id_A}\sqcup(\trans{\epsi}\otimes\trans{\epsi});\swap;\comp);\trans{\epsi} && \mbox{Lemma \ref{Lem:SyqEpsProps}(2)}\\
	      		&= \pi;(\pi\otimes\id_1);\sigma_l;\trans{\epsi} && \mbox{Lemma \ref{Lem:tauMono}(5)}\\
	      		&= \pi;k_1;\pi;\trans{\epsi} && \mbox{Lemma \ref{Lem:Product}(2)}\\
	      		&= (k_1\otimes\id_1);\pi;\pi;\trans{\epsi} && \mbox{Lemma \ref{Lem:Product}(2)}
	    	\end{xalignat*}
	    	and
	    	\begin{xalignat*}{2}
	    		\pi;\rho;\trans{\epsi}\otimes\trans{\epsi}
	    		&= k_1;\rho;\trans{\epsi}\otimes\trans{\epsi}  && \mbox{Lemma \ref{Lem:Product}(2)}\\
      			&= (k_1\otimes\id_1);(\rho;\trans{\epsi}\otimes\trans{\epsi}).  && \mbox{sharpness}	    		
		\end{xalignat*}
	    These properties together lead to
		\begin{xalignat*}{2}
			\lefteqn{(\join\otimes\id_1);(\Top_2;\vect{\id_A}\sqcup(\trans{\epsi}\otimes\trans{\epsi});\swap;\comp)}\\
			&= (\join\otimes\id_1);\Top_2;\vect{\id_A}\sqcup(\join\otimes\id_1);(\trans{\epsi}\otimes\trans{\epsi});\swap;\comp\\
			&= \Top_3;\vect{\id_A}\sqcup(\join\otimes\id_1);(\trans{\epsi}\otimes\trans{\epsi});\swap;\comp && \mbox{$\join\otimes\id_1$ total}\\
			&= \Top_3;\vect{\id_A}\ \sqcup\\
			&~~~~~~~~(\id_3\olessthan\rho);(\pi;(\pi;\trans{\epsi}\otimes\trans{\epsi})\sqcup(\pi;\rho;\trans{\epsi}\otimes\trans{\epsi}));\swap;\comp && \mbox{see above}\\
			&= (\id_3\olessthan\rho);\Top_4;\vect{\id_A}\ \sqcup\\
			&~~~~~~~~(\id_3\olessthan\rho);(\pi;(\pi;\trans{\epsi}\otimes\trans{\epsi})\sqcup(\pi;\rho;\trans{\epsi}\otimes\trans{\epsi}));\swap;\comp && \mbox{$\id_3\olessthan\rho$ total}\\
			&= (\id_3\olessthan\rho);(\Top_4;\vect{\id_A}\sqcup\pi;(\pi;\trans{\epsi}\otimes\trans{\epsi});\swap;\comp\ \sqcup\\
			&~~~~~~~~~~~~~~~~~~~~~~~~(\pi;\rho;\trans{\epsi}\otimes\trans{\epsi});\swap;\comp)\\
			&= (\id_3\olessthan\rho);((k_1\otimes\id);\pi;\pi;\trans{\epsi}\ \sqcup\\
			&~~~~~~~~~~~~~~~~~~~~~~~~(k_1\otimes\id_1);(\rho;\trans{\epsi}\otimes\trans{\epsi});\swap;\comp) && \mbox{see above}\\
			&= (\id_3\olessthan\rho);(k_1\otimes\id);(\pi;\pi;\trans{\epsi}\sqcup(\rho;\trans{\epsi}\otimes\trans{\epsi});\swap;\comp)\\
			&= (\id_3\olessthan\rho);(k_1\otimes\id);T_l.
		\end{xalignat*}
		Finally we obtain (a) by
		\begin{xalignat*}{2}
			\lefteqn{(\join\otimes\id_1);\sigma_l}\\
			&= (\join\otimes\id_1);\Lambda(\Top_2;\vect{\id_A}\sqcup(\trans{\epsi}\otimes\trans{\epsi});\swap;\comp) && \mbox{Lemma \ref{Lem:tauMono}(5)}\\
			&= \Lambda((\join\otimes\id_1);(\Top_2;\vect{\id_A}\sqcup(\trans{\epsi}\otimes\trans{\epsi});\swap;\comp)) && \mbox{Lemma \ref{Lem:SyqEpsProps}(3)}\\
			&= \Lambda((\id_3\olessthan\rho);(k_1\otimes\id);T_l) && \mbox{see above}\\
			&= (\id_3\olessthan\rho);(k_1\otimes\id);\tau_l. && \mbox{Lemma \ref{Lem:SyqEpsProps}(3)}
		\end{xalignat*}
		Now, in order prove (b) we start with
		\begin{xalignat*}{2}
			\lefteqn{(\pi\otimes\id_1);\sigma_l;\trans{\epsi}}\\
			&= (\pi\otimes\id_1);\Lambda(\Top_2;\vect{\id_A}\sqcup(\trans{\epsi}\otimes\trans{\epsi});\swap;\comp);\trans{\epsi} && \mbox{Lemma \ref{Lem:tauMono}(5)}\\
			&= (\pi\otimes\id_1);(\Top_2;\vect{\id_A}\sqcup(\trans{\epsi}\otimes\trans{\epsi});\swap;\comp) && \mbox{Lemma \ref{Lem:SyqEpsProps}(2)}\\
			&= (\pi\otimes\id_1);\Top_2;\vect{\id_A}\sqcup(\pi\otimes\id_1);(\trans{\epsi}\otimes\trans{\epsi});\swap;\comp\\
			&= \Top_3;\vect{\id_A}\sqcup(\pi\otimes\id_1);(\trans{\epsi}\otimes\trans{\epsi});\swap;\comp && \mbox{$\pi\otimes\id_1$ total}\\
			&= \Top_3;\vect{\id_A}\sqcup(\pi;\trans{\epsi}\otimes\trans{\epsi});\swap;\comp. && \mbox{sharpness}
		\end{xalignat*}
		Furthermore, we have
		\begin{xalignat*}{2}
			\lefteqn{((\pi;\trans{\epsi}\otimes\trans{\epsi});\swap;\comp\olessthan\pi;\rho;\mu_2(\sigma_l);\trans{\epsi});\comp}\\
			&= ((\pi;\trans{\epsi}\otimes\trans{\epsi});\swap\olessthan\pi;\rho;\mu_2(\sigma_l);\trans{\epsi});(\comp\otimes\id);\comp && \mbox{sharpness}\\
			&= ((\pi;\pi;\trans{\epsi}\olessthan\rho;\trans{\epsi});\swap\olessthan\pi;\rho;\mu_2(\sigma_l);\trans{\epsi});(\comp\otimes\id);\comp\\
			&= ((\rho;\trans{\epsi}\olessthan\pi;\pi;\trans{\epsi})\olessthan\pi;\rho;\mu_2(\sigma_l);\trans{\epsi});(\comp\otimes\id);\comp && \mbox{Lemma \ref{Lem:SwapETC}(6)}\\
			&= ((\rho;\trans{\epsi}\olessthan\pi;\pi;\trans{\epsi})\olessthan\pi;\rho;\mu_2(\sigma_l);\trans{\epsi});\assoc;(\id\otimes\comp);\comp && \mbox{Lemma \ref{Lem:SwapETC}(10)}\\
			&= (\rho;\trans{\epsi}\olessthan(\pi;\pi;\trans{\epsi}\olessthan\pi;\rho;\mu_2(\sigma_l);\trans{\epsi}));(\id\otimes\comp);\comp && \mbox{Lemma \ref{Lem:SwapETC}(8)}\\
			&= (\rho;\trans{\epsi}\olessthan\pi;(\pi;\trans{\epsi}\olessthan\rho;\mu_2(\sigma_l);\trans{\epsi}));(\id\otimes\comp);\comp && \mbox{Lemma \ref{Lem:Univ}(1)}\\
			&= (\pi;(\pi;\trans{\epsi}\olessthan\rho;\mu_2(\sigma_l);\trans{\epsi})\olessthan\rho;\trans{\epsi});\swap;(\id\otimes\comp);\comp && \mbox{Lemma \ref{Lem:SwapETC}(6)}\\
			&= ((\trans{\epsi}\otimes\mu_2(\sigma_l);\trans{\epsi})\otimes\trans{\epsi});\swap;(\id\otimes\comp);\comp\\
			&= ((\trans{\epsi}\otimes\mu_2(\sigma_l);\trans{\epsi})\otimes\trans{\epsi});(\comp\times\id);\swap;\comp && \mbox{Lemma \ref{Lem:SwapETC}(6)}\\
			&= ((\trans{\epsi}\otimes\mu_2(\sigma_l);\trans{\epsi});\comp\otimes\trans{\epsi});\swap;\comp && \mbox{sharpness}
		\end{xalignat*}
		and
		\begin{xalignat*}{2}
			\lefteqn{(\Top_3;\vect{\id_A}\olessthan\pi;\rho;\mu_2(\sigma_l);\trans{\epsi});\comp}\\
			&= \pi;\rho;\mu_2(\sigma_l);\trans{\epsi};(\Top_3;\vect{\id_A}\olessthan\id_1);\comp && \mbox{Lemma \ref{Lem:Basics}(2)}\\
			&= \pi;\rho;\mu_2(\sigma_l);\trans{\epsi}. && \mbox{Lemma \ref{Lem:InternalCatProps}(1)}
		\end{xalignat*}\
		These properties together lead to
		\begin{xalignat*}{2}
			\lefteqn{((\pi\otimes\id_1);\sigma_l;\trans{\epsi}\olessthan\pi;\rho;\mu_2(\sigma_l);\trans{\epsi});\comp}\\
			&= ((\Top_3;\vect{\id_A}\sqcup(\pi;\trans{\epsi}\otimes\trans{\epsi});\swap;\comp)\olessthan\pi;\rho;\mu_2(\sigma_l);\trans{\epsi});\comp\nocomments\\
			&&& \mbox{see above}\\
			&= ((\Top_3;\vect{\id_A}\olessthan\pi;\rho;\mu_2(\sigma_l);\trans{\epsi})\ \sqcup\\
			&~~~~~~~~~~~~~~~~((\pi;\trans{\epsi}\otimes\trans{\epsi});\swap;\comp\olessthan\pi;\rho;\mu_2(\sigma_l);\trans{\epsi}));\comp\\
			&= (\Top_3;\vect{\id_A}\olessthan\pi;\rho;\mu_2(\sigma_l);\trans{\epsi});\comp\ \sqcup\\
			&~~~~~~~~~~~~~~~~((\pi;\trans{\epsi}\otimes\trans{\epsi});\swap;\comp\olessthan\pi;\rho;\mu_2(\sigma_l);\trans{\epsi});\comp\\
			&= \pi;\rho;\mu_2(\sigma_l);\trans{\epsi}\ \sqcup((\trans{\epsi}\otimes\mu_2(\sigma_l);\trans{\epsi});\comp\otimes\trans{\epsi});\swap;\comp && \mbox{see above}\\
			&= \pi;k_2;\pi;\trans{\epsi}\sqcup((\trans{\epsi}\otimes\mu_2(\sigma_l);\trans{\epsi});\comp\otimes\trans{\epsi});\swap;\comp && \mbox{Lemma \ref{Lem:Product}(2)}\\
			&= \pi;k_2;\pi;\trans{\epsi}\sqcup((\id_1\otimes\mu_2(\sigma_l));(\trans{\epsi}\otimes\trans{\epsi});\comp\otimes\trans{\epsi});\swap;\comp && \mbox{sharpness}\\
			&= \pi;k_2;\pi;\trans{\epsi}\sqcup((\id_1\otimes\mu_2(\sigma_l));\Comp;\trans{\epsi}\otimes\trans{\epsi});\swap;\comp && \mbox{Lemma \ref{Lem:SyqEpsProps}(2)}\\
			&= \pi;k_2;\pi;\trans{\epsi}\sqcup(k_2;\rho;\trans{\epsi}\otimes\trans{\epsi});\swap;\comp && \mbox{Lemma \ref{Lem:Product}(2)}\\
			&= (k_2\otimes\id_1);\pi;\pi;\trans{\epsi}\sqcup(k_2;\rho;\trans{\epsi}\otimes\trans{\epsi});\swap;\comp && \mbox{Lemma \ref{Lem:Product}(2)}\\
			&= (k_2\otimes\id_1);\pi;\pi;\trans{\epsi}\sqcup(k_2\otimes\id_1);(\rho;\trans{\epsi}\otimes\trans{\epsi});\swap;\comp && \mbox{sharpness}\\
			&= (k_2\otimes\id_1);(\pi;\pi;\trans{\epsi}\sqcup(\rho;\trans{\epsi}\otimes\trans{\epsi});\swap;\comp)\\
			&= (k_2\otimes\id_1);T_l.
		\end{xalignat*}
		Finally we obtain (b) by
		\begin{xalignat*}{2}
			\lefteqn{k_1;(\id_1\otimes\mu_2(\sigma_l));\Comp}\\
			&= ((\pi\otimes\id_1);\sigma_l\olessthan\pi;\rho);(\id_1\otimes\mu_2(\sigma_l));\Comp\\
			&= ((\pi\otimes\id_1);\sigma_l\olessthan\pi;\rho;\mu_2(\sigma_l));\Comp && \mbox{sharpness}\\
			&= \Lambda(((\pi\otimes\id_1);\sigma_l\olessthan\pi;\rho;\mu_2(\sigma_l));(\trans{\epsi}\otimes\trans{\epsi});\comp) && \mbox{Lemma \ref{Lem:SyqEpsProps}(3)}\\
			&= \Lambda(((\pi\otimes\id_1);\sigma_l;\trans{\epsi}\olessthan\pi;\rho;\mu_2(\sigma_l);\trans{\epsi});\comp) && \mbox{sharpness}\\
			&= \Lambda((k_2\otimes\id_1);T_l) && \mbox{see above}\\
			&= (k_2\otimes\id_1);\tau_l. && \mbox{Lemma \ref{Lem:SyqEpsProps}(3)}
		\end{xalignat*}
		Now, we are ready to show the first assertion by
		\begin{xalignat*}{2}
			\lefteqn{\join;\mu_2(\sigma_l)}\\
			&= \mu_2((\join\otimes\id_1);\sigma_l) && \mbox{Left Fusion rule}\\
			&= \mu_2((\id_3\olessthan\rho);(k_1\otimes\id_1);\tau_l) && \mbox{by (a)}\\
			&= \mu_2(\mu_2((k_1\otimes\id_1);\tau_l)) && \mbox{Diagonal rule}\\
			&= \mu_2(k_1;\mu_2(\tau_l)) && \mbox{Left fusion rule}\\
			&= \mu_2(k_1;(\id_1\otimes\mu_2(\sigma_l));\Comp) && \mbox{by (4)}\\
			&= \mu_2((k_2\otimes\id_1);\tau_l) && \mbox{by (b)}\\
			&= k_2;\mu_2(\tau_l) && \mbox{Left Fusion rule}\\
			&= k_2;(\id_1\otimes\mu_2(\sigma_l));\Comp && \mbox{by (4)}\\
			&= (\rho;\mu_2(\sigma)\olessthan(\id_1\otimes\mu_2(\sigma));\Comp);(\id_1\otimes\mu_2(\sigma_l));\Comp\\
			&= (\rho;\mu_2(\sigma)\olessthan(\id_1\otimes\mu_2(\sigma));\Comp;\mu_2(\sigma_l));\Comp && \mbox{sharpness}\\
			&= ((\id_1\otimes\mu_2(\sigma));\rho\olessthan(\id_1\otimes\mu_2(\sigma));\Comp;\mu_2(\sigma_l));\Comp && \mbox{Lemma \ref{Lem:Product}(2)}\\
			&= (\id_1\otimes\mu_2(\sigma));(\rho\olessthan\Comp;\mu_2(\sigma_l));\Comp. && \mbox{Lemma \ref{Lem:Univ}(1)}	
		\end{xalignat*}
		The second assertion is shown analogously.
	\item We will show that $\mu_2(\sigma_l);\mu_2(\sigma_l)\sqsubseteq\mu_2(\sigma_l);\Omega$ and $\mu_2(\sigma_l);\mu_2(\sigma_l)\sqsubseteq\mu_2(\sigma_l);\trans{\Omega}$. This
		implies
		\begin{xalignat*}{2}
			\mu_2(\sigma_l);\mu_2(\sigma_l)
			&\sqsubseteq \mu_2(\sigma_l);\Omega\sqcap\mu_2(\sigma_l);\trans{\Omega}\\
			&= \mu_2(\sigma_l);(\Omega\sqcap\trans{\Omega}) && \mbox{Lemma \ref{Lem:Univ}(1)}\\
			&= \mu_2(\sigma_l).
		\end{xalignat*}
		Since $\mu_2(\sigma_l)$ is a map equality follows from Lemma \ref{Lem:Univ}(2). The first inclusion is shown by
		\begin{xalignat*}{2}
			\mu_2(\sigma_l);\mu_2(\sigma_l)
			&= \mu_2(\sigma_l);(\Top_1;\CI_A\olessthan\id_1);\mu_2(\tau_l) && \mbox{Lemma \ref{Lem:tauMono}(3)}\\
			&\sqsubseteq \mu_2(\sigma_l);(\Top_1;\CI_A\olessthan\id_1);\Comp;\Omega && \mbox{by (2)}\\
			&= \mu_2(\sigma_l);\Omega. && \mbox{Lemma \ref{Lem:InternalCatProps}(2)}		
		\end{xalignat*}
		For the second inclusion we first have $\Top_1;\CI_A\sqsubseteq\mu_2(\sigma_l);\trans{\Omega}$, which follows from (1)
		by using Lemma \ref{Lem:Maps}(1) twice. Furthermore, we obtain
		\begin{xalignat*}{2}
			\lefteqn{(\Top_1;\CI_A\olessthan\mu_2(\sigma_l));(\rho\olessthan\Comp;\mu_2(\sigma_l))}\\
			&= (\Top_1;\CI_A\olessthan\mu_2(\sigma_l));\rho\olessthan(\Top_1;\CI_A\olessthan\mu_2(\sigma_l));\Comp;\mu_2(\sigma_l)  && \mbox{Lemma \ref{Lem:Univ}(1)}\\
			&= \mu_2(\sigma_l);\rho\olessthan(\Top_1;\CI_A\olessthan\mu_2(\sigma_l));\Comp;\mu_2(\sigma_l)  && \mbox{Lemma \ref{Lem:Product}(2)}\\
			&= \mu_2(\sigma_l);\rho\olessthan\mu_2(\sigma_l);(\Top_1;\CI_A\olessthan\id_1);\Comp;\mu_2(\sigma_l)  && \mbox{Lemma \ref{Lem:Basics}(2)}\\
			&= \mu_2(\sigma_l);\rho\olessthan\mu_2(\sigma_l);\mu_2(\sigma_l).  && \mbox{Lemma \ref{Lem:InternalCatProps}(2)}
		\end{xalignat*}
		Now, the second inclusion follows from
		\begin{xalignat*}{2}
			\lefteqn{\mu_2(\sigma_l);\mu_2(\sigma_l)}\\
			&= \mu_2(\sigma_l);\mu_2(\sigma_l);(\Top_1;\CI_A\olessthan\id_1);\Comp && \mbox{Lemma \ref{Lem:InternalCatProps}(2)}\\
			&= (\Top_1;\CI_A\olessthan\mu_2(\sigma_l);\mu_2(\sigma_l));\Comp && \mbox{Lemma \ref{Lem:Basics}(2)}\\
			&\sqsubseteq (\mu_2(\sigma_l);\trans{\Omega}\olessthan\mu_2(\sigma_l);\mu_2(\sigma_l));\Comp && \mbox{see above}\\
			&= (\mu_2(\sigma_l)\olessthan\mu_2(\sigma_l);\mu_2(\sigma_l));(\trans{\Omega}\otimes\id_1);\Comp && \mbox{sharpness}\\
			&\sqsubseteq (\mu_2(\sigma_l)\olessthan\mu_2(\sigma_l);\mu_2(\sigma_l));\Comp;\trans{\Omega} && \mbox{Lemma \ref{Lem:InternMono}(2)}\\
			&= (\Top_1;\CI_A\olessthan\mu_2(\sigma_l));(\rho\olessthan\Comp;\mu_2(\sigma_l));\Comp;\trans{\Omega} && \mbox{see above}\\
			&= (\Top_1;\CI_A\olessthan\id_1);(\id_1\otimes\mu_2(\sigma_l));(\rho\olessthan\Comp;\mu_2(\sigma_l));\Comp;\trans{\Omega} && \mbox{sharpness}\\
			&= (\Top_1;\CI_A\olessthan\id_1);\join;\mu_2(\sigma_l);\trans{\Omega} && \mbox{by (5)}\\
			&= (\id_1\olessthan\Top_1;\CI_A);\swap;\join;\mu_2(\sigma_l);\trans{\Omega}&& \mbox{Lemma \ref{Lem:SwapETC}(6)}\\
			&= (\id_1\olessthan\Top_1;\CI_A);\join;\mu_2(\sigma_l);\trans{\Omega} && \mbox{Lemma \ref{Lem:JProps}(1)}\\
			&= (\id_1\olessthan\Top_1;\CI_A);(\id_1\otimes\mu_2(\sigma_l));(\rho\olessthan\Comp;\mu_2(\sigma_l));\Comp;\trans{\Omega} && \mbox{by (5)}\\
			&= (\id_1\olessthan\Top_1;\CI_A;\mu_2(\sigma_l));(\rho\olessthan\Comp;\mu_2(\sigma_l));\Comp;\trans{\Omega} && \mbox{sharpness}\\
			&= (\id_1\olessthan\Top_1;\CI_A);(\rho\olessthan\Comp;\mu_2(\sigma_l));\Comp;\trans{\Omega} && \mbox{by (3)}\\	
			&= ((\id_1\olessthan\Top_1;\CI_A);\rho\olessthan(\id_1\olessthan\Top_1;\CI_A);\Comp;\mu_2(\sigma_l));\Comp;\trans{\Omega} && \mbox{Lemma \ref{Lem:Univ}(1)}\\
			&= (\Top_1;\CI_A\olessthan(\id_1\olessthan\Top_1;\CI_A);\Comp;\mu_2(\sigma_l));\Comp;\trans{\Omega} && \mbox{Lemma \ref{Lem:Product}(2)}\\
			&= (\Top_1;\CI_A\olessthan\mu_2(\sigma_l));\Comp;\trans{\Omega} && \mbox{Lemma \ref{Lem:InternalCatProps}(4)}\\
			&= \mu_2(\sigma_l);(\Top_1;\CI_A\olessthan\id_1);\Comp;\trans{\Omega} && \mbox{Lemma \ref{Lem:Basics}(2)}\\
			&= \mu_2(\sigma_l);\trans{\Omega}. && \mbox{Lemma \ref{Lem:InternalCatProps}(2)}
		\end{xalignat*}
		The assertion for $\sigma_r$ is shown analogously.
	\item We want to show the first assertion by using Lemma \ref{Lem:AntiSymm}. The first inclusion can be obtained from
		\begin{xalignat*}{2}
			\lefteqn{(\mu_2(\sigma_l)\olessthan\mu_2(\sigma_l));\Comp}\\
			&\sqsubseteq (\mu_2(\sigma_l)\olessthan\Top_1;\CI_A;\Omega);\Comp && \mbox{by (1)}\\
			&= (\mu_2(\sigma_l)\olessthan\Top_1;\CI_A);(\id_1\otimes\Omega);\Comp && \mbox{sharpness}\\
			&\sqsubseteq (\mu_2(\sigma_l)\olessthan\Top_1;\CI_A);\Comp;\Omega && \mbox{Lemma \ref{Lem:InternMono}(3)}\\
			&= \mu_2(\sigma_l);(\id_1\olessthan\Top_1;\CI_A);\Comp;\Omega && \mbox{Lemma \ref{Lem:Basics}(2)}\\	
     		&= \mu_2(\sigma_l);\Omega, && \mbox{Lemma \ref{Lem:InternalCatProps}(4)}
		\end{xalignat*}
		and the second inclusion is shown as follows
		\begin{xalignat*}{2}
			\lefteqn{\mu_2(\sigma_l)}\\
			&= (\id_1\olessthan\id_1);\join;\mu_2(\sigma_l) && \mbox{Lemma \ref{Lem:JProps}(2)}\\
			&= (\id_1\olessthan\id_1);(\id_1\otimes\mu_2(\sigma_l));(\rho\olessthan\Comp;\mu_2(\sigma_l));\Comp && \mbox{by (5)}\\
			&= (\id_1\olessthan\mu_2(\sigma_l));(\rho\olessthan\Comp;\mu_2(\sigma_l));\Comp && \mbox{sharpness}\\
			&= ((\id_1\olessthan\mu_2(\sigma_l));\rho\olessthan(\id_1\olessthan\mu_2(\sigma_l));\Comp;\mu_2(\sigma_l));\Comp && \mbox{Lemma \ref{Lem:Univ}(1)}\\
			&= (\mu_2(\sigma_l);\rho\olessthan(\id_1\olessthan\mu_2(\sigma_l));\Comp;\mu_2(\sigma_l));\Comp && \mbox{Lemma \ref{Lem:Product}(2)}\\
			&\sqsubseteq (\mu_2(\sigma_l);\rho\olessthan(\id_1\olessthan\Top_1;\CI_A;\Omega);\Comp;\mu_2(\sigma_l));\Comp && \mbox{by (1)}\\
			&= (\mu_2(\sigma_l);\rho\olessthan(\id_1\olessthan\Top_1;\CI_A);(\id_1\otimes\Omega);\Comp;\mu_2(\sigma_l));\Comp && \mbox{sharpness}\\
			&\sqsubseteq (\mu_2(\sigma_l);\rho\olessthan(\id_1\olessthan\Top_1;\CI_A);\Comp;\Omega;\mu_2(\sigma_l));\Comp && \mbox{Lemma \ref{Lem:InternMono}(3)}\\
			&= (\mu_2(\sigma_l);\rho\olessthan\Omega;\mu_2(\sigma_l));\Comp && \mbox{Lemma \ref{Lem:InternalCatProps}(4)}\\
			&\sqsubseteq (\mu_2(\sigma_l);\rho\olessthan\mu_2(\sigma_l);\Omega);\Comp && \mbox{Lemma \ref{Lem:PFixMono}}\\
			&= (\mu_2(\sigma_l);\rho\olessthan\mu_2(\sigma_l));(\id_1\otimes\Omega);\Comp && \mbox{sharpness}\\
			&\sqsubseteq (\mu_2(\sigma_l);\rho\olessthan\mu_2(\sigma_l));\Comp;\Omega. && \mbox{Lemma \ref{Lem:InternMono}(3)}
		\end{xalignat*}
		The assertion for $\sigma_r$ is shown analogously.
	\item In order to show this property using the exchange rule, we define
		\begin{xalignat*}{2}
			f &= (\swap;\Comp\otimes\id_1);\swap;\Comp,\\
			g &= (\Comp\otimes\id_1);\Comp,\\
			h &= (\pi\otimes\id_1);\join,
		\end{xalignat*}
		and first show that
		\begin{xalignat*}{2}
			\mbox{(a)}~~~& (\pi\olessthan\swap;\Comp;\mu_2(\sigma_l));\Comp=\mu_2((\pi\olessthan f);h),\\
			\mbox{(b)}~~~& (\Comp;\mu_2(\sigma_r)\olessthan\pi);\Comp=\mu_2((\pi\olessthan g);h).
		\end{xalignat*}
		For (a) we start with
		\begin{xalignat*}{2}
			\lefteqn{((\pi\olessthan\swap;\Comp)\otimes\id_1);\pi;\pi;\trans{\epsi}}\\
			&= \pi;(\pi\olessthan\swap;\Comp);\pi;\trans{\epsi} && \mbox{Lemma \ref{Lem:Product}(2)}\\
			&= \pi;\pi;\trans{\epsi}, && \mbox{Lemma \ref{Lem:Product}(2)}\\
			\lefteqn{((\pi\olessthan\swap;\Comp)\otimes\id_1);(\rho;\trans{\epsi}\otimes\trans{\epsi});\swap;\comp}\\
			&= ((\pi\olessthan\swap;\Comp);\rho;\trans{\epsi}\otimes\trans{\epsi});\swap;\comp && \mbox{sharpness}\\
			&= (\swap;\Comp;\trans{\epsi}\otimes\trans{\epsi});\swap;\comp && \mbox{Lemma \ref{Lem:Product}(2)}\\
			&= (\swap;\Comp\otimes\id_1);(\trans{\epsi}\otimes\trans{\epsi});\swap;\comp && \mbox{sharpness}\\
			&= (\swap;\Comp\otimes\id_1);\swap;(\trans{\epsi}\otimes\trans{\epsi});\comp && \mbox{Lemma \ref{Lem:SwapETC}(6)}\\
			&= (\swap;\Comp\otimes\id_1);\swap;\Comp;\trans{\epsi} && \mbox{Lemma \ref{Lem:SyqEpsProps}(2)}\\
			&= f;\trans{\epsi},
		\end{xalignat*}
		so that $((\pi\olessthan\swap;\Comp)\otimes\id_1);T_l=\pi;\pi;\trans{\epsi}\sqcup f;\trans{\epsi}$ follows. Furthermore,
		from
		\begin{xalignat*}{2}
			(\pi;\pi\olessthan f);\pi;\trans{\epsi}
			&= \pi;\pi;\trans{\epsi}, && \mbox{Lemma \ref{Lem:Product}(2)}\\
			(\pi;\pi\olessthan f);\rho;\trans{\epsi}
			&= f;\trans{\epsi} && \mbox{Lemma \ref{Lem:Product}(2)}
		\end{xalignat*}
		we get $(\pi;\pi\olessthan f);(\pi;\trans{\epsi}\sqcup\rho;\trans{\epsi})=\pi;\pi;\trans{\epsi}\sqcup f;\trans{\epsi}$.
		Together this implies
		\begin{xalignat*}{2}
			\lefteqn{(\pi\olessthan f);h}\\
			&= (\pi\olessthan f);(\pi\otimes\id_1);\join\\
			&= (\pi;\pi\olessthan f);\join && \mbox{sharpness}\\
			&= \Lambda((\pi;\pi\olessthan f);(\pi;\trans{\epsi}\sqcup\rho;\trans{\epsi})) && \mbox{Lemma \ref{Lem:SyqEpsProps}(3)}\\
			&= \Lambda(\pi;\pi;\trans{\epsi}\sqcup f;\trans{\epsi}) && \mbox{see above}\\
			&= \Lambda(((\pi\olessthan\swap;\Comp)\otimes\id_1);T_l), && \mbox{see above}
		\end{xalignat*}
		and finally
		\begin{xalignat*}{2}
			\lefteqn{(\pi\olessthan\swap;\Comp;\mu_2(\sigma_l));\Comp}\\
			&= (\pi\olessthan\swap;\Comp);(\id_1\otimes\mu_2(\sigma_l));\Comp && \mbox{sharpness}\\
			&= (\pi\olessthan\swap;\Comp);\mu_2(\tau_l) && \mbox{by (4)}\\
			&= \mu_2(((\pi\olessthan\swap;\Comp)\otimes\id_1);\tau_l) && \mbox{left fusion}\\
			&= \mu_2(\Lambda(((\pi\olessthan\swap;\Comp)\otimes\id_1);T_l)) && \mbox{Lemma \ref{Lem:SyqEpsProps}(3)}\\
			&= \mu_2((\pi\olessthan f);h). && \mbox{see above}
		\end{xalignat*}
		Property (b) is shown analogously.
		\begin{xalignat*}{2}
			\lefteqn{(\pi\olessthan f);(\pi\olessthan h);g}\\
			&= (\pi\olessthan f);(\pi\olessthan h);(\Comp\otimes\id_1);\Comp\\
			&= (\pi\olessthan f);(\pi;\Comp\olessthan h);\Comp && \mbox{sharpness}\\
			&= (\pi\olessthan f);(\pi;\Comp\olessthan(\pi\otimes\id_1);\join);\Comp\\
			&= (\pi\olessthan f);(\pi;\Comp\olessthan(\pi\otimes\id_1));(\id_1\otimes\join);\Comp && \mbox{sharpness}\\
			&= ((\pi\olessthan f);\pi;\Comp\olessthan(\pi\olessthan f);(\pi\otimes\id_1));(\id_1\otimes\join);\Comp && \mbox{Lemma \ref{Lem:Univ}(1)}\\
			&= (\pi;\Comp\olessthan(\pi;\pi\olessthan f));(\id_1\otimes\join);\Comp && \mbox{sharpness}\\
			&= (\pi;\Comp\olessthan(\pi;\pi\olessthan f));((\id_1\otimes\pi);\Comp\olessthan(\id_1\otimes\rho);\Comp);\join && \mbox{Lemma \ref{Lem:InternalCatProps}(5)}\\
			&= ((\pi;\Comp\olessthan(\pi;\pi\olessthan f));(\id_1\otimes\pi);\Comp\olessthan(\pi;\Comp\olessthan(\pi;\pi\olessthan f));(\id_1\otimes\rho);\Comp);\join\nocomments\\
			&&& \mbox{Lemma \ref{Lem:Univ}(1)}\\
			&= ((\pi;\Comp\olessthan(\pi;\pi\olessthan f);\pi);\Comp\olessthan(\pi;\Comp\olessthan(\pi;\pi\olessthan f);\rho);\Comp);\join\nocomments\\
			&&& \mbox{sharpness}\\
			&= ((\pi;\Comp\olessthan\pi;\pi);\Comp\olessthan(\pi;\Comp\olessthan f);\Comp);\join && \mbox{Lemma \ref{Lem:Product}(2)}
		\end{xalignat*}
	\item We immediately compute
		\begin{xalignat*}{2}
			\lefteqn{\mu_2(\sigma_l)}\\
			&= \mu_2(\sigma_l);(\Top_1;\CI_A\olessthan\id_1);\Comp && \mbox{Lemma \ref{Lem:InternalCatProps}(2)}\\
			&= (\Top_1;\CI_A\olessthan\mu_2(\sigma_l));\Comp && \mbox{Lemma \ref{Lem:Basics}(2)}\\
     		&= ((\Top_1;\CI_A\olessthan\id_1);\pi\olessthan\mu_2(\sigma_l));\Comp && \mbox{Lemma \ref{Lem:Product}(2)}\\
     		&= ((\Top_1;\CI_A\olessthan\id_1);\pi\olessthan(\id_1\olessthan\Top_1;\CI_A);\Comp;\mu_2(\sigma_l));\Comp && \mbox{Lemma \ref{Lem:InternalCatProps}(4)}\\
     		&= ((\Top_1;\CI_A\olessthan\id_1);\pi\olessthan(\Top_1;\CI_A\olessthan\id_1);\swap;\Comp;\mu_2(\sigma_l));\Comp && \mbox{Lemma \ref{Lem:SwapETC}(6)}\\
     		&= (\Top_1;\CI_A\olessthan\id_1);(\pi\olessthan\swap;\Comp;\mu_2(\sigma_l));\Comp && \mbox{Lemma \ref{Lem:Univ}(1)}\\
     		&= (\Top_1;\CI_A\olessthan\id_1);(\Comp;\mu_2(\sigma_r)\olessthan\pi);\Comp && \mbox{by (8)}\\
     		&= ((\Top_1;\CI_A\olessthan\id_1);\Comp;\mu_2(\sigma_r)\olessthan(\Top_1;\CI_A\olessthan\id_1);\pi);\Comp && \mbox{Lemma \ref{Lem:Univ}(1)}\\
     		&= (\mu_2(\sigma_r)\olessthan(\Top_1;\CI_A\olessthan\id_1);\pi);\Comp && \mbox{Lemma \ref{Lem:InternalCatProps}(2)}\\
     		&= (\mu_2(\sigma_r)\olessthan\Top_1;\CI_A);\Comp && \mbox{Lemma \ref{Lem:Product}(2)}\\
     		&= \mu_2(\sigma_r);(\id_1\olessthan\Top_1;\CI_A);\Comp && \mbox{Lemma \ref{Lem:Basics}(2)}\\
     		&= \mu_2(\sigma_r). && \mbox{Lemma \ref{Lem:InternalCatProps}(4)}
		\end{xalignat*}
	\item From the computation
		\begin{xalignat*}{2}
			\lefteqn{(\mu_2(\sigma_l)\olessthan\id_1);\Comp}\\
			&= ((\id_1\olessthan\Top_1;\CI_A);\Comp;\mu_2(\sigma_l)\olessthan\id_1);\Comp && \mbox{Lemma \ref{Lem:InternalCatProps}(4)}\\
			&= ((\id_1\olessthan\Top_1;\CI_A);\Comp;\mu_2(\sigma_l)\olessthan(\id_1\olessthan\Top_1;\CI_A);\pi);\Comp && \mbox{Lemma \ref{Lem:Product}(2)}\\
			&= (\id_1\olessthan\Top_1;\CI_A);(\Comp;\mu_2(\sigma_l)\olessthan\pi);\Comp && \mbox{Lemma \ref{Lem:Univ}(1)}\\			
			&= (\id_1\olessthan\Top_1;\CI_A);(\Comp;\mu_2(\sigma_r)\olessthan\pi);\Comp && \mbox{by (9)}\\
			&= (\id_1\olessthan\Top_1;\CI_A);(\pi\olessthan\swap;\Comp;\mu_2(\sigma_l));\Comp && \mbox{by (8)}\\
			&= ((\id_1\olessthan\Top_1;\CI_A);\pi\olessthan(\id_1\olessthan\Top_1;\CI_A);\swap;\Comp;\mu_2(\sigma_l));\Comp && \mbox{Lemma \ref{Lem:Univ}(1)}\\
			&= (\id_1\olessthan(\id_1\olessthan\Top_1;\CI_A);\swap;\Comp;\mu_2(\sigma_l));\Comp && \mbox{Lemma \ref{Lem:Product}(2)}\\
			&= (\id_1\olessthan(\Top_1;\CI_A\olessthan\id_1);\Comp;\mu_2(\sigma_l));\Comp && \mbox{Lemma \ref{Lem:SwapETC}(6)}\\			
			&= (\id_1\olessthan\mu_2(\sigma_l));\Comp. && \mbox{Lemma \ref{Lem:InternalCatProps}(2)}
		\end{xalignat*}
		we obtain (10).\qed
\end{enumerate}
\end{proof}

After these preparations we are now ready to provide an explicit definition of the reflexive, transitive closure of a relation.

\begin{definition}
Let $R:A\to A$ be a relation. Then we define
$$ R^\ast := \prel{\point{R};\mu_2(\sigma_l)}. $$
\end{definition}

We can now transfer the results of Lemma \ref{Lem:tauProps} to the new definition, i.e., we transfer the internal properties of $\mu_2(\sigma_l)$ to the relation $R^\ast$.

\begin{lemma}\label{Lem:Trans}
\begin{enumerate}
    \item $R\sqsubseteq R^\ast$.
    \item $\id_A\sqsubseteq R^\ast$
    \item $R^\ast;R^\ast=R^\ast$.
    \item $Q\sqsubseteq R$ implies $Q^\ast\sqsubseteq R^\ast$.
    \item $\id_A^\ast=\id_A$.
    \item $(R^\ast)^\ast=R^\ast$.
    \item $(Q\sqcup R)^\ast=R^\ast;(Q;R^\ast)^\ast$.
    \item $R;R^\ast=R^\ast;R$.
\end{enumerate}
\end{lemma}

\begin{proof}
\begin{enumerate}
	\item First of all, we have $\point{R};\mu_2(\sigma_l)\sqsubseteq \point{R};\Omega$ by Lemma \ref{Lem:tauProps}(2).
		This implies $R\sqsubseteq\prel{\point{R};\mu_2(\sigma_l)}=R^\ast$ by Lemma \ref{Lem:PointBij2}(2).
	\item Similar to (1) we have
		\begin{xalignat*}{2}
			\point{R};\mu_2(\sigma_l)
			&\sqsubseteq \point{R};\Top_1;\CI_A;\Omega && \mbox{Lemma \ref{Lem:tauProps}(1)}\\			
			&\sqsubseteq \Top_{11};\CI_A;\Omega\\
			&= \CI_A;\Omega.
		\end{xalignat*}
		This implies $\id_A\sqsubseteq\prel{\point{R};\mu_2(\sigma_l)}=R^\ast$ by Lemma \ref{Lem:PointBij2}(2).	
	\item We immediately obtain
		\begin{xalignat*}{2}
			\point{R^\ast;R^\ast}
			&= (\point{R^\ast}\olessthan\point{R^\ast});\Comp && \mbox{Lemma \ref{Lem:PointOps}(5)}\\
			&= (\point{R};\mu_2(\sigma_l)\olessthan\point{R};\mu_2(\sigma_l));\Comp && \mbox{Lemma \ref{Lem:PointBij}}\\
			&= \point{R};(\mu_2(\sigma_l)\olessthan\mu_2(\sigma_l));\Comp && \mbox{Lemma \ref{Lem:Univ}(1)}\\
			&= \point{R};\mu_2(\sigma_l) && \mbox{Lemma \ref{Lem:tauProps}(7)}
		\end{xalignat*}
		from which we conclude $R^\ast;R^\ast=\prel{\point{R^\ast;R^\ast}}=\prel{\point{R};\mu_2(\sigma_l)}=R^\ast$.
	\item From $Q\sqsubseteq R$ we obtain $\point{R}\sqsubseteq\point{Q};\Omega$ by Lemma \ref{Lem:PointBij2}(1). This implies
		\begin{xalignat*}{2}
			\point{R^\ast}
			&= \point{R};\mu_2(\sigma_l) && \mbox{Lemma \ref{Lem:PointBij}}\\
			&\sqsubseteq \point{Q};\Omega;\mu_2(\sigma_l) && \mbox{see above}\\
			&\sqsubseteq \point{Q};\mu_2(\sigma_l);\Omega. && \mbox{Lemma \ref{Lem:tauMono}(1) \& Lemma \ref{Lem:PFixMono}}
		\end{xalignat*}
		We conclude $Q^\ast=\prel{\point{Q};\mu_2(\sigma_l)}\sqsubseteq\prel{\point{R^\ast}}=R^\ast$ by Lemma \ref{Lem:PointBij2}(2) and Lemma \ref{Lem:PointBij}.
	\item We have
		\begin{xalignat*}{2}
			\point{\id^\ast_A}
			&= \CI_A;\mu_2(\sigma_l)  && \mbox{Lemma \ref{Lem:PointBij}}\\
			&= \CI_A. && \mbox{Lemma \ref{Lem:tauProps}(3)}
		\end{xalignat*}
		This implies $\id^\ast_A=\prel{\point{\id^\ast_A}}=\prel{\CI_A}=\id_A$ by Lemma \ref{Lem:PointBij}.
	\item Consider the following computation
		\begin{xalignat*}{2}
			\point{(R^\ast)^\ast}
			&= \point{R^\ast};\mu_2(\sigma_l) && \mbox{Lemma \ref{Lem:PointBij}}\\
			&= \point{R};\mu_2(\sigma_l);\mu_2(\sigma_l) && \mbox{Lemma \ref{Lem:PointBij}}\\
			&= \point{R};\mu_2(\sigma_l). && \mbox{Lemma \ref{Lem:tauProps}(6)}
		\end{xalignat*}
		We conclude $(R^\ast)^\ast=\prel{\point{(R^\ast)^\ast}}=\prel{\point{R};\mu_2(\sigma_l)}=R^\ast$.
	\item From the computation
		\begin{xalignat*}{2}
			\lefteqn{\point{(Q\sqcup R)^\ast}}\\
			&= \point{Q\sqcup R};\mu_2(\sigma_l)   && \mbox{Lemma \ref{Lem:PointBij}}\\
			&= (\point{Q}\olessthan\point{R});\join;\mu_2(\sigma_l)  && \mbox{Lemma \ref{Lem:PointOps}(1)}\\
			&= (\point{Q}\olessthan\point{R});(\id_1\otimes\mu_2(\sigma_l));(\rho\olessthan\Comp;\mu_2(\sigma_l));\Comp && \mbox{Lemma \ref{Lem:tauProps}(5)}\\
			&= (\point{Q}\olessthan\point{R};\mu_2(\sigma_l));(\rho\olessthan\Comp;\mu_2(\sigma_l));\Comp && \mbox{sharpness}\\
			&= ((\point{Q}\olessthan\point{R};\mu_2(\sigma_l));\rho\olessthan(\point{Q}\olessthan\point{R};\mu_2(\sigma_l));\Comp;\mu_2(\sigma_l));\Comp\nocomments\\
			&&& \mbox{Lemma \ref{Lem:Univ}(1)}\\
			&= (\point{R};\mu_2(\sigma_l)\olessthan(\point{Q}\olessthan\point{R};\mu_2(\sigma_l));\Comp;\mu_2(\sigma_l));\Comp && \mbox{Lemma \ref{Lem:Product}(2)}\\
			&= (\point{R^\ast}\olessthan(\point{Q}\olessthan\point{R^\ast});\Comp;\mu_2(\sigma_l));\Comp && \mbox{Lemma \ref{Lem:PointBij}}\\
			&= (\point{R^\ast}\olessthan\point{Q;R^\ast};\mu_2(\sigma_l));\Comp && \mbox{Lemma \ref{Lem:PointOps}(5)}\\
			&= (\point{R^\ast}\olessthan\point{(Q;R^\ast)^\ast});\Comp && \mbox{Lemma \ref{Lem:PointBij}}\\
			&= \point{R^\ast;(Q;R^\ast)^\ast} && \mbox{Lemma \ref{Lem:PointOps}(5)}
		\end{xalignat*}
		we obtain the assertion by Lemma \ref{Lem:PointBij}.
	\item From the computation
		\begin{xalignat*}{2}
			\point{R;R^\ast}
			&= (\point{R}\olessthan\point{R^\ast});\Comp && \mbox{Lemma \ref{Lem:PointOps}(5)}\\
			&= (\point{R}\olessthan\point{R};\mu_2(\sigma_l));\Comp && \mbox{Lemma \ref{Lem:PointBij}}\\
			&= \point{R}(\id_1\olessthan\mu_2(\sigma_l));\Comp && \mbox{Lemma \ref{Lem:Univ}(1)}\\
			&= \point{R};(\mu_2(\sigma_l)\olessthan\id_1);\Comp && \mbox{Lemma \ref{Lem:tauProps}(10)}\\	
			&= (\point{R};\mu_2(\sigma_l)\olessthan\point{R});\Comp && \mbox{Lemma \ref{Lem:Univ}(1)}\\
			&= (\point{R^\ast}\olessthan\point{R});\Comp && \mbox{Lemma \ref{Lem:PointBij}}\\
			&= \point{R^\ast;R} && \mbox{Lemma \ref{Lem:PointOps}(5)}		
		\end{xalignat*}
		we obtain the assertion by Lemma \ref{Lem:PointBij}.\qed
\end{enumerate}
\end{proof}

The main  theorem of this section now summarizes the results and shows that $R^\ast$ is indeed the reflexive, transitive closure of $R$.

\begin{theorem}\label{Th:Trans}
Let $R:A\to A$ be a relation. Then $R^\ast$ is the smallest relation that is reflexive, transitive and contains $R$. Furthermore, we have $\id_A\sqcup R^\ast;R=R^\ast$.
\end{theorem}

\begin{proof}
First we note that $\mu_2((\point{R}\otimes\id);\sigma_l)=\point{R};\mu_2(\sigma_l)$ by the left fusion rule from which we conclude $\point{R^\ast}=\mu_2((\point{R}\otimes\id);\sigma_l)$ by Lemma \ref{Lem:PointBij}. That $R^\ast$ is reflexive, transitive and contains $R$ was already shown in Lemma \ref{Lem:Trans}(1-3). Now suppose $S:A\to A$ is reflexive, transitive and $R\sqsubseteq S$. From $\id_A\sqcup S;R\sqsubseteq\id_A\sqcup S;S$ we obtain $\point{\id_A\sqcup S;S}\sqsubseteq\point{\id_A\sqcup S;R};\Omega$ using Lemma \ref{Lem:PointBij2}(1). This implies
\begin{xalignat*}{2}
	\point{S}
	&= \point{\id_A\sqcup S;S} && \mbox{assumption}\\
	&= \point{\id_A\sqcup S;R};\Omega && \mbox{see above}\\
	&= (\point{\id_A}\olessthan\point{S;R});\join;\Omega && \mbox{Lemma \ref{Lem:PointOps}(1)}\\
	&= (\CI_A\olessthan(\point{S}\olessthan\point{R});\Comp);\join;\Omega && \mbox{Lemma \ref{Lem:PointOps}(5)}\\
	&= (\CI_A\olessthan(\point{R}\olessthan\point{S});\swap;\Comp);\join;\Omega && \mbox{Lemma \ref{Lem:SwapETC}(6)}\\	
	&= (\Top_{11};\CI_A\olessthan(\point{R}\olessthan\point{S});\swap;\Comp);\join;\Omega && \Top_{11}=\id_1\\	
	&= (\point{R}\olessthan\point{S});\Lambda((\Top_2;\CI_A\olessthan\swap;\Comp);(\pi;\trans{\epsi}\sqcup\rho;\trans{\epsi}));\Omega && \mbox{Lemma \ref{Lem:SyqEpsProps}(3)}\\		
	&= (\point{R}\olessthan\point{S});\Lambda(\Top_2;\CI_A;\trans{\epsi}\sqcup\swap;\Comp;\trans{\epsi});\Omega && \mbox{Lemma \ref{Lem:Product}(2)}\\
	&= (\point{R}\olessthan\point{S});\Lambda(\Top_2;\vect{\id_A}\sqcup\swap;(\trans{\epsi}\otimes\trans{\epsi});\comp);\Omega && \mbox{Lemma \ref{Lem:SyqEpsProps}(2)}\\
	&= (\point{R}\olessthan\point{S});\Lambda(\Top_2;\vect{\id_A}\sqcup(\trans{\epsi}\otimes\trans{\epsi});\swap;\comp);\Omega && \mbox{Lemma \ref{Lem:SwapETC}(6)}\\
	&= (\point{R}\olessthan\point{S});\sigma_l;\Omega\\	
	&= (\id\olessthan\point{S});(\point{R}\otimes\id);\sigma_l;\Omega && \mbox{sharpness}
\end{xalignat*}
Using fixed point induction we obtain $\point{S}\sqsubseteq\mu_2((\point{R}\otimes\id);\sigma_l);\Omega=\point{R};\mu_2(\sigma_l);\Omega$. This implies $R^\ast=\prel{\point{R};\mu_2(\sigma_l)}\sqsubseteq S$ by Lemma \ref{Lem:PointBij2}(2). For the remaining assertion we compute
\begin{xalignat*}{2}
	\point{R^\ast}
	&= (\id\olessthan\point{R^\ast});(\point{R}\otimes\id);\sigma_l && \mbox{fixed point}\\	
	&= (\point{R}\olessthan\point{R^\ast});\sigma_l && \mbox{sharpness}\\
	&= \Lambda((\point{R}\olessthan\point{R^\ast});(\Top_2;\vect{\id_A}\sqcup(\trans{\epsi}\otimes\trans{\epsi});\swap;\comp)) && \mbox{Lemma \ref{Lem:SyqEpsProps}(3)}\\
	&= \Lambda(\Top_{11};\vect{\id_A}\sqcup(\point{R}\olessthan\point{R^\ast});(\trans{\epsi}\otimes\trans{\epsi});\swap;\comp)\\	
	&= \Lambda(\vect{\id_A}\sqcup(\point{R}\olessthan\point{R^\ast});(\trans{\epsi}\otimes\trans{\epsi});\swap;\comp) && \Top_{11}=\id_1\\
	&= \Lambda(\vect{\id_A}\sqcup(\point{R};\trans{\epsi}\olessthan\point{R^\ast};\trans{\epsi});\swap;\comp) && \mbox{sharpness}\\
	&= \Lambda(\vect{\id_A}\sqcup(\vect{R}\olessthan\vect{R^\ast});\swap;\comp) && \mbox{Lemma \ref{Lem:SyqEpsProps}(2)}\\
	&= \Lambda(\vect{\id_A}\sqcup(\vect{R^\ast}\olessthan\vect{R});\comp) && \mbox{Lemma \ref{Lem:SwapETC}(6)}\\
	&= \Lambda(\vect{\id_A}\sqcup\vect{R^\ast;R}) && \mbox{Lemma \ref{Lem:VectOps}(5)}\\	
	&= \Lambda(\vect{\id_A\sqcup R^\ast;R}) && \mbox{Lemma \ref{Lem:VectOps}(1)}\\
	&= \point{\id_A\sqcup R^\ast;R},
\end{xalignat*}
from which we conclude $\id_A\sqcup R^\ast;R=R^\ast$ by Lemma \ref{Lem:PointBij}.\qed
\end{proof}

\section{Natural Numbers}

In this section, we wold like to apply our theory to the natural numbers. In particular, we will prove the so-called Dedekind recursion theorem \cite{Dedekind88}. This theorem has been shown in the context of abstract relations before \cite{Berghammer20}. The proof in \cite{Berghammer20} is formulated in heterogeneous relation algebras and uses the completeness of the lattice of relations. Furthermore, the proof uses external natural numbers and external induction on the fixed point iteration. The proof presented in Lemma \ref{Lem:NMaps}(4) below is done in arbitrary Heyting categories with relational products and powers and does neither require completeness of the lattice of relations nor any external natural numbers or principle of induction.

The second application in this section is the definition of the natural order on the natural numbers as the reflexive, transitive closure of the successor function. We will show that the order is linear.

But first we will discuss some equivalent formulations of the principle of induction for natural numbers.

\begin{lemma}\label{Lem:ExternalInduction}
Let $N$ be an object, $z:1\to N$ a point, and $s:N\to N$ an injective map. Then the following properties are equivalent:
\begin{enumerate}
    \item $\id_A\sqcap(\rres{R}{(\Top_{A1};z\sqcup R;s)})\sqsubseteq\rres{R}{\Top_{AN}}$ for all objects $A$ and relations $R:A\to N$.
    \item $\id_{{\mathcal P}(N)}\sqcap(\rres{\trans{\epsi}}{(\Top_{{\mathcal P}(N)1};z\sqcup\trans{\epsi};s)})\sqsubseteq\rres{\trans{\epsi}}{\Top_{{\mathcal P}(N)N}}$.
    \item $z\sqcup v;s\sqsubseteq v$ implies $v=\Top_{1N}$ for all vectors $v:1\to N$.
    \item $\Top_{A1};z\sqcup R;s\sqsubseteq R$ implies $R=\Top_{AN}$ for all objects $A$ and relations $R:A\to N$.
    \item $z;\trans{\pi}\sqcup v;(s\otimes\id_A)\sqsubseteq v$ implies $v=\Top_{1N\times A}$ for all objects $A$ and vectors $v:1\to N\times A$.
\end{enumerate}
\end{lemma}

\begin{proof}
\begin{description}
    \item[{\rm (1)$\Rightarrow$(2):}] (2) is a special case of (1) by choosing $A={\mathcal P}(N)$ and $R=\trans{\epsi}$.
    \item[{\rm (2)$\Rightarrow$(3):}] Assume $z\sqcup v;s\sqsubseteq v$. Then we have
        \begin{xalignat*}{2}
            \lefteqn{\trans{\syq{\trans{v}}{\epsi}};\syq{\trans{v}}{\epsi};(\Top_{{\mathcal P}(N)1};z\sqcup\trans{\epsi};s)}\\
            &= \trans{\syq{\trans{v}}{\epsi}};\syq{\trans{v}}{\epsi};\trans{\epsi};(\Top_{N1};z\sqcup s) && \mbox{Lemma \ref{Lem:Basics}(2)}\\
            &= \syq{\epsi}{\trans{v}};v;(\Top_{N1};z\sqcup s)\\
            &= \syq{\epsi}{\trans{v}};(\Top_{11};z\sqcup v;s) && \mbox{Lemma \ref{Lem:Basics}(2)}\\
            &= \syq{\epsi}{\trans{v}};(z\sqcup v;s) && \Top_{11}=\id_1\\
            &\sqsubseteq \syq{\epsi}{\trans{v}};v && \mbox{assumption}\\
            &\sqsubseteq \trans{\epsi},
        \end{xalignat*}
        which immediately implies $\trans{\syq{\trans{v}}{\epsi}};\syq{\trans{v}}{\epsi}\sqsubseteq\rres{\trans{\epsi}}{(\Top_{{\mathcal P}(N)1};z\sqcup\trans{\epsi};s)}$.
        Since $\syq{\trans{v}}{\epsi}$ is univalent we obtain
        \begin{xalignat*}{2}
            \trans{\syq{\trans{v}}{\epsi}};\syq{\trans{v}}{\epsi}
            &\sqsubseteq \id_{{\mathcal P}(N)}\sqcap(\rres{\trans{\epsi}}{(\Top_{{\mathcal P}(N)1};z\sqcup\trans{\epsi};s)}) && \mbox{see above}\\
            &\sqsubseteq \rres{\trans{\epsi}}{\Top_{{\mathcal P}(N)N}} && \mbox{by (2)}
        \end{xalignat*}
        This implies
        \begin{xalignat*}{2}
            \Top_{1N}
            &= \syq{\trans{v}}{\epsi};\Top_{{\mathcal P}(N)N} && \mbox{total}\\
            &\sqsubseteq \syq{\trans{v}}{\epsi};\trans{\syq{\trans{v}}{\epsi}};\syq{\trans{v}}{\epsi};\Top_{{\mathcal P}(N)N} && \mbox{Lemma \ref{Lem:Basics}(1)}\\
            &\sqsubseteq \syq{\trans{v}}{\epsi};(\rres{\trans{\epsi}}{\Top_{{\mathcal P}(N)N}});\Top_{{\mathcal P}(N)N} && \mbox{see above}\\
            &\sqsubseteq \syq{\trans{v}}{\epsi};\trans{\epsi}\\
            &= v.
        \end{xalignat*}
    \item[{\rm (3)$\Rightarrow$(4):}] Assume $\Top_{A1};z\sqcup R;s\sqsubseteq R$. Then $\lres{\Top_{A1}}{R}:1\to N$ is a vector and we have
        \begin{xalignat*}{2}
            \Top_{A1};(z\sqcup(\lres{\Top_{A1}}{R});s)
            &= \Top_{A1};z\sqcup\Top_{A1};(\lres{\Top_{A1}}{R});s\\
            &\sqsubseteq \Top_{A1};z\sqcup R;s\\
            &\sqsubseteq R, && \mbox{assumption}
        \end{xalignat*}
        which immediately implies $z\sqcup(\lres{\Top_{A1}}{R});s\sqsubseteq\lres{\Top_{A1}}{R}$. From (3) we obtain
        $\Top_{1N}=\lres{\Top_{A1}}{R}$, and, hence, $\Top_{AN}=\Top_{A1};\Top_{1N}\sqsubseteq\Top_{A1};(\lres{\Top_{A1}}{R})\sqsubseteq R$.
    \item[{\rm (4)$\Rightarrow$(5):}] First of all, we have
        \begin{xalignat*}{2}
            \vect{\trans{z};\Top_{1A}}
            &= \Top_{1N};(\id_N\olessthan\trans{z};\Top_{1A})\\
            &= \Top_{1A};(\Top_{A1};z;\trans{\pi}\sqcap\trans{\rho}) && \mbox{(*)}\\
            &= \Top_{11};z;\trans{\pi}\sqcap\Top_{1A};\trans{\rho} && \mbox{Lemma \ref{Lem:Basics}(2)}\\
            &= z;\trans{\pi}, && \mbox{$\Top_{11}=\id_1$ and $\rho$ total}\\
            \vect{\trans{s};\rel{v}}
            &= \vect{\trans{\rel{v}};s};\swap && \mbox{Lemma \ref{Lem:VectOps}(4)}\\
            &= \Top_{1A};(\id_A\olessthan\trans{\rel{v}};s);\swap\\
            &= \Top_{1A};(\id_A\olessthan\trans{\rel{v}});(\id_A\otimes s);\swap\\
            &= \vect{\trans{\rel{v}}};(\id_A\otimes s);\swap && \mbox{(*)}\\
            &= \vect{\rel{v}};\swap;(\id_A\otimes s);\swap && \mbox{Lemma \ref{Lem:VectOps}(4)}\\
            &= v;\swap;(\id_A\otimes s);\swap && \mbox{Lemma \ref{Lem:VectBij}}\\
            &= v;(s\otimes\id_A).
        \end{xalignat*}
        Now, assume $z;\trans{\pi}\sqcup v;(s\otimes\id_A)\sqsubseteq v$. Then we have
        \begin{xalignat*}{2}
            \lefteqn{\Top_{A1};z\sqcup\trans{\rel{v}};s}\\
            &= \rel{\vect{\trans{(\trans{z};\Top_{1A}\sqcup\trans{s};\rel{v})}}} && \mbox{Lemma \ref{Lem:VectBij}}\\
            &= \rel{\vect{\trans{z};\Top_{1A}\sqcup\trans{s};\rel{v}};\swap} && \mbox{Lemma \ref{Lem:VectOps}(4)}\\
            &= \rel{(\vect{\trans{z};\Top_{1A}}\sqcup\vect{\trans{s};\rel{v}});\swap} && \mbox{Lemma \ref{Lem:VectOps}(1)}\\
            &= \rel{(z;\trans{\pi}\sqcup v;(s\otimes\id_A));\swap} && \mbox{see above}\\
            &\sqsubseteq \rel{v;\swap} && \mbox{assumption and Lemma \ref{Lem:VectBij}}\\
            &= \rel{\vect{\rel{v}};\swap} && \mbox{Lemma \ref{Lem:VectBij}}\\
            &= \rel{\vect{\trans{\rel{v}}}} && \mbox{Lemma \ref{Lem:VectOps}(4)}\\
            &= \trans{\rel{v}}. && \mbox{Lemma \ref{Lem:VectBij}}
        \end{xalignat*}
        From (4) we conclude $\Top_{AN}=\trans{\rel{v}}$, and, hence,
        \begin{xalignat*}{2}
            \Top_{1N\otimes A}
            &= (\Top_{1N};\trans{\pi}\sqcap\Top_{1A};\trans{\rho}) && \mbox{$\pi, \rho$ total}\\
            &= \Top_{1N};(\trans{\pi}\sqcap\Top_{NA};\trans{\rho}) && \mbox{Lemma \ref{Lem:Basics}(2)}\\
            &= \vect{\Top_{NA}}\\
            &= \vect{\rel{v}} && \mbox{see above}\\
            &= v. && \mbox{Lemma \ref{Lem:VectBij}}
        \end{xalignat*}
    \item[{\rm (5)$\Rightarrow$(1):}] Suppose $R:A\to N$. With the abbreviation $i:=\id_A\sqcap(\rres{R}{(\Top_{A1};z\sqcup R;s)})$
        we obtain
        \begin{xalignat*}{2}
            \lefteqn{z;\trans{\pi}\sqcup\vect{\trans{R};i};(s\otimes\id_A)}\\
            &= z;\trans{\pi}\sqcup\Top_{1N}(\id_N\olessthan\trans{R};i);(s\otimes\id_A)\\
            &= z;\trans{\pi}\sqcup\Top_{1A}(s\olessthan\trans{R};i)\\
            &= z;\trans{\pi}\sqcup\Top_{1N}(\id_N\olessthan\trans{s};\trans{R};i) && \mbox{(*)}\\
            &= z;\trans{\pi}\sqcup\vect{\trans{s};\trans{R};i}\\
            &= \vect{\trans{z};\Top_{1A}}\sqcup\vect{\trans{s};\trans{R};i} && \mbox{previous}\\
            &= \vect{\trans{z};\Top_{1A}\sqcup\trans{s};\trans{R};i} && \mbox{Lemma \ref{Lem:VectOps}(1)}\\
            &= \vect{(\trans{z};\Top_{1A}\sqcup\trans{s};\trans{R});i} && \mbox{Lemma \ref{Lem:Basics}(2)}\\
            &= \vect{(\trans{z};\Top_{1A}\sqcup\trans{s};\trans{R});\trans{i};i} && \mbox{Lemma \ref{Lem:PartId}(2)\&(3)}\\
            &\sqsubseteq \vect{(\trans{z};\Top_{1A}\sqcup\trans{s};\trans{R});\trans{(\rres{R}{(\Top_{A1};z\sqcup R;s)})};i} && \mbox{Lemma \ref{Lem:VectBij}}\\
            &= \vect{(\trans{z};\Top_{1A}\sqcup\trans{s};\trans{R});(\lres{(\trans{z};\Top_{1N}\sqcup\trans{s};\trans{R})}{\trans{R}});i}\\
            &= \vect{\trans{R};i}. && \mbox{Lemma \ref{Lem:VectBij}}
        \end{xalignat*}
        From (5) we conclude $\Top_{1N\times A}=\vect{\trans{R};i}$. This implies
        \begin{xalignat*}{2}
            \Top_{NA}
            &= \rel{\vect{\Top_{NA}}} && \mbox{Lemma \ref{Lem:VectBij}}\\
            &= \rel{\Top_{1N};(\trans{\pi}\sqcap\Top_{NA};\trans{\rho})}\\
            &= \rel{\Top_{1N};\trans{\pi}\sqcap\Top_{1N};\trans{\rho}} && \mbox{Lemma \ref{Lem:Basics}(2)}\\
            &= \rel{\Top_{1N\otimes A}} && \mbox{$\pi, \rho$ total}\\
            &= \rel{\vect{\trans{R};i}} && \mbox{see above}\\
            &= \trans{R};i. && \mbox{Lemma \ref{Lem:VectBij}}
        \end{xalignat*}
        From this we obtain $i;\Top_{AN}\sqsubseteq i;i;R\sqsubseteq R$ so that we conclude
        $\id_A\sqcap(\rres{R}{(\Top_{A1};z\sqcup R;s)})=i\sqsubseteq\rres{R}{\Top_{AN}}$.\qed
\end{description}
\end{proof}

If $N$ are the natural numbers, $z$ the point representing the number $0$, and $s$ the successor function, then (3) of the previous lemma is
an immediate translation of the induction principle for natural numbers. The relational formulation says that if a subset $v$ of the natural
numbers contains $0$ and for every element of $v$ also its successor, then $v$ is the set of all natural numbers. (4) and (5) are parameterized versions
of (3). (1) expresses the induction principle as a universally quantified equation, and (4) as a plain equation, i.e., without a universal quantification.

\begin{definition}
An object $N$ together with a relation $s:N\to N$ is called a natural number object iff
\begin{enumerate}
    \item $s$ is an injective map.
    \item $z$ is a point with $z;\trans{s}=\Bot_{1N}$.
    \item $\id_{{\mathcal P}(N)}\sqcap(\rres{\trans{\epsi}}{(\trans{\epsi};(\Top_{{\mathcal P}(N)1};z\sqcup s))})\sqsubseteq\rres{\trans{\epsi}}{\Top_{{\mathcal P}(N)N}}$.
\end{enumerate}
\end{definition}

The following lemma collects some basic properties of the natural numbers.

\begin{lemma}\label{Lem:NatBasics}
Let $N$ be a natural number object. Then we have:
\begin{enumerate}
    \item $z\sqcup\Top_{1N};s=\Top_{1N}$.
    \item $\trans{z};z\sqcup\trans{s};s=\id_{N}$.
    \item $z=\rres{\Bot_{1N}}{\trans{s}}$.
\end{enumerate}
\end{lemma}

\begin{proof}
\begin{enumerate}
    \item First we have $z\sqcup(z\sqcup\Top_{1N};s);s\sqsubseteq z\sqcup\sqcup\Top_{1N};s$
        so that we obtain $z\sqcup\Top_{1N};s=\Top_{1N}$ from Lemma \ref{Lem:ExternalInduction}(3).
    \item We immediately compute
        \begin{xalignat*}{2}
            \id_N
            &= \id_N\sqcap\Top_{NN}\\
            &= \id_N\sqcap\Top_{N1};\Top_{1N} && \mbox{$\Top_{N1}$ total}\\
            &= \id_N\sqcap\Top_{N1};(z\sqcup\Top_{1N};s) && \mbox{by (1)}\\
            &= \id_N\sqcap(\Top_{N1};z\sqcup\Top_{NN};s) && \mbox{Lemma \ref{Lem:Basics}(2)}\\
            &= (\id_N\sqcap\Top_{N1};z)\sqcup(\id_N\sqcap\Top_{NN};s)\\
            &= (\id_N\sqcap\trans{z};z)\sqcup(\id_N\sqcap\trans{s};s)\\
            &= \trans{z};z\sqcup\trans{s};s. && \mbox{$z,s$ univalent}
        \end{xalignat*}
    \item For the inclusion $\sqsupseteq$ we compute
        \begin{xalignat*}{2}
            \rres{\Bot_{1N}}{\trans{s}}
            &= (\rres{\Bot_{1N}}{\trans{s}});(\trans{z};z\sqcup\trans{s};s) && \mbox{by (2)}\\
            &\sqsubseteq (\rres{\Bot_{1N}}{\trans{s}});\trans{z};z\sqcup(\rres{\Bot_{1N}}{\trans{s}});\trans{s};s\\
            &\sqsubseteq (\rres{\Bot_{1N}}{\trans{s}});\trans{z};z\sqcup\Bot_{1N};s\\
            &= (\rres{\Bot_{1N}}{\trans{s}});\trans{z};z\\
            &\sqsubseteq \Top_{11};z\\
            &= z. && \Top_{11}=\id_1
        \end{xalignat*}
        The opposite inclusion follows immediately from $z;\trans{s}=\Bot_{1N}$.\qed
\end{enumerate}
\end{proof}

The Dedekind recursion theorem shows the existence of a unique map $h:N\to A$ defined by the two properties $h(0)=x$ and $h(n+1)=f(h(n))$ for a given $x\in A$ and a map $f:A\to A$ by recursion. In order to prove this theorem relation algebraically we model $x$ by a point $x:1\to A$, obtain the operation $\tau_{x,f}(X)=\trans{z};x\sqcup\trans{s};X;f$. Then $h$ is the smallest, actually the unique, fixed point of $\tau_{x,f}$. For our consideration we will allow arbitrary relations instead of points and maps so that we will consider the operation $\tau_{v,R}(X)=\trans{z};v\sqcup\trans{s};X;R$ where $v:1\to A$ and $R:A\to A$. The first step in our approach is to compute an internal version of $\tau_{v,R}$. In the remainder of this section we will omit the indices of $\tau$, simply write $\Top$ and $\id$ instead of  $\Top_{{\mathcal P}(N\times A)1}$ and $\id_{{\mathcal P}(N\times A)}$, and obtain
\begin{xalignat*}{2}
	\lefteqn{\point{\tau(X)}}\\
	&= (\point{\trans{z};v}\olessthan\point{\trans{s};X;R});\join && \mbox{Lemma \ref{Lem:PointOps}(1)}\\	
	&= ((\point{\trans{z}}\olessthan\point{v});\Comp\olessthan((\point{\trans{s}}\olessthan\point{X});\Comp\olessthan\point{R});\Comp);\join && \mbox{Lemma \ref{Lem:PointOps}(5)}\\
	&= ((\point{z};\Swap\olessthan\point{v});\Comp\olessthan((\point{s};\Swap\olessthan\point{X});\Comp\olessthan\point{R});\Comp);\join\nocomments\\
	& && \mbox{Lemma \ref{Lem:PointOps}(4)}\\
	&= ((\point{z};\Swap\olessthan\point{v});\Comp\olessthan((\Top_{11};\point{s};\Swap\olessthan\point{X});\Comp\olessthan\point{R});\Comp);\join\nocomments\\
	& && \Top_{11}=\id_1\\
	&= ((\point{z};\Swap\olessthan\point{v});\Comp\olessthan(\point{X};(\Top;\point{s};\Swap\olessthan\id);\Comp\olessthan\point{R});\Comp);\join\nocomments\\
	& && \mbox{Lemma \ref{Lem:Basics}(2)}\\
	&= ((\point{z};\Swap\olessthan\point{v});\Comp\olessthan\point{X};((\Top;\point{s};\Swap\olessthan\id);\Comp\olessthan\Top;\point{R});\Comp);\join\nocomments\\
	& && \mbox{as above}\\
	&= \point{X};(\Top;(\point{z};\Swap\olessthan\point{v});\Comp\olessthan((\Top;\point{s};\Swap\olessthan\id);\Comp\olessthan\Top;\point{R});\Comp);\join\nocomments\\
	&&& \mbox{as above}\\
	&= \point{X};\sigma
\end{xalignat*}
where we define $\sigma:{\mathcal P}(N\times A)\to{\mathcal P}(N\times A)$ as indicated. Using the internal fixed point theorem (Theorem \ref{Th:FixedPointTheorem}) we obtain the least fixed point of $\sigma$ and define $S:N\to A$ by $S:=\prel{\mu(\sigma)}$.

\begin{lemma}\label{Lem:Sfp}
$S$ is a fixed point of $\tau$. Furthermore, $\tau(Q)\sqsubseteq Q$ implies $S\sqsubseteq Q$, i.e., $S$ is the least (pre)-fixed point of $\tau$.
\end{lemma}

\begin{proof}
The fact that $S$ is a fixed point of $\tau$ is shown by
\begin{xalignat*}{2}
	\tau(S)
	&= \prel{\point{\tau(S)}} && \mbox{Lemma \ref{Lem:PointBij}}\\
	&= \prel{\point{S};\sigma} && \mbox{computation above}\\	
	&= \prel{\point{\prel{\mu(\sigma)}};\sigma}\\	
	&= \prel{\mu(\sigma);\sigma} && \mbox{Lemma \ref{Lem:PointBij}}\\	
	&= \prel{\mu(\sigma)} && \mbox{Theorem \ref{Th:FixedPointTheorem}}\\
	&= S.
\end{xalignat*}
Now, suppose $\tau(Q)\sqsubseteq Q$ and compute
\begin{xalignat*}{2}
	\point{Q}
	&\sqsubseteq \point{\tau(Q)};\Omega && \mbox{Lemma \ref{Lem:PointBij2}(1)}\\
	&= \point{Q};\sigma;\Omega. && \mbox{computation above}
\end{xalignat*}
The principle of fixed point induction (Theorem \ref{Th:FixedPointTheorem}, unary case) now implies $\point{Q}\sqsubseteq\mu(\sigma);\Omega$. Using Lemma \ref{Lem:PointBij2}(2) we get $S=\prel{\mu(\sigma)}\sqsubseteq\prel{\point{Q}}=Q$.\qed
\end{proof}

Now, we are ready to show some properties of $S$. Please note that (4) is actually the Dedekind recursion theorem.

\begin{lemma}\label{Lem:NMaps}
Let $N$ be a natural number object, $v:1\to A$, $R:A\to A$, and $S$ as defined above. Then we have:
\begin{enumerate}
    \item $z;S=v$ and $s;S=S;R$.
    \item If $v$ and $R$ are total, then so is $S$.
    \item If $v$ and $R$ are univalent, then so is $S$.
    \item If $v$ and $R$ are maps, then $S$ is the unique map $f$ with $z;f=v$ and $s;f=f;R$.
\end{enumerate}
\end{lemma}

\begin{proof}
\begin{enumerate}
    \item First, we have
        \begin{xalignat*}{2}
            z;S
            &= z;\tau(S) && \mbox{Lemma \ref{Lem:Sfp}}\\
            &= z;(\trans{z};v\sqcup\trans{s};S;R)\\
            &= z;\trans{z};v\sqcup z;\trans{s};S;R)\\
            &= z;\trans{z};v && \mbox{Lemma \ref{Lem:NatBasics}(2)}\\
            &= v. && \mbox{$z$ total and injective}
        \end{xalignat*}
        The second equation follows from
        \begin{xalignat*}{2}
            s;S
            &= s;\tau(S) && \mbox{Lemma \ref{Lem:Sfp}}\\
            &= s;(\trans{z};v\sqcup\trans{s};S;R)\\
            &= s;\trans{z};v\sqcup s;\trans{s};S;R)\\
            &= s;\trans{s};S;R && \mbox{Lemma \ref{Lem:NatBasics}(2)}\\
            &= S;R. && \mbox{$s$ total and injective}
        \end{xalignat*}
    \item First, we have
        \begin{xalignat*}{2}
            z\sqcup\Top_{1A};\trans{S};s
            &= \Top_{11};z\sqcup\Top_{1A};\trans{S};s\\
            &= \Top_{1A};\trans{v};z\sqcup\Top_{1A};\trans{R};\trans{S};s && \mbox{$R$ and $v$ total}\\
            &= \Top_{1A};(\trans{v};z\sqcup\trans{R};\trans{S};s)\\
            &= \Top_{1A};\trans{(\trans{z};v\sqcup\trans{s};S;R)}\\
            &= \Top_{1A};\trans{\tau(S)}\\
            &= \Top_{1A};\trans{S} && \mbox{Lemma \ref{Lem:Sfp}}
        \end{xalignat*}
        so that we conclude from the external induction (Lemma \ref{Lem:ExternalInduction}(4)) $\Top_{1N}\sqsubseteq\Top_{1A};\trans{S}$, i.e., $S$ is total.
    \item First, we have
        \begin{xalignat*}{2}
            z;(S\olessthan S)
            &= z;S;\trans{\pi}\sqcap z;S;\trans{\rho} && \mbox{$z$ univalent}\\
            &= v;\trans{\pi}\sqcap v;\trans{\rho} && \mbox{by (1)}\\
            &= v;(\id_A\olessthan\id_A) && \mbox{$v$ univalent}\\
            &\sqsubseteq \Top_{1A};(\id_A\olessthan\id_A)
        \end{xalignat*}
        from which we obtain $z\sqsubseteq\rres{(\Top_{1A};(\id_A\olessthan\id_A))}{(S\olessthan S)}$.
        Now, we compute
        \begin{xalignat*}{2}
            s;(S\olessthan S)
            &= s;S;\trans{\pi}\sqcap s;S;\trans{\rho} && \mbox{$s$ univalent}\\
            &= S;R;\trans{\pi}\sqcap S;R;\trans{\rho} && \mbox{by (1)}\\
            &= S;R\olessthan S;R\\
            &= (S\olessthan S);(R\otimes R) && \mbox{sharpness}
        \end{xalignat*}
        so that we obtain
        \begin{xalignat*}{2}
            \lefteqn{(\rres{(\Top_{1A};(\id_A\olessthan\id_A))}{(S\olessthan S)});s;(S\olessthan S)}\\
            &\sqsubseteq (\rres{(\Top_{1A};(\id_A\olessthan\id_A))}{(S\olessthan S)});(S\olessthan S);(R\otimes R) && \mbox{see above}\\
            &\sqsubseteq \Top_{1A};(\id_A\olessthan\id_A);(R\otimes R)\\
            &= \Top_{1A};(R\olessthan R) && \mbox{sharpness}\\
            &= \Top_{1A};R;(\id_A\olessthan\id_A) && \mbox{$R$ univalent}\\
            &\sqsubseteq \Top_{1A};(\id_A\olessthan\id_A).
        \end{xalignat*}
        This implies $(\rres{(\Top_{1A};(\id_A\olessthan\id_A))}{(S\olessthan S)});s\sqsubseteq\rres{(\Top_{1A};(\id_A\olessthan\id_A))}{(S\olessthan S)}$.
        Together with the first calculation we have $z\sqcup(\rres{(\Top_{1A};(\id_A\olessthan\id_A))}{(S\olessthan S)});s\sqsubseteq\rres{(\Top_{1A};(\id_A\olessthan\id_A))}{(S\olessthan S)}$
        so that we conclude from the external induction (Lemma \ref{Lem:ExternalInduction}(4)) $\Top_{1N}=\rres{(\Top_{1A};(\id_A\olessthan\id_A))}{(S\olessthan S)}=\rres{\vect{\id_A}}{(S\olessthan S)}$. Now, that $S$ is univalent follows from Lemma \ref{Lem:UniChar}.
    \item From (1)-(3) we conclude that $S$ is a map with $z;S=v$ and $s;S=S;R$. Now assume that $f:N\to A$ is another map with $z;f=v$ and $s;f=f;R$.
        Then we have
        \begin{xalignat*}{2}
            \tau(f)
            &= \trans{z};v\sqcup\trans{s};f;R\\
            &= \trans{z};z;f\sqcup\trans{s};s;f && \mbox{see above}\\
            &= f, && \mbox{$z$ and $s$ total and injective}
        \end{xalignat*}
        i.e., $f$ is a fixed point of $\tau$. This implies $S\sqsubseteq f$ by Lemma \ref{Lem:Sfp}. This inclusion is in fact an
        equation by Lemma \ref{Lem:Maps}(2).\qed
\end{enumerate}
\end{proof}

The Dedekind recursion theorem has the following consequence.

\begin{theorem}
A natural number object is unique (up to isomorphism).
\end{theorem}

\begin{proof}
Suppose $(N_1,z_1,s_1)$ and $(N_2,z_2,s_2)$ are two natural number objects. Then $S_1=\prel{\mu(\sigma_1)}:N_1\to N_2$ and $S_2=\prel{\mu(\sigma_2)}:N_2\to N_1$
with $\tau_1(X)=\trans{z}_1;z_2\sqcup\trans{s}_1;X;s_2$ and $\tau_2(X)=\trans{z}_2;z_1\sqcup\trans{s}_2;X;s_1$ and $\sigma_1$ and $\sigma_2$ as derived above are the unique maps $f$ resp.\ $g$ satisfying $z_1;f=z_2$ and $s_1;f=f;s_2$ resp.\ $z_2;g=z_1$ and $s_2;g=g;s_1$ by Lemma \ref{Lem:NMaps}(4). We get
\begin{xalignat*}{2}
    z_1;S_1;S_2
    &= z_2;S_2\\
    &= z_1,\\
    s_1;S_1;S_2
    &= S_1;s_2;S_2\\
    &= S_1;S_2;s_2,
\end{xalignat*}
i.e., $S_1;S_2$ is a map satisfying the two properties above. However, $\id_{N_1}$ is also such a map so that Lemma \ref{Lem:NMaps}(4) implies
$S_1;S_2=\id_{N_1}$. $S_2;S_1=\id_{N_2}$ is shown analogously.\qed
\end{proof}

The natural order on the natural numbers can be defined as the reflexive, transitive closure of the successor map. As a last example we would like to show that $s^\ast$ is indeed a linear order. 

First, we have collected some basic properties of $s^\ast$ in the following lemma. 

\begin{lemma}\label{Lem:SastBasics}
Let $N$ be a natural number object, and $s^\ast$ be the reflexive, transitive closure of $s$. Then we have:
\begin{enumerate}
    \item $z;s^\ast=\Top_{1N}$.
    \item $z;\trans{s^\ast}=z$.
    \item $z;(s^\ast\sqcap\trans{s^\ast})=z$.
    \item $s;(s^\ast\sqcap\trans{s^\ast})=(s^\ast\sqcap\trans{s^\ast});s$.
    \item $(s^\ast\sqcup\trans{s^\ast});s\sqsubseteq s^\ast\sqcup\trans{s^\ast}$.
\end{enumerate}
\end{lemma}

\begin{proof}
\begin{enumerate}
    \item From the computation
        \begin{xalignat*}{2}
            z\sqcup z;s^\ast;s
            &= z;(\id_N\sqcup s^\ast;s)\\
            &= z;s^\ast && \mbox{Theorem \ref{Th:Trans}}
        \end{xalignat*}
        and the induction principle (Lemma \ref{Lem:ExternalInduction}(3)) we obtain the assertion.
    \item We immediately obtain
        \begin{xalignat*}{2}
            z;\trans{s^\ast}
            &= z;\trans{(\id_N\sqcup s^\ast;s)} &&  \mbox{Theorem \ref{Th:Trans}}\\
            &= z;(\id_N\sqcup \trans{s};\trans{s^\ast})\\
            &= z;\sqcup z;\trans{s};\trans{s^\ast}  && \mbox{Lemma \ref{Lem:Maps}(1)}\\
            &= z.
        \end{xalignat*}
    \item This follows immediately from (1) and (2) since $z$ is a map.
    \item We immediately obtain
        \begin{xalignat*}{2}
            s;(s^\ast\sqcap\trans{s^\ast})
            &= s;s^\ast\sqcap s;\trans{s^\ast} && \mbox{Lemma \ref{Lem:Maps}(1)}\\
            &= s^\ast;s\sqcap s;\trans{s^\ast} && \mbox{Lemma \ref{Lem:Trans}(8)}\\
            &= (s^\ast\sqcap s;\trans{s^\ast};\trans{s});s && \mbox{Lemma \ref{Lem:Maps}(3)}\\
            &= (s^\ast\sqcap s;\trans{(s;s^\ast)});s\\
            &= (s^\ast\sqcap s;\trans{(s^\ast;s)});s && \mbox{Lemma \ref{Lem:Trans}(8)}\\
            &= (s^\ast\sqcap s;\trans{s};\trans{s^\ast});s\\
            &= (s^\ast\sqcap\trans{s^\ast});s. && \mbox{$s$ total \& injective}
        \end{xalignat*}
    \item The following computation
        \begin{xalignat*}{2}
            (s^\ast\sqcup\trans{s^\ast});s
            &= s^\ast;s\sqcup\trans{s^\ast};s\\
            &\sqsubseteq s^\ast;s^\ast\sqcup\trans{s^\ast};s && \mbox{Lemma \ref{Lem:Trans}(1)}\\
            &= s^\ast\sqcup\trans{s^\ast};s && \mbox{Lemma \ref{Lem:Trans}(3)}\\
            &= s^\ast\sqcup\trans{(\id_A\sqcup s;s^\ast)};s && \mbox{Theorem \ref{Th:Trans}}\\
            &= s^\ast\sqcup(\id_A\sqcup\trans{s^\ast};\trans{s});s\\
            &= s^\ast\sqcup s\sqcup\trans{s^\ast};\trans{s};s\\
            &\sqsubseteq s^\ast\sqcup s\sqcup\trans{s^\ast} && \mbox{$s$ univalent}\\
            &= s^\ast\sqcup\trans{s^\ast} && \mbox{Lemma \ref{Lem:Trans}(1)}
        \end{xalignat*}
        shows (5).\qed
\end{enumerate}
\end{proof}

\begin{lemma}
$s^\ast$ is a linear order.
\end{lemma}

\begin{proof}
Obviously, $s^*$ is reflexive and transitive. In order to show that the relation is also
antisymmetric we use the abbreviation $v:=\rres{(\Top_{1N};(\id_N\olessthan\id_N))}{(\id_N\olessthan(s^\ast\sqcap\trans{s^\ast}))}$.
First of all we have
\begin{xalignat*}{2}
    z;(\id_N\olessthan(s^\ast\sqcap\trans{s^\ast}))
    &= z;(\trans{\pi}\sqcap(s^\ast\sqcap\trans{s^\ast});\trans{\rho})\\
    &= z;\trans{\pi}\sqcap z;(s^\ast\sqcap\trans{s^\ast});\trans{\rho} && \mbox{Lemma \ref{Lem:Maps}(1)}\\
    &= z;\trans{\pi}\sqcap z;\trans{\rho} && \mbox{Lemma \ref{Lem:SastBasics}(3)}\\
    &= z;(\trans{\pi}\sqcap\trans{\rho}) && \mbox{Lemma \ref{Lem:Maps}(1)}\\
    &\sqsubseteq \Top_{1N};(\id_N\olessthan\id_N)
\end{xalignat*}
so that $z\sqsubseteq v$ follows. Furthermore, we get
\begin{xalignat*}{2}
    \lefteqn{v;s;(\id_N\olessthan(s^\ast\sqcap\trans{s^\ast}))}\\
    &= v;s;(\trans{\pi}\sqcap(s^\ast\sqcap\trans{s^\ast});\trans{\rho})\\
    &= v;(s;\trans{\pi}\sqcap s;(s^\ast\sqcap\trans{s^\ast});\trans{\rho}) && \mbox{Lemma \ref{Lem:Maps}(1)}\\
    &= v;(s;\trans{\pi}\sqcap (s^\ast\sqcap\trans{s^\ast});s;\trans{\rho}) && \mbox{Lemma \ref{Lem:SastBasics}(4)}\\
    &= v;(s\olessthan ((s^\ast\sqcap\trans{s^\ast});s))\\
    &= v;(\id_N\olessthan(s^\ast\sqcap\trans{s^\ast}));(s\otimes s)\\
    &\sqsubseteq \Top_{1N};(\id_N\olessthan\id_N);(s\otimes s)\\
    &= \Top_{1N};(s\olessthan s)\\
    &= \Top_{1N};s;(\id_N\olessthan\id_N) && \mbox{Lemma \ref{Lem:Maps}(1)}\\
    &\sqsubseteq \Top_{1N};(\id_N\olessthan\id_N),
\end{xalignat*}
from which we conclude $v;s\sqsubseteq v$. Together we have $z\sqcup v;s\sqsubseteq v$ so that the principle
of induction (Lemma \ref{Lem:ExternalInduction}(3)) implies $v=\Top_{1N}$. From this we obtain
\begin{xalignat*}{2}
    s^\ast\sqcap\trans{s^\ast}
    &= \rel{\vect{s^\ast\sqcap\trans{s^\ast}}} && \mbox{Lemma \ref{Lem:VectBij}}\\
    &= \rel{\Top_{1N};(\id_N\olessthan(s^\ast\sqcap\trans{s^\ast}))}\\
    &\sqsubseteq \rel{\Top_{1N};(\id_N\olessthan\id_N)} && \mbox{$\Top_{1N}\sqsubseteq v$ and Lemma \ref{Lem:VectBij}}\\
    &= \rel{\vect{\id_N}}\\
    &= \id_N. && \mbox{Lemma \ref{Lem:VectBij}}
\end{xalignat*}
Last but not least, in order to show that $s^\ast$ is linear we have
\begin{xalignat*}{2}
    \Top_{1N};z\sqcup(s^\ast\sqcup\trans{s^\ast});s
    &\sqsubseteq \Top_{1N};z\sqcup s^\ast\sqcup\trans{s^\ast} && \mbox{Lemma \ref{Lem:SastBasics}(5)}\\
    &= \trans{s^\ast};\trans{z};z\sqcup s^\ast\sqcup\trans{s^\ast} && \mbox{Lemma \ref{Lem:SastBasics}(1)}\\
    &\sqsubseteq s^\ast\sqcup\trans{s^\ast}. && \mbox{$z$ univalent}
\end{xalignat*}
Using the principle of induction (Lemma \ref{Lem:ExternalInduction}(4)) we conclude $s^\ast\sqcup\trans{s^\ast}=\Top_{NN}$.\qed
\end{proof}


\begin{thebibliography}{99}

\bibitem{FPC}
Aarts C., Backhouse R., Boiten E., Doornbos H., van Gasteren N., van Geldrop R., Hoogendijk P., Voermans E., van der Woude J.: Fixed-Point Calculus.
Information Processing Letters 53(3), 131-136 (1995).

\bibitem{Berghammer20}
Berghammer R.: A Relation-Algebraic Treatment of the Dedekind Recursion Theorem.
{\it In:} Fahrenberg U., Jipsen P., Winter M.\ (eds.): 
Relational and Algebraic Methods in Computer Science (RAMiCS 2020).
LNCS 12062, 15-30 (2020).

\bibitem{Dedekind88}
Dedekind, R.: Was sind und was sollen die Zahlen? 
Vieweg, Braunschweig (1888).

\bibitem{Desharnais97}
Desharnais J.: Monomorphic Characterization of $n$-ary Direct Products.
Information Sciences 119(3-4), 275-288 (1999).

\bibitem{Freyd}
Freyd P., Scedrov A.: Categories, allegories.
North-Holland Mathematical Library Vol. 39,
North-Holland, Amsterdam (1990).

\bibitem{syqs}
Furusawa H., Kahl W.: A Study on Symmetric Quotients.
University of the Federal Armed Forces Munich, Bericht Nr.\ 1998-06 (1998).

\bibitem{Maddux}
Maddux R.: On the derivation of identities involving projection functions.
{\it In:} Csirmaz L., Gabbay D., de Rijke M. (eds.): Logic Colloquium '92.
Studies in Logic, Languages, and Information.
CSLI Publications, 143-163 (1995).

\bibitem{oli80}
Olivier J.P., Serrato D.: Cat{\'e}gories de Dedekind. Morphismes
dans les Cat{\'e}gories de Schr\"oder. C.R.\ Acad.\ Sci.\ Paris
290 (1980) 939-941.

\bibitem{oli95}
Olivier J.P., Serrato D.: Squares and Rectangles in Relational
Categories - Three Cases: Semilattice, Distributive lattice and
Boolean Non-unitary. Fuzzy sets and systems 72 (1995), 167-178.

\bibitem{Schmidt}
  Schmidt G., Str\"ohlein T.:
  Relations and graphs.
   Discrete mathematics for computer scientists.
 EATCS Monographs on Theoretical Computer Science,
  Springer, Berlin (1993).

\bibitem{RedBible}
  Schmidt G.:
  Relational mathematics.
 Encyplopedia of Mathematics and Its Applications Vol. 132,
  Cambridge University Press, Cambridge (2011).

\bibitem{SchmidtWinter}
Schmidt G., Winter M.: Relational Topology.
LNM 2208 (2018).

\bibitem{Winter}
Winter M.:
Strukturtheorie heterogener Relationenalgebren mit Anwendung auf Nichtdetermismus
in Programmiersprachen.
Dissertationsverlag NG Kopierladen GmbH, M\"unchen (1998)

\bibitem{Book}
  Winter M.:
  Goguen categories -- A categorical approach to $L$-fuzzy relations.
 Trends in Logic Vol. 25,
  Springer, Berlin (2007).

\bibitem{Fuzzy5}
Winter M.: Arrow Categories. Fuzzy Sets and Systems 160, 2893-2909 (2009).

\bibitem{Zierer}
Zierer H.: Programmierung mit Funktionsobjekten: Konstruktive Erzeugung
semantischer Bereiche und Anwendung auf die partielle Auswertung.
Dissertation, TU M\"unchen, TUM-I8803 (1988).

\bibitem{Zierer2}
Zierer H.: Relation Algebraic Domain Constructions. 
Theor.\ Comput.\ Sci.\ 87(1): 163-188 (1991)

\end{thebibliography}
\end{document}